\documentclass[a4paper]{amsart}
\usepackage{amsmath,amssymb}
\usepackage{graphicx}
\usepackage[all]{xy}
\usepackage{hyperref}

\usepackage{multirow}
\usepackage{color}
\usepackage{float}
\newtheorem{Theorem}{Theorem}[section]
\newtheorem{Lemma}[Theorem]{Lemma}
\newtheorem{Proposition}[Theorem]{Proposition}

\newtheorem{Example}[Theorem]{Example}

\def\labelenumi{\rm ({\makebox[0.8em][c]{\theenumi}})}
\def\theenumi{\arabic{enumi}}
\def\labelenumii{\rm {\makebox[0.8em][c]{(\theenumii)}}}
\def\theenumii{\roman{enumii}}

\renewcommand{\thefigure}
{\arabic{section}.\arabic{figure}}
\makeatletter
\@addtoreset{figure}{section}
\def\@thmcountersep{-}
\makeatother

\numberwithin{equation}{section}

\usepackage{here}
\begin{document}

\title[Flowers of knots]{Flowers of knots}

\author{Kouki Taniyama}
\address{Department of Mathematics, School of Education, Waseda University, Nishi-Waseda 1-6-1, Shinjuku-ku, Tokyo, 169-8050, Japan}
\email{taniyama@waseda.jp}

\thanks{The author was partially supported by Grant-in-Aid for Scientific Research (c) (No. 21K03260)
, Japan Society for the Promotion of Science.}


\date{}

\dedicatory{}


\begin{abstract}

An $(n,k)$-flower $F(n,k)$ is the shadow of the closure of an $n$-braid $(\sigma_{1}\sigma_{2}\cdots\sigma_{n-1})^{k}$. 
C. Lamm and V. O. Manturov independently showed the following. Let $K$ be a knot and $n\geq \mathrm{braid}(K)$. Then $K$ has $F(n,k)$ as its shadow for some $k$. We show the following. Let $K$ be a knot and $k\geq \mathrm{bridge}(K)$. Then $K$ has $F(n,k)$ as its shadow for some $n$. As a corollary, we show $\mathrm{bridge}(K)=\mathrm{lr}(K)$ where $\mathrm{lr}(K)$ is the left-right number of $K$. This gives us a new definition of the bridge number of a knot. 

\end{abstract}

\maketitle

\section{Introduction}\label{introduction} 
\begin{figure}[htbp]
      \begin{center}
\scalebox{1.0}{\includegraphics*{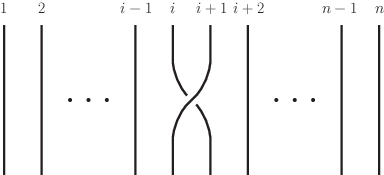}}
      \end{center}
   \caption{The standard generator $\sigma_{i}$ of the $n$-strand braid group $B_{n}$}
  \label{standard-generator}
\end{figure}

\begin{figure}[htbp]
      \begin{center}
\scalebox{0.43}{\includegraphics*{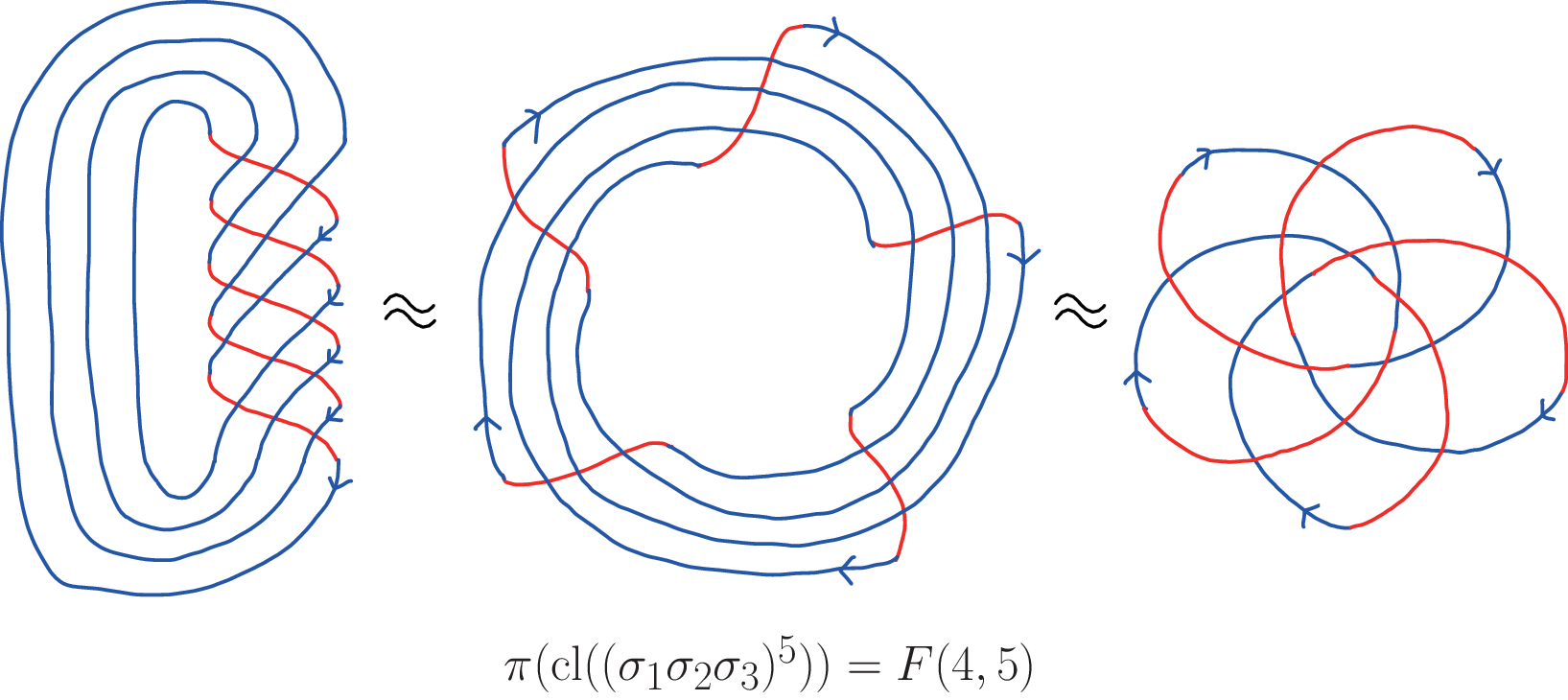}}
      \end{center}
   \caption{A flower is the shadow of the closure of a toric braid}
  \label{braid-to-flower}
\end{figure}

\begin{figure}[htbp]
      \begin{center}
\scalebox{0.43}{\includegraphics*{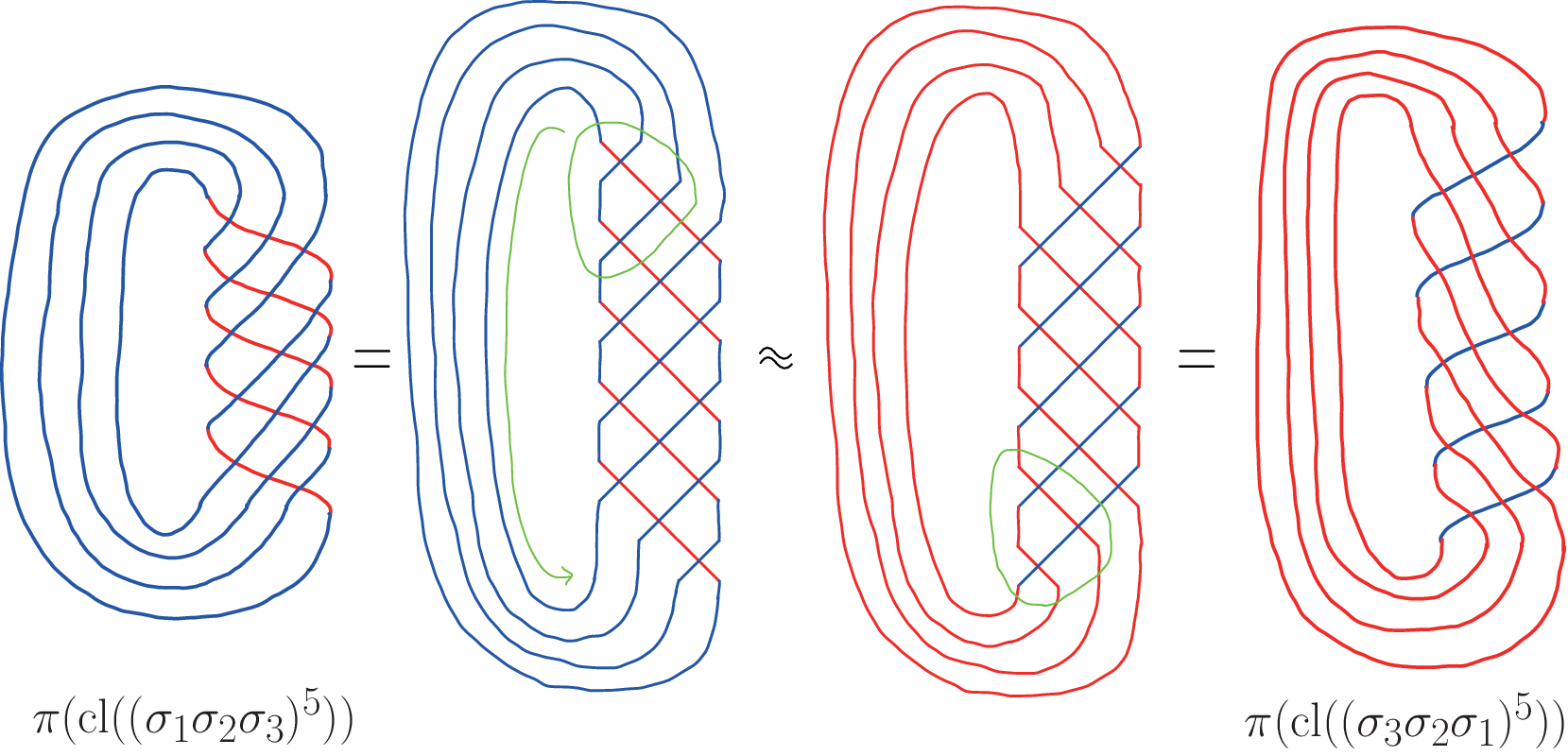}}
      \end{center}
   \caption{Conjugate braids with the same closure}
  \label{conjugate-braids}
\end{figure}

\begin{figure}[htbp]
      \begin{center}
\scalebox{0.42}{\includegraphics*{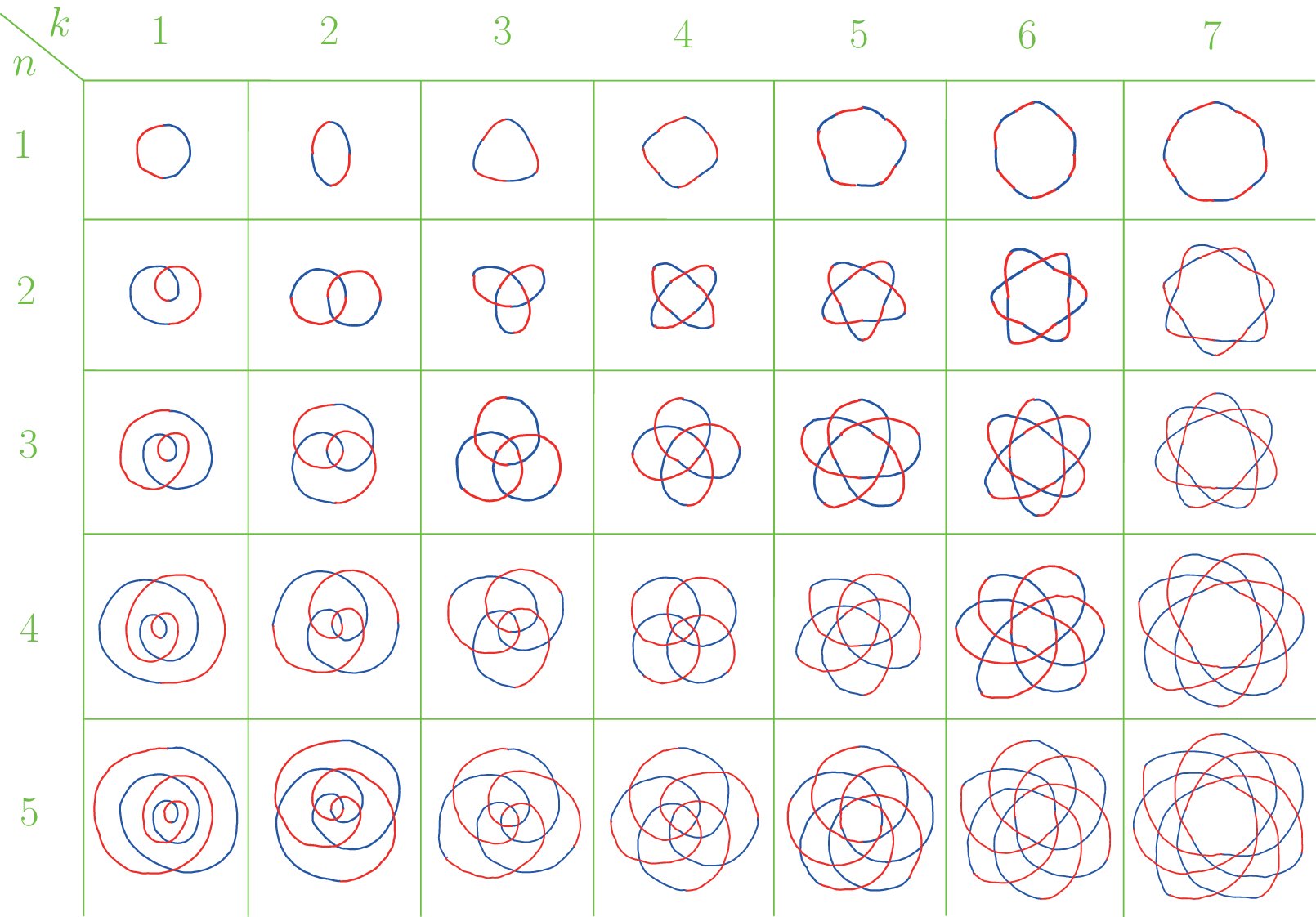}}
      \end{center}
   \caption{$(n,k)$-flower $F(n,k)$}
  \label{flowers}
\end{figure}

Let $n$ be a positive integer. 
We denote the $n$-strand braid group by $B_{n}$. Each element of $B_{n}$ is said to be an $n$-braid. 
A simple arc is a topological space that is homeomorphic to a closed interval. 
An $n$-braid is a disjoint union of $n$ simple arcs in a cube $C=[1,3]\times[-1,1]\times[-1,1]$ in a $xyz$-space ${\mathbb R}^{3}$ monotonically descending with respect to $y$-direction. Their end points are on $[1,3]\times\{-1,1\}\times\{0\}$. 
Each arc is downward oriented with respect to $y$-direction. 
A closure of an $n$-braid, also called a closed $n$-braid, is an oriented link in ${\mathbb R}^{3}$ obtained by adding mutually disjoint $n$ simple arcs on the $xy$-plane disjoint from the interior of the cube $C$ such that the link is monotonically rotating around the $z$-axis in the clockwise direction. We denote the closure of a braid $\beta$ by $\mathrm{cl}(\beta)$. 
A closed $n$-braid knot is a closed $n$-braid that is a knot. 
For a finite set $A$, we denote the number of elements of $A$ by $|A|$. 
Let $\pi:{\mathbb R}^{3}\to{\mathbb R}^{2}$ be a canonical projection defined by $\pi(x,y,z)=(x,y)$. 
Let $X$ be a subset of ${\mathbb R}^{3}$. The image $\pi(X)\subset{\mathbb R}^{2}$ is said to be the {\it shadow} of $X$. 
All links $L\subset{\mathbb R}^{3}$ in this paper are supposed to be in general position with respect to $\pi$ so that the multiple points of the restriction map $\pi|_{L}$ are only finitely many transversal double points. These double points are said to be the crossing points. 
The shadow $P=\pi(L)$ of a link $L$ is said to be a {\it link shadow}. 
We denote the set of all crossing points of $P$ by ${\mathcal C}(P)$. The number of the crossing points of $P$ is denoted by $c(P)=|{\mathcal C}(P)|$. 
A {\it link diagram} is a link shadow together with over/under crossing information at each crossing point. 
A component of a link shadow (resp. diagram) is a shadow (resp. diagram) of a component of a link. 
A shadow of a knot is said to be a {\it knot shadow} and a knot shadow together with over/under crossing information at each crossing point is said to be a {\it knot diagram}. 
The shadow of a closed $n$-braid is said to be a {\it closed $n$-braid shadow}. 
Let $n$ be a positive integer with $n\geq2$. Let $\sigma_{1},\cdots,\sigma_{n-1}$ be the standard generators of $B_{n}$ as shown in Figure \ref{standard-generator}. 
We note that some of the figures in this paper are drawn up to Affine transformation. 
Let $k$ be a positive integer. An $n$-braid $(\sigma_{1}\sigma_{2}\cdots\sigma_{n-1})^{k}$ is said to be an $(n,k)$-{\it toric braid}. 
An $(n,k)$-{\it flower} $F(n,k)$ is the shadow of the closure of this $(n,k)$-toric braid. 
Namely $F(n,k)=\pi(\mathrm{cl}((\sigma_{1}\sigma_{2}\cdots\sigma_{n-1})^{k}))$. 
See for example Figure \ref{braid-to-flower}. 
\noindent
An $n$-braid 
\[
(\sigma_{1}^{\varepsilon_{1,1}}\sigma_{2}^{\varepsilon_{1,2}}\cdots\sigma_{n-1}^{\varepsilon_{1,n-1}})(\sigma_{1}^{\varepsilon_{2,1}}\sigma_{2}^{\varepsilon_{2,2}}\cdots\sigma_{n-1}^{\varepsilon_{2,n-1}})\cdots(\sigma_{1}^{\varepsilon_{k,1}}\sigma_{2}^{\varepsilon_{k,2}}\cdots\sigma_{n-1}^{\varepsilon_{k,n-1}})
\]
with $\varepsilon_{i,j}\in\{-1,1\}$ is said to be an $(n,k)$-{\it quasitoric braid} \cite{Manturov}. 
By definition, this braid has the same shadow as an $(n,k)$-toric braid. 
Therefore $F(n,k)$ is the shadow of the closure of an $(n,k)$-quasitoric braid. 
We consider shadows up to ambient isotopy of the $xy$-plane. 
We do not distinguish a shadow and its ambient isotopy class unless otherwise stated. 
Similarly we consider braids up to ambient isotopy of the cube $C$ pointwisely fixed on $\partial C$. 
We do not distinguish a braid and its ambient isotopy class described above unless otherwise stated. 
However we note that the shadow depends on the specific form of the braid. Namely two ambient isotopic braids may have shadows that are not ambient isotopic. 
Our definition $F(n,k)=\pi(\mathrm{cl}((\sigma_{1}\sigma_{2}\cdots\sigma_{n-1})^{k}))$ respects the specific form of the $(n,k)$-toric braid given by the presentation $(\sigma_{1}\sigma_{2}\cdots\sigma_{n-1})^{k}$. 
By a calculation we see that an $(n,k)$-toric braid $(\sigma_{1}\sigma_{2}\cdots\sigma_{n-1})^{k}$ is conjugate to the braid $(\sigma_{n-1}\sigma_{n-2}\cdots\sigma_{1})^{k}$. 
Moreover we see that closed $n$-braid shadows $\pi(\mathrm{cl}((\sigma_{1}\sigma_{2}\cdots\sigma_{n-1})^{k}))$ and $\pi(\mathrm{cl}((\sigma_{n-1}\sigma_{n-2}\cdots\sigma_{1})^{k}))$ are ambient isotopic on the $xy$-plane. 
See for example Figure \ref{conjugate-braids}. 
Similarly we see that a rosette braid of type $(n,k)$ defined in \cite{Lamm1} \cite{Lamm2} is conjugate to an $(n,k)$-quasitoric braid, and the shadow of the closure of a rosette braid of type $(n,k)$ is ambient isotopic to $F(n,k)$ on the $xy$-plane. 
We note that $B_{1}$ is a trivial group. For the sake of consistency, we define a $(1,k)$-quasitoric braid to be the trivial element of $B_{1}$ for each positive integer $k$. 
We also define $F(1,k)$ to be a simple closed curve for each positive integer $k$. 
See Figure \ref{flowers}. 
We note that $F(n,k)$ with $n\geq3$ and $k\geq3$ appears in \cite{E-H-K} as a specific plane graph.

We consider oriented links up to ambient isotopy of the $xyz$-space. 
We do not distinguish an oriented link and its ambient isotopy class unless otherwise stated. 
A link diagram whose underlying shadow is $F(n,k)$ is said to be an {\it $(n,k)$-flower diagram}. 
Let $\mathrm{braid}(L)$ be the braid index of an oriented link $L$. 
Namely $\mathrm{braid}(L)$ is the minimal number $n$ such that $L$ is ambient isotopic to a closed $n$-braid. 
The result independently shown by Lamm and Manturov is stated as follows in our terminology.

\begin{Theorem}[\cite{Lamm1}\cite{Lamm2}\cite{Manturov}]\label{Lamm-Manturov}
Let $K$ be a knot and $n\geq \mathrm{braid}(K)$. Then $K$ has $F(n,k)$ as its shadow for some $k$.
\end{Theorem}

Let $\mathrm{bridge}(L)$ be the bridge number of an oriented link $L$. 
Namely $\mathrm{bridge}(L)$ is the minimal number $k$ such that $L$ is ambient isotopic to a link in Morse position with respect to $z$-coordinate with exactly $k$ local maxima. 
The following is our main theorem. 

\begin{Theorem}\label{main-theorem}
Let $K$ be a knot and $k\geq \mathrm{bridge}(K)$. Then $K$ has $F(n,k)$ as its shadow for some $n$.
\end{Theorem}

\begin{figure}[htbp]
      \begin{center}
\scalebox{0.42}{\includegraphics*{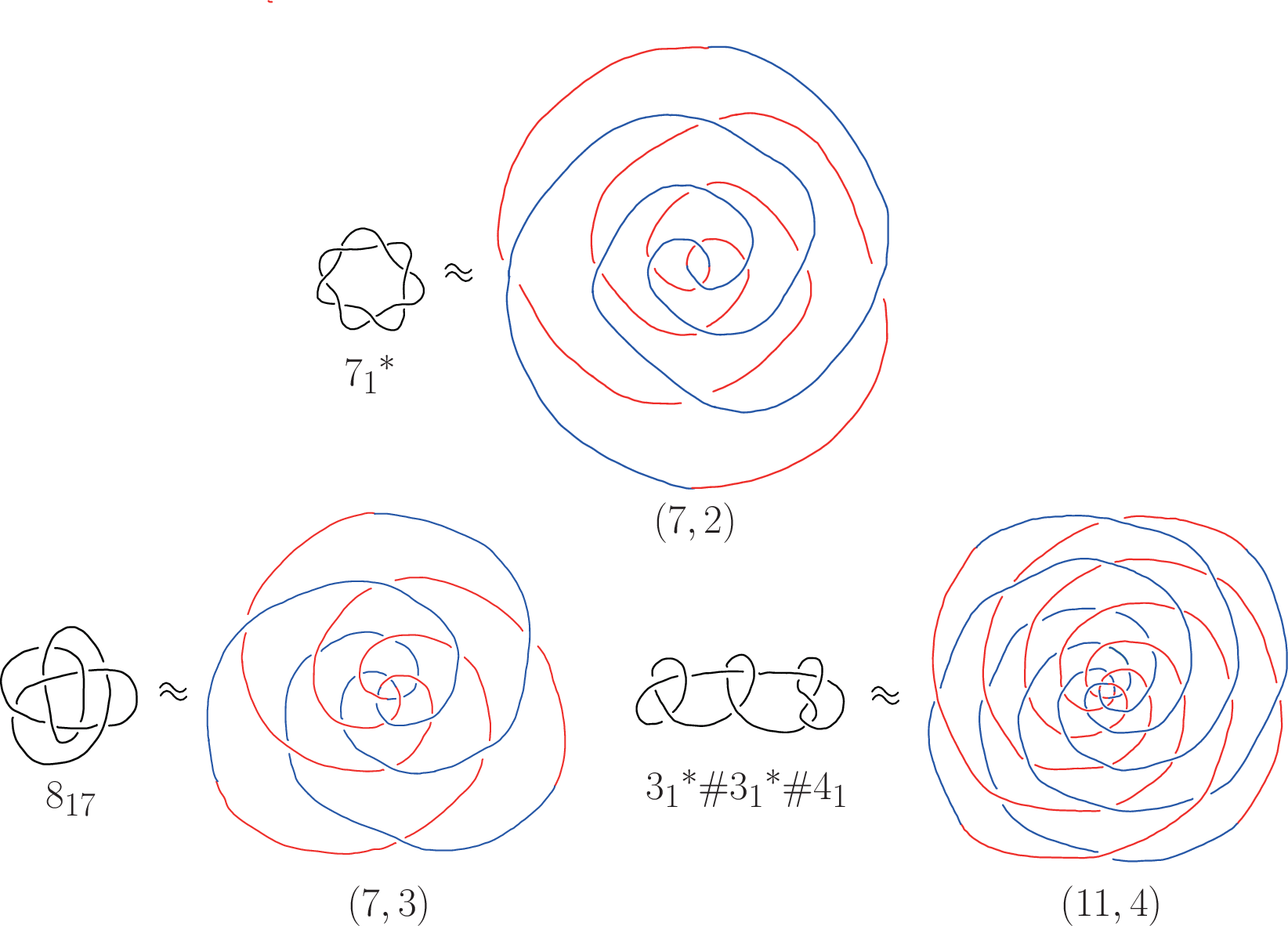}}
      \end{center}
   \caption{$(7,2)$-flower diagram of ${7_{1}}^*$, $(7,3)$-flower diagram of $8_{17}$ and $(11,4)$-flower diagram of ${3_{1}}^*\#{3_{1}}^*\#4_{1}$}
  \label{flower-examples}
\end{figure}

We denote the mirror image of a link $L$ by $L^*$. 
We use Rolfsen knot table for knots and Thistlethwaite link table for links. 
As examples of Theorem \ref{main-theorem}, a $(7,2)$-flower diagram of a $2$-bridge knot ${7_{1}}^*$, 
a $(7,3)$-flower diagram of a $3$-bridge knot $8_{17}$ and an $(11,4)$-flower diagram of a $4$-bridge knot ${3_{1}}^*\#{3_{1}}^*\#4_{1}$ are illustrated in Figure \ref{flower-examples}. 
Other examples are shown in Section \ref{flower-garden}.

\begin{figure}[htbp]
      \begin{center}
\scalebox{0.42}{\includegraphics*{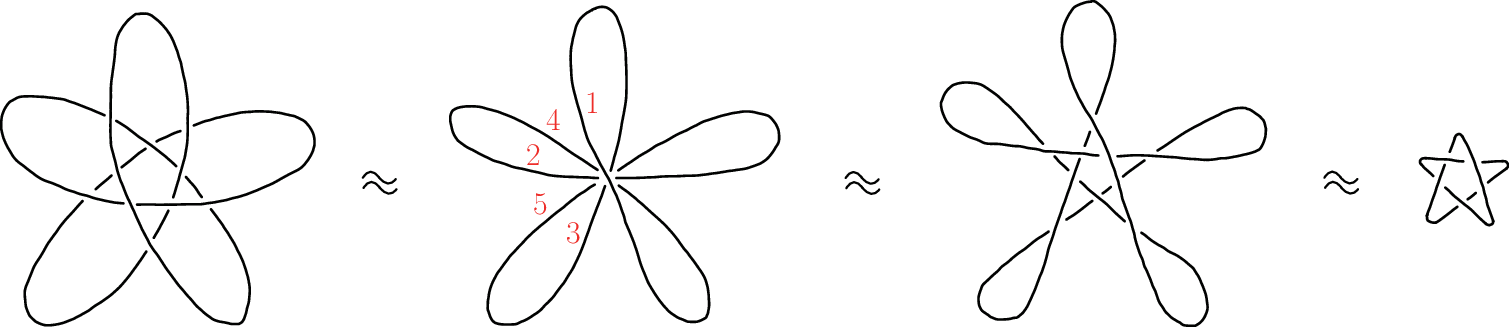}}
      \end{center}
   \caption{Flower diagrams of ${3_{1}}^*$ from a petal projection of ${3_{1}}^*$}
  \label{petal-to-flower}
\end{figure}

The fact that every knot has some flower diagram also follows from the fact that every knot has a petal projection  \cite[Corollary 2.3]{A-C-D-L-M-P-V-Y}. In fact, by deforming a petal projection of multiplicity $2k+1$ slightly, we have a $(k+1,2k+1)$-flower diagram and a $(k,2k+1)$-flower diagram as illustrated in Figure \ref{petal-to-flower}.

\begin{figure}[htbp]
      \begin{center}
\scalebox{0.6}{\includegraphics*{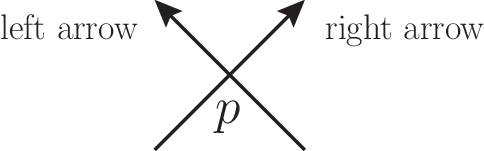}}
      \end{center}
   \caption{Left and right arrows at a crossing point $p$}
  \label{lr2}
\end{figure}

\begin{figure}[htbp]
      \begin{center}
\scalebox{0.6}{\includegraphics*{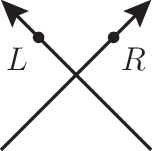}}
      \end{center}
   \caption{Put letters $L$ and $R$ at each crossing point}
  \label{lr3}
\end{figure}

Related to this result, we have a new definition of the bridge number of links as follows. 
Let $P=P_{1}\cup P_{2}\cup\cdots\cup P_{\mu}$ be an oriented $\mu$-component link shadow. 
By $\mu=\mu(P)$, we denote the number of components of a preimage link of $P$. 
For each $i\in\{1,2,\cdots,\mu\}$, a crossing point of $P_{i}$ itself is said to be a {\it self-crossing point} of $P$, and for $i,j\in\{1,2,\cdots,\mu\}$ with $i\neq j$, a crossing point between $P_{i}$ and $P_{j}$ is said to be a {\it mutual-crossing point} of $P$. 
Let ${\mathbb S}_{1}^{1}\cup{\mathbb S}_{2}^{1}\cup\cdots\cup{\mathbb S}_{\mu}^{1}$ be a disjoint union of $\mu$ copies of ${\mathbb S}^{1}$. 
Here ${\mathbb S}^{1}$ is clockwise oriented and each ${\mathbb S}_{i}^{1}$ has the same orientation as ${\mathbb S}^{1}$. 
Let $\varphi:{\mathbb S}_{1}^{1}\cup{\mathbb S}_{2}^{1}\cup\cdots\cup{\mathbb S}_{\mu}^{1}\to{\mathbb R}^{2}$ be a generic immersion with $\varphi({\mathbb S}_{i}^{1})=P_{i}$ respecting their orientations for each $i\in\{1,2,\cdots,\mu\}$. 
This $\varphi$ is said to be an underlying generic immersion of $P$. 
Let $p$ be a crossing point of $P$. There are two arrows with initial point $p$ describing the orientation of $P$. 
They are said to be a left arrow and a right arrow at $p$ as illustrated in Figure \ref{lr2}. 
Here we remark that the concept left and right depends on the orientation of the $xy$-plane ${\mathbb R}^{2}$. 
Figure \ref{lr2} describes the $xy$-plane so that the positive direction arrow of the $x$-axis with initial point the origin $(0,0)$ is the right arrow and that of the $y$-axis is the left arrow. 
All figures in this paper describing the $xy$-plane are illustrated in this way. 
The preimage $\varphi^{-1}(p)$ contains exactly two points, say $s$ and $t$. Suppose that an arrow with initial point $s$ describing the orientation of ${\mathbb S}_{1}^{1}\cup{\mathbb S}_{2}^{1}\cup\cdots\cup{\mathbb S}_{\mu}^{1}$ is mapped to a left arrow at $p$ under $\varphi$, and that with initial point $t$ is mapped to a right arrow at $p$ under $\varphi$. 
Then we say that $s$ is a {\it left pre-crossing} of $p$ and $t$ is a {\it right pre-crossing} of $p$. We denote this by $s=l(p)$ and $t=r(p)$. 
Let $\{L,R\}$ be a set of letters $L$ and $R$. Let $w:\varphi^{-1}({\mathcal C}(P))\to\{L,R\}$ be a map defined by the condition that $w(s)=L$ if $s$ is a left pre-crossing and $w(s)=R$ if $s$ is a right pre-crossing. 
Let $s_{i,1},s_{i,2},\cdots,s_{i,\alpha_{i}}$ be the points of ${\mathbb S}_{i}^{1}\cap\varphi^{-1}({\mathcal C}(P))$ arranged in this order with respect to the orientation of ${\mathbb S}_{i}^{1}$. 
Then we have a sequence $w(s_{i,1})w(s_{i,2})\cdots w(s_{i,\alpha_{i}})$ of letters $L$ and $R$. 
We regard this sequence as a cyclic word on letters $L$ and $R$. Namely we think
\[
w(s_{i,1})w(s_{i,2})\cdots w(s_{i,\alpha_{i}})=w(s_{i,1+j})w(s_{i,2+j})\cdots w(s_{i,\alpha_{i}+j})
\]
for any integer $j$ where the second suffixes are considered modulo $\alpha_{i}$. 
We denote this sequence by ${\mathcal L}{\mathcal R}_{i}(P)$ and call it an {\it $i$-th $\mathrm{LR}$ word} of $P$. 
If $\mu=1$ then we denote ${\mathcal L}{\mathcal R}_{1}(P)$ by ${\mathcal L}{\mathcal R}(P)$ and call it an {\it $\mathrm{LR}$ word} of $P$. 
A practical way to read ${\mathcal L}{\mathcal R}_{i}(P)$ from $P$ is the following. 
We put letters $L$ and $R$ at each crossing point of $P$ as illustrated in Figure \ref{lr3}.
Then we read these letters on $P_{i}$ along the orientation of $P_{i}$. 
Then we have ${\mathcal L}{\mathcal R}_{i}(P)$. 
Each self-crossing point of $P_{i}$ is read once $L$ and once $R$. 
For each $j\in\{1,2,\cdots,\mu\}$ with $i\neq j$, the number of mutual crossing points between $P_{i}$ and $P_{j}$ read $L$ along $P_{i}$ is equal to that of $R$, because the intersection number of $P_{i}$ and $P_{j}$ on ${\mathbb R}^{2}$ is $0$. 
Therefore ${\mathcal L}{\mathcal R}_{i}(P)$ contains equal number of $L$ and $R$. 
Since we regard ${\mathcal L}{\mathcal R}_{i}(P)$ as a cyclic word, or by choosing the starting point appropriately, it can be written as ${\mathcal L}{\mathcal R}_{i}(P)=L^{l_{i,1}}R^{r_{i,1}}L^{l_{i,2}}R^{r_{i,2}}\cdots L^{l_{i,a_{i}}}R^{r_{i,a_{i}}}$ for some non-negative integer $a_{i}$ and positive integers $l_{i,1},r_{i,1},l_{i,2},r_{i,2},\cdots,l_{i,a_{i}},r_{i,a_{i}}$ with $l_{i,1}+l_{i,2}+\cdots+l_{i,a_{i}}=r_{i,1}+r_{i,2}+\cdots+r_{i,a_{i}}$. 
We see that $a_{i}$ is independent of the choice of such a starting point. 
Suppose that there are some crossing points of $P$ on $P_{i}$. Namely suppose that $a_{i}>0$. 
Then we denote $a_{i}$ by $\mathrm{lr}_{i}(P)$. 
Suppose that there are no crossing points of $P$ on $P_{i}$. Namely suppose that $a_{i}=0$ and ${\mathcal L}{\mathcal R}_{i}(P)$ is an empty word. 
Then we define $\mathrm{lr}_{i}(P)=1$. 
We set $\mathrm{lr}(P)=\mathrm{lr}_{1}(P)+\mathrm{lr}_{2}(P)+\cdots+\mathrm{lr}_{\mu}(P)$ and it is said to be a {\it left-right number} of $P$. 
It is also said to be an {\it $\mathrm{LR}$ number} of $P$. 
An $\mathrm{LR}$ number of a plane closed curve is defined and studied in \cite{Takaoka}. 
We note that in \cite{Takaoka} the $\mathrm{LR}$ number of a simple closed curve is defined to be $0$. 
This is the only deference between our $\mathrm{LR}$ number and that in \cite{Takaoka}. 

A compact submanifold $A$ of ${\mathbb S}_{1}^{1}\cup{\mathbb S}_{2}^{1}\cup\cdots\cup{\mathbb S}_{\mu}^{1}$ without circle components and with $\partial A\cap\varphi^{-1}({\mathcal C}(P))=\emptyset$ is said to be {\it pre-right-free} (resp. {\it pre-left-free}) if $A$ contains no right (resp. left) pre-crossings of $P$. Then, since a pre-image of a crossing point of $P$ contains both a left pre-crossing and a right pre-crossing, we see that $\varphi$ maps $A$ injectively onto $\varphi(A)$. Then $\varphi(A)$ is said to be {\it right-free} (resp. {\it left-free}) {\it paths} of $P$. 
Let $A$ and $B$ be compact submanifolds of ${\mathbb S}_{1}^{1}\cup{\mathbb S}_{2}^{1}\cup\cdots\cup{\mathbb S}_{\mu}^{1}$ without circle components with $A\cup B={\mathbb S}_{1}^{1}\cup{\mathbb S}_{2}^{1}\cup\cdots\cup{\mathbb S}_{\mu}^{1}$, 
$A\cap B=\partial A=\partial B$ and $A\cap B\cap\varphi^{-1}({\mathcal C}(P))=\emptyset$. 
Suppose that $A$ is pre-right-free and $B$ is pre-left-free. Then we say that the pair $\varphi(A)$ and $\varphi(B)$ is an {\it $\mathrm{LR}$ decomposition} of $P$. 
We note that the number of connected components of $\varphi(A)$ is equal to that of $\varphi(B)$. 
Then we see that the minimum of this number among all $\mathrm{LR}$ decompositions of $P$ is equal to the $\mathrm{LR}$ number of $P$. 
In some of the figures in this paper, right-free paths and left-free paths are drawn in different colors. 

\begin{figure}[htbp]
      \begin{center}
\scalebox{0.4}{\includegraphics*{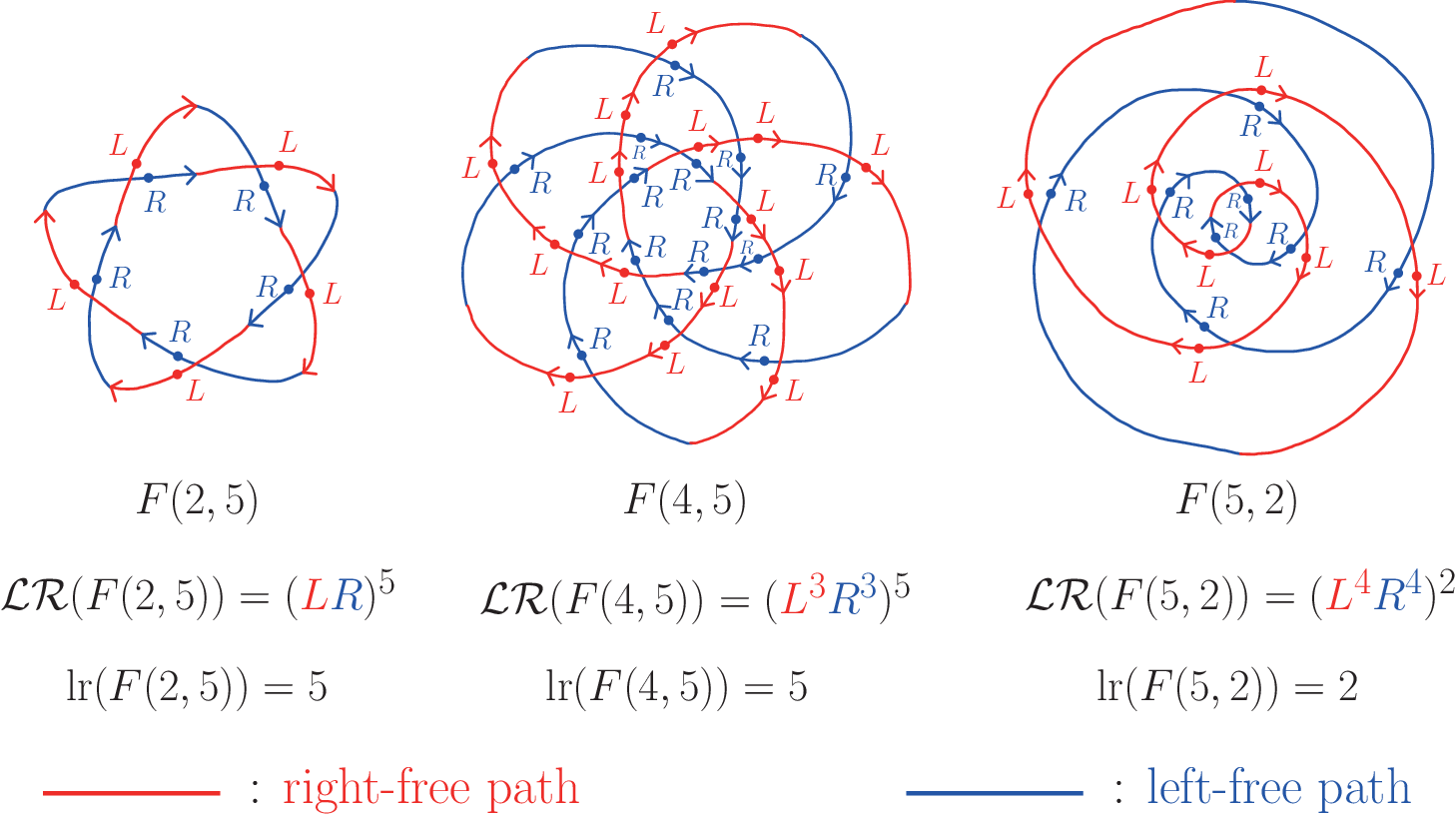}}
      \end{center}
   \caption{$\mathrm{LR}$ numbers of flowers}
  \label{lr-numbers}
\end{figure}

\begin{Example}\label{example-flower-lr}
{\rm
Let $n$ and $k$ be positive integers. If $n=1$ then $F(n,k)$ is a simple closed curve, ${\mathcal L}{\mathcal R}(F(n,k))$ is an empty word and $\mathrm{lr}(F(n,k))=1$. 
Suppose $n\geq2$. We see $\mu(F(n,k))=\gcd(n,k)$. 
Then we see ${\mathcal L}{\mathcal R}_{i}(F(n,k))=(L^{n-1}R^{n-1})^{\frac{k}{\mu}}$ and $\mathrm{lr}_{i}(F(n,k))=\frac{k}{\mu}$ for each $i\in\{1,2,\cdots,\mu\}$. 
Therefore we have $\mathrm{lr}(F(n,k))=k$. 
See Figure \ref{lr-numbers}. 
}
\end{Example}

Let $M$ be an oriented link. The {\it left-right number}, or {\it $\mathrm{LR}$ number}, of $M$, denoted by $\mathrm{lr}(M)$, is defined to be the minimum of $\mathrm{lr}(P)$ where $P$ varies over all shadows of $M$. Then we have the following result.

\begin{Theorem}\label{theorem-bridge-lr}
Let $M$ be an oriented link. Then $\mathrm{bridge}(M)=\mathrm{lr}(M)$.
\end{Theorem}

\section{Proofs}\label{section-proof} 

\begin{Proposition}\label{proposition-bridge-lr}
Let $M$ be an oriented link. Then $\mathrm{bridge}(M)\le \mathrm{lr}(M)$.
\end{Proposition}

\begin{figure}[htbp]
      \begin{center}
\scalebox{0.43}{\includegraphics*{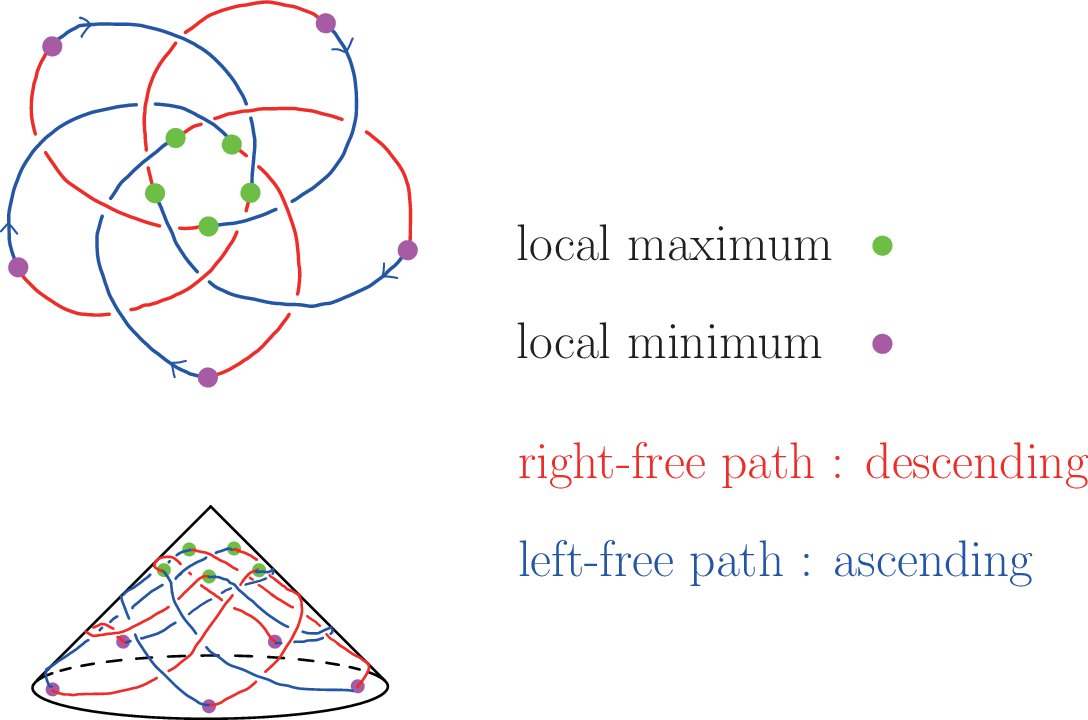}}
      \end{center}
   \caption{A contour display of a knot}
  \label{contour-display}
\end{figure}

The idea of proof is the following. We regard the Seifert circles obtained from a link diagram by smoothing the crossing points as a contour display of the link. Then we see that the ascending parts correspond to the left-free paths and the descending parts correspond to the right-free paths. Therefore the number of local maxima is equal to the left-right number of the link diagram. 
We can control ascending speed and descending speed so that the over/under crossing information is as specified. 
See for example Figure \ref{contour-display}.

\vskip 5mm

\begin{figure}[htbp]
      \begin{center}
\scalebox{0.5}{\includegraphics*{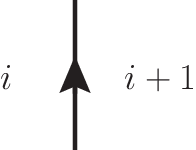}}
      \end{center}
   \caption{Alexander numbering}
  \label{Alexander1}
\end{figure}

\noindent{\bf Proof of Proposition \ref{proposition-bridge-lr}.} Let $P=P_{1}\cup P_{2}\cup\cdots\cup P_{\mu}\subset{\mathbb R}^{2}$ be an oriented shadow of $M=K_{1}\cup K_{2}\cup\cdots\cup K_{\mu}$ with $\mathrm{lr}(P)=\mathrm{lr}(M)$. 
For each $p\in {\mathcal C}(P)$, we take a small disk neighbourhood $N(p)$ of $p$ in ${\mathbb R}^{2}$ such that the pair $(N(p),N(p)\cap P)$ is pairwise homeomorphic to the pair $({\mathbb D}^{2},[-1,1]\times\{0\}\cup\{0\}\times[-1,1])$ where ${\mathbb D^{2}}$ is the unit disk in ${\mathbb R}^{2}$. 
Let $\varphi:{\mathbb S}_{1}^{1}\cup{\mathbb S}_{2}^{1}\cup\cdots\cup{\mathbb S}_{\mu}^{1}\to{\mathbb R}^{2}$ be a generic immersion with $\varphi({\mathbb S}_{i}^{1})=P_{i}$ respecting their orientations for each $i\in\{1,2,\cdots,\mu\}$. 
Let $\alpha:{\mathbb R}^{2}\setminus P\to{\mathbb Z}$ be an Alexander numbering satisfying the condition illustrated in Figure \ref{Alexander1}. 
Let $\beta:{\mathbb S}_{1}^{1}\cup{\mathbb S}_{2}^{1}\cup\cdots\cup{\mathbb S}_{\mu}^{1}\to{\mathbb R}$ be a continuous map with the following properties. 

\noindent
(1) For each point $q$ in ${\mathbb S}_{1}^{1}\cup{\mathbb S}_{2}^{1}\cup\cdots\cup{\mathbb S}_{\mu}^{1}\setminus\varphi^{-1}(\bigcup_{p\in{\mathcal C}(P)}N(p))$, 
\[
\beta(q)=\frac{1}{2}(\alpha(q_{-})+\alpha(q_{+}))
\]
where $q_{-}$ is a point on the left of $\varphi(q)$ and $q_{+}$ is a point on the right of $\varphi(q)$ with respect to the orientation of $P$ at $\varphi(q)$. 

\noindent
(2) $\beta$ is monotone increasing or monotone decreasing on each component $C$ of $\varphi^{-1}(\bigcup_{p\in{\mathcal C}(P)}N(p))$. 

\noindent
(3) $(\varphi,\beta)({\mathbb S}_{1}^{1}\cup{\mathbb S}_{2}^{1}\cup\cdots\cup{\mathbb S}_{\mu}^{1})$ is an oriented link in ${\mathbb R}^{3}$ with the same over/under crossing information as $M$ at each crossing point of $P$. 

\noindent
In fact, by arranging the parameters appropriately, we can choose monotone increasing functions and monotone decreasing functions so that the condition (3) holds. 
We note that $\beta$ is monotone decreasing (resp. increasing) on a component of $\varphi^{-1}(\bigcup_{p\in{\mathcal C}(P)}N(p))$ containing a left (resp. right) pre-crossing of $P$. Therefore there is a continuous map $\beta':{\mathbb S}_{1}^{1}\cup{\mathbb S}_{2}^{1}\cup\cdots\cup{\mathbb S}_{\mu}^{1}\to{\mathbb R}$ that is a slight tiltig of $\beta$ such that the critical points of $\beta'$ are exactly $\mathrm{lr}(P)$ local maxima and $\mathrm{lr}(P)$ local minima. Then the bridge number of the link $(\varphi,\beta')({\mathbb S}^{1})$ is less than or equal to $\mathrm{lr}(P)=\mathrm{lr}(M)$. Since this link is ambient isotopic to $M$ we have $\mathrm{bridge}(M)\leq \mathrm{lr}(M)$. 
$\Box$

\vskip 5mm

\begin{figure}[htbp]
      \begin{center}
\scalebox{0.43}{\includegraphics*{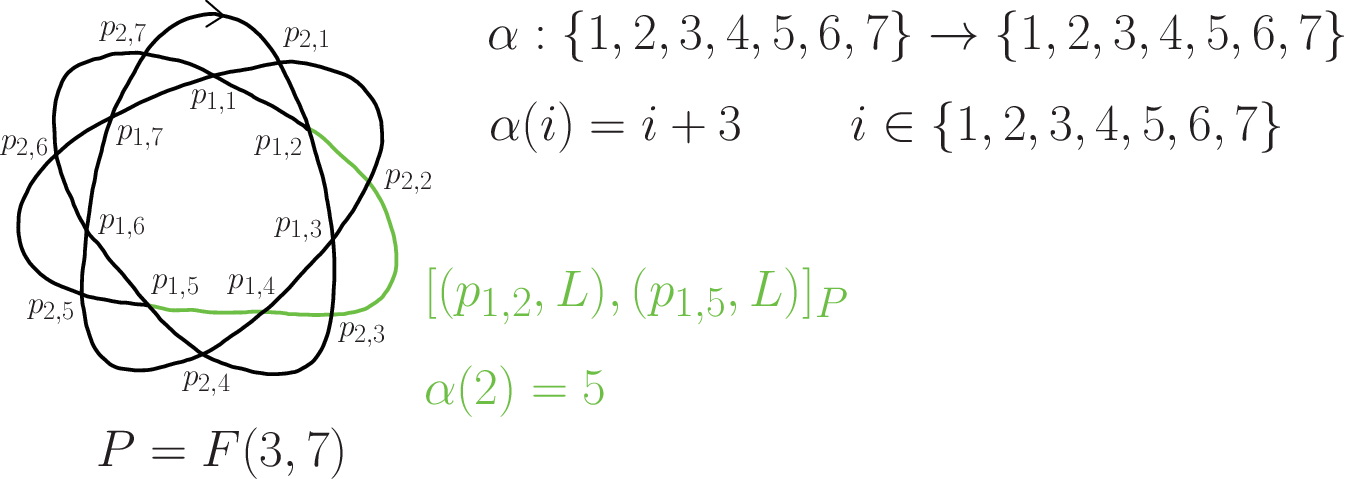}}
      \end{center}
   \caption{An associated-bijection of $F(3,7)$}
  \label{associated-bijection}
\end{figure}

Let $P=P_{1}\cup P_{2}\cup\cdots\cup P_{\mu}$ be an oriented $\mu$-component link shadow and $\varphi:{\mathbb S}_{1}^{1}\cup{\mathbb S}_{2}^{1}\cup\cdots\cup{\mathbb S}_{\mu}^{1}\to{\mathbb R}^{2}$ an underlying generic immersion of $P$. 
Let $p$ and $q$ be crossing points of $P$. 
Suppose that both $r(p)$ and $r(q)$ (resp. both $l(p)$ and $l(q)$) are on the same circle ${\mathbb S}_{i}^{1}$ for some $i$. Let $[r(p),r(q)]_{{\mathbb S}_{i}^{1}}$ (resp. $[l(p),l(q)]_{{\mathbb S}_{i}^{1}}$) be an oriented simple arc or a circle in ${\mathbb S}_{i}^{1}$ with initial point $r(p)$ (resp. $l(p)$) and terminal point $r(q)$ (resp. $l(q)$). In case $p=q$, $[r(p),r(q)]_{{\mathbb S}_{i}^{1}}={\mathbb S}_{i}^{1}$ (resp. $[l(p),l(q)]_{{\mathbb S}_{i}^{1}}={\mathbb S}_{i}^{1}$). 
Let $[(p,R),(q,R)]_{P}=\varphi([r(p),r(q)]_{{\mathbb S}_{i}^{1}})$ (resp. $[(p,L),(q,L)]_{P}=\varphi([l(p),l(q)]_{{\mathbb S}_{i}^{1}})$). 
See for example Figure \ref{associated-bijection}. 
Similarly, suppose that both $r(p)$ and $l(q)$ (resp. both $l(p)$ and $r(q)$) are on the same circle ${\mathbb S}_{i}^{1}$ for some $i$. Let $[r(p),l(q)]_{{\mathbb S}_{i}^{1}}$ (resp. $[l(p),r(q)]_{{\mathbb S}_{i}^{1}}$) be an oriented simple arc in ${\mathbb S}_{i}^{1}$ with initial point $r(p)$ (resp. $l(p)$) and terminal point $l(q)$ (resp. $r(q)$). 
Let $[(p,R),(q,L)]_{P}=\varphi([r(p),l(q)]_{{\mathbb S}_{i}^{1}})$ (resp. $[(p,L),(q,R)]_{P}=\varphi([l(p),r(q)]_{{\mathbb S}_{i}^{1}})$).  

Now suppose that $P=P_{1}\cup P_{2}\cup\cdots\cup P_{\mu}$ is a shadow of a closed $n$-braid representing an oriented $\mu$-component link. 
Then we denote $\mathrm{braid}(P)=n$. 
We remember that $P$ is clockwise oriented. 
Let $S(P)=C_{1}\cup C_{2}\cup\cdots\cup C_{n}$ be the union of Seifert circles $C_{1},C_{2},\cdots,C_{n}$ obtained from $P$ by smoothing all crossing points of $P$. 
Then $C_{1},C_{2},\cdots,C_{n}$ are mutually disjoint concentric circles in ${\mathbb R}^{2}$. 
We may assume that $C_{1}$ is innermost and $C_{i}$ and $C_{i+1}$ are next to each other for $i=1,2,\cdots,n-1$. 
Let ${\mathcal C}_{i}(P)$ be the set of all crossing points of $P$ between $C_{i}$ and $C_{i+1}$ and $c_{i}(P)=|{\mathcal C}_{i}(P)|$ for $i=1,2,\cdots,n-1$. 
Then ${\mathcal C}(P)={\mathcal C}_{1}(P)\cup{\mathcal C}_{2}(P)\cup\cdots\cup{\mathcal C}_{n-1}(P)$ and $c(P)=c_{1}(P)+c_{2}(P)+\cdots+c_{n-1}(P)$. 
Suppose $P=\pi(\mathrm{cl}((\beta))$ where $\beta$ is an $n$-braid. Then $c_{i}(P)$ is the number of appearance of $\sigma_{i}$ and $\sigma_{i}^{-1}$ in $\beta$. 
The elements of ${\mathcal C}_{1}(P)$ (resp. ${\mathcal C}_{n-1}(P)$) are said to be innermost (resp. outermost) crossing points of $P$. 
Let $p_{i,1},p_{i,2},\cdots,p_{i,c_{i}(P)}$ be the elements of ${\mathcal C}_{i}(P)$ clockwise arranged in this order for each $i\in\{1,2,\cdots,n-1\}$. We consider their second suffixes modulo $c_i(P)$. 
We set ${\mathcal D}(P)=\varphi^{-1}({\mathcal C}(P))$ and ${\mathcal D}_{i}(P)=\varphi^{-1}({\mathcal C}_{i}(P))$ for each $i\in\{1,2,\cdots,n-1\}$. 
Let ${\mathcal L}(P)$ (resp. ${\mathcal R}(P)$) be the set of all left (resp. right) pre-crossings of $P$. 
Then ${\mathcal D}(P)={\mathcal L}(P)\cup{\mathcal R}(P)$. 
We set ${\mathcal L}_{i}(P)={\mathcal D}_{i}(P)\cap{\mathcal L}(P)$ and ${\mathcal R}_{i}(P)={\mathcal D}_{i}(P)\cap{\mathcal R}(P)$ for each $i\in\{1,2,\cdots,n-1\}$. 
Let $l(p_{i,j})$ be the left pre-crossing of a crossing point $p_{i,j}\in{\mathcal C}_{i}(P)$. 
Suppose that $l(p_{i,j})$ is in ${\mathbb S}_{s}^{1}$. 
Let $l(p_{i,\alpha_{i}(j)})$ be the first element of ${\mathcal L}_{i}(P)$ we encounter when we travel ${\mathbb S}_{s}^{1}$ starting from $l(p_{i,j})$ along the orientation. 
Then we have a bijection $\alpha_{i}:\{1,2,\cdots,c_i(P)\}\to\{1,2,\cdots,c_i(P)\}$. 
This $\alpha_{i}=\alpha_{i}(P)$ is said to be an associated $i$-th bijection of $P$. 
In particular, the $1$-st bijection $\alpha_{1}$ is simply said to be the associated bijection of $P$ and denoted by $\alpha:\{1,2,\cdots,c_1(P)\}\to\{1,2,\cdots,c_1(P)\}$. 
See for example Figure \ref{associated-bijection}. 
The number of orbits of $\alpha_{i}$ is less than or equal to $\mu(P)$.

In a closed braid shadow, a left pre-crossing is a pre-crossing moving to outer Seifert circle and a right pre-crossing is a pre-crossing moving to inner Seifert circle. 
Therefore, a successive pre-crossing of a right pre-crossing in ${\mathcal R}_{1}(P)$ is a left pre-crossing in ${\mathcal L}_{1}(P)$, and a successive pre-crossing of a left pre-crossing in ${\mathcal L}_{n-1}(P)$ is a right pre-crossing in ${\mathcal R}_{n-1}(P)$. 
Therefore we have $c_1(P)\le \mathrm{lr}(P)$ and $c_{n-1}(P)\le \mathrm{lr}(P)$.

\begin{Proposition}\label{proposition-flower-characterization}
Let $n$ and $k$ be positive integers with $n\geq2$. Let $P$ be a closed $n$-braid shadow with $\mathrm{lr}(P)=k$. 
Then the following conditions are equivalent. 

\noindent
\rm{(1)} $c_{1}(P)=c_{n-1}(P)=k$. 

\noindent
\rm{(2)} $P=F(n,k)$. 
\end{Proposition}

\noindent{\bf Proof.} We have seen in Example \ref{example-flower-lr} that $\mathrm{lr}(F(n,k))=k$. 
Since $F(n,k)=\pi(\mathrm{cl}((\sigma_{1}\sigma_{2}\cdots\sigma_{n-1})^{k}))$, 
$c_i(F(n,k))=k$ for every $i\in\{1,2,\cdots,n-1\}$. Thus the condition (2) implies the condition (1). 
Suppose $c_{1}(P)=c_{n-1}(P)=\mathrm{lr}(P)=k$. 
Then we see that a left pre-crossing followed by a right pre-crossing is always in ${\mathcal C}_{n-1}(P)$. 
Then we see that $n-1$ left pre-crossings starting from a left pre-crossing of an innermost crossing point of $P$ are in a row. 
Since $c_{1}(P)=k$, there are $k$ such sequence of $n-1$ left pre-crossings in a row. 
Since no two left pre-crossings are mapped to the same crossing point, the images under $\varphi$ of these $k$ sequences are mutually disjoint. 
Therefore, up to ambient isotopy of ${\mathbb R}^{2}$, each of these sequence corresponds to the shadow of $\sigma_{1}\sigma_{2}\cdots\sigma_{n-1}$. 
Therefore $P$ can be regarded as the shadow of the closure of $(\sigma_{1}\sigma_{2}\cdots\sigma_{n-1})^{k}$. 
Thus we have $P=\pi(\mathrm{cl}((\sigma_{1}\sigma_{2}\cdots\sigma_{n-1})^{k}))=F(n,k)$. 
$\Box$

\vskip 5mm

\begin{figure}[htbp]
      \begin{center}
\scalebox{0.43}{\includegraphics*{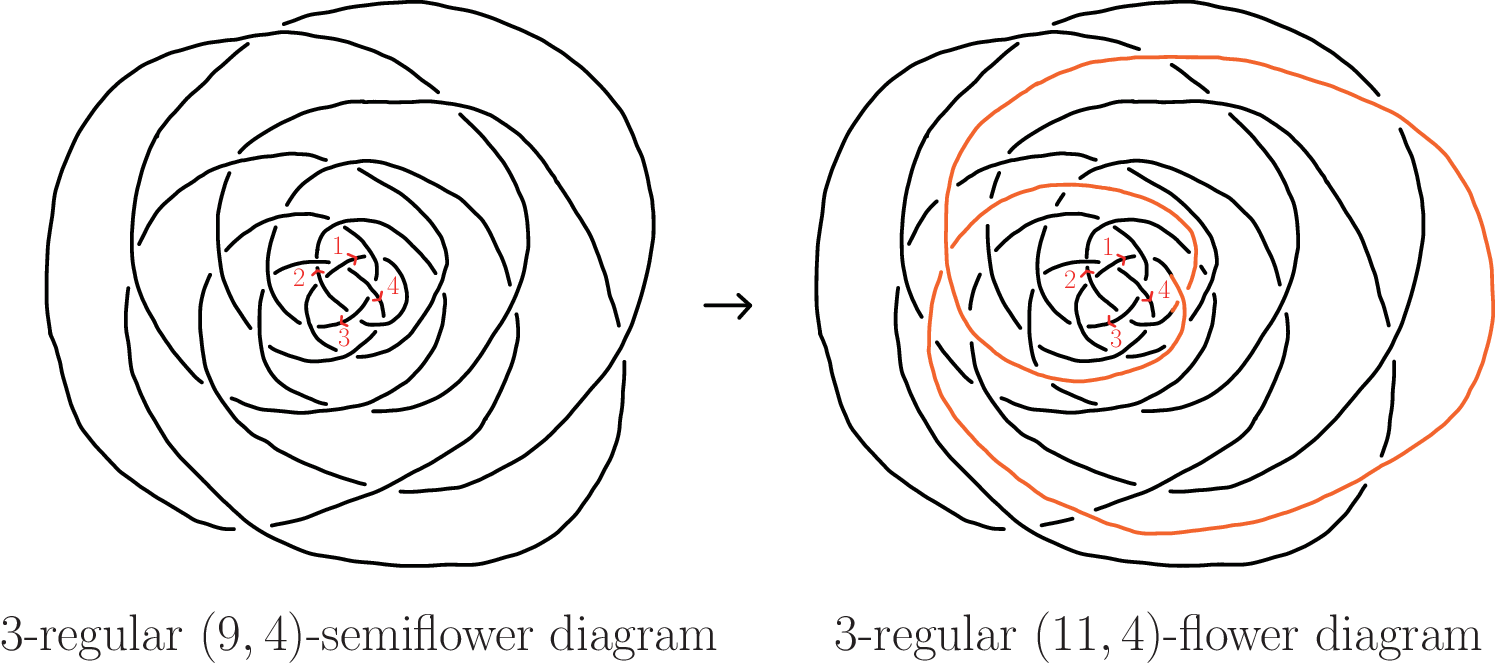}}
      \end{center}
   \caption{From a regular semiflower diagram to a flower diagram}
  \label{semiflower-to-flower}
\end{figure}

A closed $n$-braid shadow $P$ with $\mathrm{lr}(P)=k$ is said to be an {\it $(n,k)$-semiflower} if $P$ is connected and $c_1(P)=k$. A link diagram whose underlying shadow is an $(n,k)$-semiflower is said to be an {\it $(n,k)$-semiflower diagram}. 
See for example Figure \ref{semiflower-to-flower}. 

Let $M=K_{1}\cup K_{2}\cup\cdots\cup K_{\mu}$ be a $\mu$-component oriented link. We say that $M$ is in bridge position if there is a positive integer $k$ such that the critical points of $M$ with respect to $z$-coordinate are exactly $k$ local maxima and exactly $k$ local minima. 
Then there are positive integers $k_{1},k_{2},\cdots,k_{\mu}$ with $k=k_{1}+k_{2}+\cdots+k_{\mu}$ such that $K_{i}$ has exactly $k_{i}$ local maxima for $i=1,2,\cdots,\mu$. Let $\textrm{c-bridge}(M)$ be the minimum of $\max\{k_{1},k_{2},\cdots,k_{\mu}\}$ among all bridge position of $M$.

\begin{Theorem}\label{theorem-semiflower}
Let $M=K_{1}\cup K_{2}\cup\cdots\cup K_{\mu}$ be a $\mu$-component oriented link. 
Suppose that $M$ is in bridge position with exactly $k_{i}$ local maxima of $K_{i}$ for $i=1,2,\cdots,\mu$. 
Put $k=k_{1}+k_{2}+\cdots+k_{\mu}$. 
Let $\alpha:\{1,2,\cdots,k\}\to\{1,2,\cdots,k\}$ be a bijection that has exactly $\mu$ orbits $o_{1},o_{2},\cdots,o_{\mu}$ with the lengths $l(o_{i})=k_{i}$ for $i=1,2,\cdots,\mu$. 
Then there is a positive integer $n$ and an $(n,k)$-semiflower $P$ such that $P$ is a shadow of $M$ and $\alpha$ is the associated bijection of $P$. 
\end{Theorem}

\noindent{\bf Proof of Theorem \ref{theorem-bridge-lr}.} 
By Proposition \ref{proposition-bridge-lr} we have $\mathrm{bridge}(M)\le \mathrm{lr}(M)$. 
By Theorem \ref{theorem-semiflower} $M$ has an $(n,k)$-semiflower $P$ as its shadow for $k=\mathrm{bridge}(M)$. Since $\mathrm{lr}(P)=k$ we have $\mathrm{lr}(M)\le\mathrm{lr}(P)=\mathrm{bridge}(M)$. Thus we have $\mathrm{bridge}(M)=\mathrm{lr}(M)$. 
$\Box$

\vskip 5mm

A closed braid shadow $P$ is said to be {\it regular} if there exist a non-negative integer $j$ such that $\alpha(i)=i+j$ modulo $c_{1}(P)$ for all $i\in\{1,2,\cdots,c_{1}(P)\}$. Then $P$ is said to be $j$-regular.

\begin{Proposition}\label{proposition-flower-regularity}
Let $n$ and $k$ be positive integers with $n\geq2$. Then $F(n,k)$ is $j$-regular where $j$ is a non-negative integer with $n\equiv j\pmod k$. 
\end{Proposition}

\begin{figure}[htbp]
      \begin{center}
\scalebox{0.43}{\includegraphics*{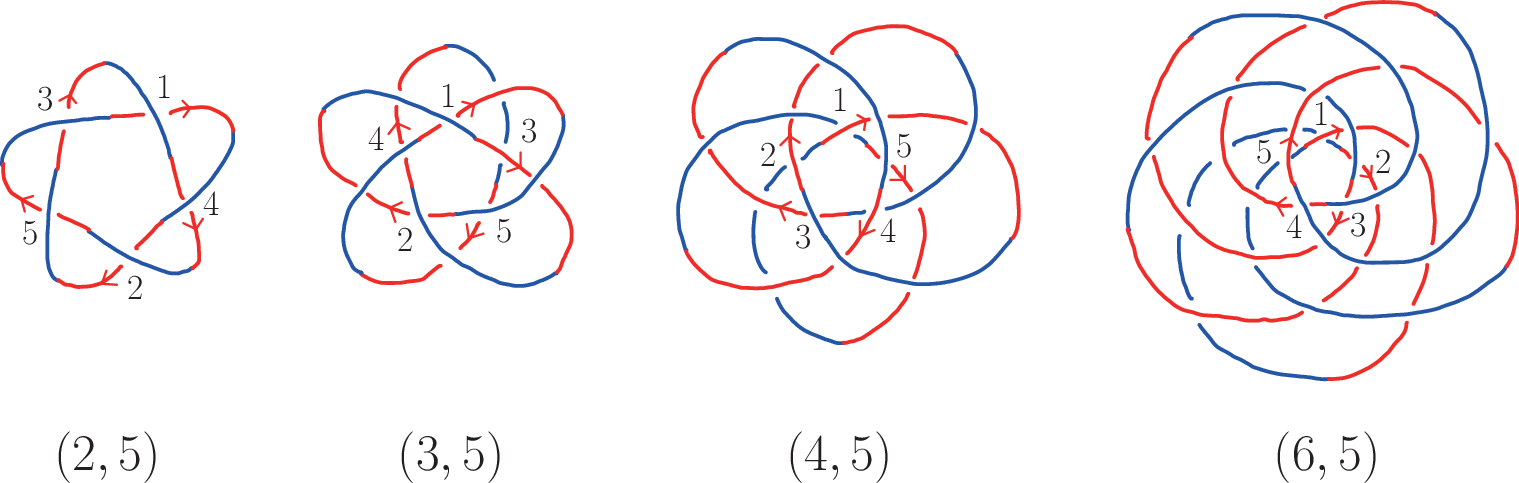}}
      \end{center}
   \caption{Regularity of flower diagrams of ${5_{1}}^*$}
  \label{regularity}
\end{figure}

\noindent{\bf Proof.} Since $F(n,k)$ is symmetric, $F(n,k)$ is $j$-regular for some non-negative integer $j$. 
We will show $n\equiv j\pmod k$. 
We note that $F(n,k)$ rotates around the origin of ${\mathbb R}^{2}$ $n$ times in total. 
Namely $F(n,k)$ rotates $2\pi n=(2\pi/k)(nk)$ degree in total. 
Suppose that $F(n,k)$ is equally decomposed into $k$ immersed arcs. 
Then each of them rotates $2\pi n/k=(2\pi/k)n$ degree. 
Since $F(n,k)$ is $j$-regular we see that $(2\pi/k)n\equiv (2\pi/k)j\pmod {2\pi}$. 
Since $2\pi=(2\pi/k)k$ we have $n\equiv j\pmod k$. 
See for example Figure \ref{regularity}. 
This completes the proof. 
$\Box$

\begin{Proposition}\label{proposition-semiflower}
Let $M$ be an oriented $\mu$-component link and $P$ a shadow of $M$. Suppose that $P$ is a $\mu j$-regular $(m,\mu k)$-semiflower. 
Then there is a positive integer $n$ with $n\equiv j\pmod k$ such that $F(\mu n,\mu k)$ is $\mu j$-regular and it is a shadow of $M$. 
\end{Proposition}

The following theorem is a generalization of Theorem \ref{main-theorem} to oriented links. 
It also contains an additional statement on the choice of $n$. 

\begin{Theorem}\label{theorem-link-flower}
Let $M=K_{1}\cup K_{2}\cup\cdots\cup K_{\mu}$ be an oriented $\mu$-component link. 
Let $k$ be a positive integer with $k\geq\textrm{c-bridge}(M)$. 
Let $j$ be a positive integer with $j<k$ and $\gcd(k,j)=1$. 
Then there is a positive integer $n$ with $n\equiv j\pmod k$ such that $M$ has $F(\mu n,\mu k)$ as its shadow. 
\end{Theorem}

\noindent{\bf Proof.} Let $\alpha:\{1,2,\cdots,\mu k\}\to\{1,2,\cdots,\mu k\}$ be a bijection defined by $\alpha(i)=i+\mu j$ modulo $\mu k$. 
Since we can add trivial local maxima and local minima if necessary, we may suppose that $M$ is in bridge position with exactly $k$ local maxima of $K_{i}$ for $i=1,2,\cdots,\mu$. 
Then by Theorem \ref{theorem-semiflower} there is a positive integer $m$ and an $(m,\mu k)$-semiflower $P$ such that $P$ is a shadow of $M$ and $\alpha$ is the associated bijection of $P$. We note that $P$ is $\mu j$-regular. Then by Proposition \ref{proposition-semiflower} there is a positive integer $n$ with $n\equiv j\pmod k$ such that $F(\mu n,\mu k)$ is a shadow of $M$. 
This completes the proof. 
$\Box$

\begin{Lemma}\label{lemma-semiflower}
Let $P$ be an $(n,k)$-semiflower. 
Then we have 
\[
c_{1}(P)\geq c_{2}(P)\geq\cdots\geq c_{n-1}(P).
\] 
\end{Lemma}

\noindent{\bf Proof.} Suppose that $c_{i}(P)<c_{i+1}(P)$ for some $i\in\{1,2,\cdots,n-2\}$. 
Then there are two crossing points $p_{i+1,j}$ and $p_{i+1,j+1}$ in ${\mathcal C}_{i+1}(P)$ that are mutually successive along the Seifert circle $C_{i+1}$. Namely there are no crossing points in ${\mathcal C}_{i}(P)$ between them along $C_{i+1}$. 
Then $r(p_{i+1,j})$ and $l(p_{i+1,j+1})$ are mutually successive. 
Then we have $\mathrm{lr}(P)\geq k+1$. 
This contradicts to $\mathrm{lr}(P)=k$. 
Therefore we have 
\[
c_{1}(P)\geq c_{2}(P)\geq\cdots\geq c_{n-1}(P). 
\]
$\Box$

\begin{Lemma}\label{lemma-subflower}
Let $m$ and $k$ be positive integers with $k\geq2$. 
Let $P$ be a $(mk,k)$-flower $F(mk,k)$. 
Let $Q$ be a $j$-component subshadow of $P$. 
Then $Q$ is a $(mj,j)$-flower $F(mj,j)$. 
\end{Lemma}

Since $F(mk,k)$ is a standard shadow of an $(mk,k)$-torus link, and its $j$-component sublink is a $(mj,j)$-torus link, the shadow of it should be $F(mj,j)$. In this way the proof seems trivial. However there are some places to be filled out for a complete proof. Instead of filling them out, we will give a different proof as follows.

\vskip 5mm

\noindent{\bf Proof of Lemma \ref{lemma-subflower}.} The case $mk=2$ is easily checked. We may assume $mk\geq3$. 
We will show the case $j=k-1$. Then the general case inductively follows. 
As we have seen in Example \ref{example-flower-lr}, $\mathrm{lr}_{i}(P)=\mathrm{lr}_{i}(F(mk,k))=\frac{k}{k}=1$ for each $i\in\{1,2,\cdots,k\}$. Since $Q$ is a $j$-component subshadow of $P$, we have $\mathrm{lr}(Q)=j=k-1$. 
We note that the closure of the innermost region of $P$ in ${\mathbb R}^{2}$ is a topological $k$-sided polygon. 
The vertices of it is the innermost crossing points in ${\mathcal C}_{1}(P)$. 
The closure of the innermost region of $Q$ in ${\mathbb R}^{2}$ is obtained from that of $P$ by attaching a triangle. 
Therefore it is a topological $(k-1)$-sided polygon. Then we have $c_{1}(Q)=k-1$. 
Similarly we have $c_{m(k-1)-1}(Q)=k-1$. 
Then by Proposition \ref{proposition-flower-characterization} we have $Q=F(mj,j)$. 
$\Box$

\vskip 5mm

Let $P$ be a closed $n$-braid shadow. Let $i$ be an integer with $1\leq i\leq n-1$. Let $P\setminus(i)$ be a closed $n$-braid shadow obtained from $P$ by smoothing all crossing points in ${\mathcal C}_{i}(P)$. 
Let $P(<i)$ and $P(i<)$ be a closed $i$-braid shadow and a closed $(n-i)$-braid shadow respectively characterized by the following conditions. 
\[
P\setminus(i)=P(<i)\cup P(i<),
\] 
$S(P(<i))=C_{1}\cup C_{2}\cup\cdots\cup C_{i}$, and 
$S(P(i<))=C_{i+1}\cup C_{i+2}\cup\cdots\cup C_{n}$. 
Let $i$ and $j$ be integers with $1\leq i<j\leq n-1$. Let $P\setminus(i,j)$ be a closed $n$-braid shadow obtained from $P$ by smoothing all crossing points in ${\mathcal C}_{i}(P)\cup{\mathcal C}_{j}(P)$. 
Let $P(i<j)$ be a closed $(j-i)$-braid shadow characterized by the following condition. 
\[
P\setminus(i,j)=P(<i)\cup P(i<j)\cup P(j<).
\]

Let $P$ be an $(n,k)$-semiflower. 
Then by Lemma \ref{lemma-semiflower} we have
\[
c_{1}(P)\geq c_{2}(P)\geq\cdots\geq c_{n-1}(P).
\] 
Then there is a non-negative integer $g$ and positive integers $i_{1},i_{2},\cdots,i_{g}$ with $2\leq i_{1}<i_{2}<\cdots<i_{g}\leq n-1$ such that 
\begin{gather*}
k=c_{1}(P)=c_{i_{1}-1}(P)>c_{i_{1}}(P)=c_{i_{2}-1}(P)>c_{i_{2}}(P)=c_{i_{3}-1}(P)>\cdots\\
\cdots>c_{i_{g-1}}(P)=c_{i_{g}-1}(P)>c_{i_{g}}(P)=c_{n-1}(P).
\end{gather*}
These numbers $i_{1},i_{2},\cdots,i_{g}$ are said to be the {\it gaps} of $P$.

\begin{Lemma}\label{lemma-semiflower-regularity}
Let $P$ be a $j$-regular $(n,k)$-semiflower and $i_{1},i_{2},\cdots,i_{g}$ the gaps of $P$. 
Then we have the following. 

\noindent
$\mathrm{(1)}$ $P(<i_{1})=F(i_{1},k)$ and it is $j$-regular. Therefore $i_{1}-j$ is a multiple of $k$, 

\noindent
$\mathrm{(2)}$ For each $s\in\{1,2,\cdots,g-1\}$, $P(i_{s}<i_{s+1})=F(i_{s+1}-i_{s},c_{i_{s}}(P))$ and it is $0$-regular. Therefore $i_{s+1}-i_{s}$ is a multiple of $c_{i_{s}}(P)$, 

\noindent
$\mathrm{(3)}$ $P(i_{g}<)=F(n-i_{g},c_{i_{g}}(P))$ and it is $0$-regular. Therefore $n-i_{g}$ is a multiple of $c_{i_{g}}(P)$. 
\end{Lemma}

\noindent{\bf Proof.} By definition of $(n,k)$-semiflower we have $\mathrm{lr}(P)=k$. 
We note that all of the subwords $RL$ in the $\mathrm{LR}$ words of $P$ appear along the innermost Seifert circle of $P$. 
Therefore all of them are also in the $\mathrm{LR}$ words of $P(<i_{1})$. 
Therefore we have $\mathrm{lr}(P(<i_{1}))\geq k$. 
We see that no new subword $RL$ appears in the $\mathrm{LR}$ words of $P(<i_{1})$ by smoothing the crossing points in ${\mathcal C}_{i}(P)$. 
Therefore we have $\mathrm{lr}(P(<i_{1}))=k$. 
Then by Proposition \ref{proposition-flower-characterization} we have $P(<i_{1})=F(i_{1},k)$. 
We will show that it is $j$-regular. 
Let $p_{1},p_{2},\cdots,p_{c_{i_{1}-1}(P)+c_{i_{1}}(P)}$ be the crossing points in ${\mathcal C}_{i_{1}-1}(P)\cup{\mathcal C}_{i_{1}}(P)$ that are arranged in this order along the orientation of the Seifert circle $C_{i_{1}}$. 
We consider their suffixes modulo $c_{i_{1}-1}(P)+c_{i_{1}}(P)$. 
Since $c_{i_{1}-1}(P)>c_{i_{1}}(P)$, there are two successive crossing points $p_{t}$ and $p_{t+1}$ both contained in ${\mathcal C}_{i_{1}-1}(P)$. 
Let $\varphi:{\mathbb S}_{1}^{1}\cup{\mathbb S}_{2}^{1}\cup\cdots\cup{\mathbb S}_{\mu}^{1}\to{\mathbb R}^{2}$ be an underlying generic immersion of $P$. 
Let $p_{1,i}$ be an innermost crossing point of $P$ such that $[(p_{1,i},L),(p_{1,\alpha_{1}(P)(i)},L)]_{P}=[(p_{1,i},L),(p_{1,i+j},L)]_{P}$ contains both $p_{t}$ and $p_{t+1}$. 
Then $[(p_{1,i},L),(p_{1,\alpha_{1}(P)(i)},L)]_{P}=[(p_{1,i},L),(p_{1,\alpha_{1}(P)(i)},L)]_{P(<i_{1})}$. 
Therefore $P(<i_{1})=F(i_{1},k)$ is also $j$-regular and $\alpha_{1}(P)=\alpha_{1}(P(<i_{1}))$. 

To show (2) and (3), we will first show that $P(i_{1}<)$ is a $0$-regular $(n-i_{1},c_{i_{1}}(P))$-semiflower and 
$\mu(P(i_{1}<))=c_{i_{1}}(P)$. 
Let $p_{i_{1}+1,s}$ be a crossing point in ${\mathcal C}_{i_{1}+1}(P)$. 
Let $p_{i_{1},t}$ be a crossing point in ${\mathcal C}_{i_{1}}(P)$ such that $[(p_{i_{1},t},L),(p_{i_{1}+1,s},L)]_{P}$ is a simple arc whose interior contains no crossing points of $P$. 
There is an innermost crossing point $p_{1,u}$ of $P$ such that $[(p_{1,u},L),(p_{1,\alpha_{1}(P)(u)},L)]_{P}=[(p_{1,u},L),(p_{1,u+j},L)]_{P}$ contains $[(p_{1,u},L),(p_{i_{1},t},L)]_{P}$. 
We note that $[(p_{1,u},L),(p_{1,u+j},L)]_{P(<i_{1})}$ is obtained from $[(p_{1,u},L),(p_{i_{1},t},L)]_{P}\cup[(p_{i_{1},t},R),(p_{1,u+j},L)]_{P}$ by an ambient isotopy on a small neighbourhood of the crossing point $p_{i_{1},t}$ corresponding to the smoothing of $p_{i_{1},t}$. 
This implies $\alpha_{1}(P(i_{1}<))(s)=s$. 
Since this holds for every crossing point in ${\mathcal C}_{i_{1}+1}(P)$, we see that $P(i_{1}<)$ is $0$-regular. 
This implies $\mu(P(i_{1}<))\geq c_{i_{1}}(P)$. Since $P(i_{1}<)$ is a semiflower we have $\mu(P(i_{1}<))\leq c_{i_{1}}(P)$. Therefore we have $\mu(P(i_{1}<))=c_{i_{1}}(P)$. 
We now repeat the argument so far to $P(i_{1}<)$. 
Then we have $P(i_{1}<i_{2})=F(i_{2}-i_{1},c_{i_{1}}(P))$ and it is $0$-regular. 
Then we see that $P(i_{2}<)$ is a $0$-regular $(n-i_{2},c_{i_{2}}(P))$-semiflower and therefore $\mu(P(i_{2}<))=c_{i_{2}}(P)$. 
By repeating the argument we have the desired result. 
$\Box$

\vskip 5mm

\noindent{\bf Proof of Proposition \ref{proposition-semiflower}.} Let $P$ be a shadow of $M$ that is a $j$-regular $(m,k)$-semiflower. 
If $P=F(m,k)$ then the proof is completed. 
Suppose that $P$ is not $F(m,k)$. 
Let $i_{1},i_{2},\cdots,i_{g}$ be the gaps of $P$. 
It is sufficient to show that there is a $j$-regular $(n,k)$-semiflower $Q$ that is a shadow of $M$ such that the gaps of $Q$ are $i_{1},i_{2},\cdots,i_{g-1}$. 
Since $P\setminus(i_{g})=P(<i_{g})\cup P(i_{g}<)$ and $P(i_{g}<)=F(m-i_{g},c_{i_{g}}(P))$ is $0$-regular by Lemma \ref{lemma-semiflower-regularity}, we see that $P(<i_{g})$ is also $j$-regular. We note that $m-i_{g}$ is a multiple of $c_{i_{g}}(P)$. Namely $m-i_{g}=a(c_{i_{g}}(P))$ for some positive number $a$. 
By Lemma \ref{lemma-subflower} we see that $F(m-i_{g},c_{i_{g}}(P))$ is a subshadow of $F(a(c_{i_{g-1}}(P)),c_{i_{g-1}}(P))$. 
Therefore we see that a $j$-regular $(n,k)$-semiflower $Q$ with $n=m+a(c_{i_{g}}-c_{i_{g-1}})$ is obtained from $P$ by adding $a(c_{i_{g}}-c_{i_{g-1}})$ curls. Therefore $Q$ is also a shadow of $M$. See for example Figure \ref{semiflower-to-flower}. 
This completes the proof. 
$\Box$

\vskip 3mm

We now prepare a lemma on braid for the proof of Theorem \ref{theorem-semiflower}. 
Let $k$ be a positive integer. Let $H_{k-1}$ be the subgroup of $B_{k}$ generated by $\sigma_{2}^{\pm1},\sigma_{3}^{\pm1},\cdots,\sigma_{k-1}^{\pm1}$. Put $\rho_{k}=\sigma_{1}\sigma_{2}\cdots\sigma_{k-1}$ and $\tau_{k}=\sigma_{1}^{-1}\sigma_{2}^{-1}\cdots\sigma_{k-1}^{-1}$.

\begin{Lemma}\label{lemma-braid}
Let $k$ be a positive integer. Let $b$ be an element of $B_{k}$. 
Then there is a non-negative integer $j$ and a sequence of elements $a_{1},a_{2},\cdots,a_{j}$ of $\{\rho_{k},\tau_{k}\}$ such that $ba_{1}a_{2}\cdots a_{j}$ is an element of $H_{k-1}$. 
\end{Lemma}

\begin{figure}[htbp]
      \begin{center}
\scalebox{0.43}{\includegraphics*{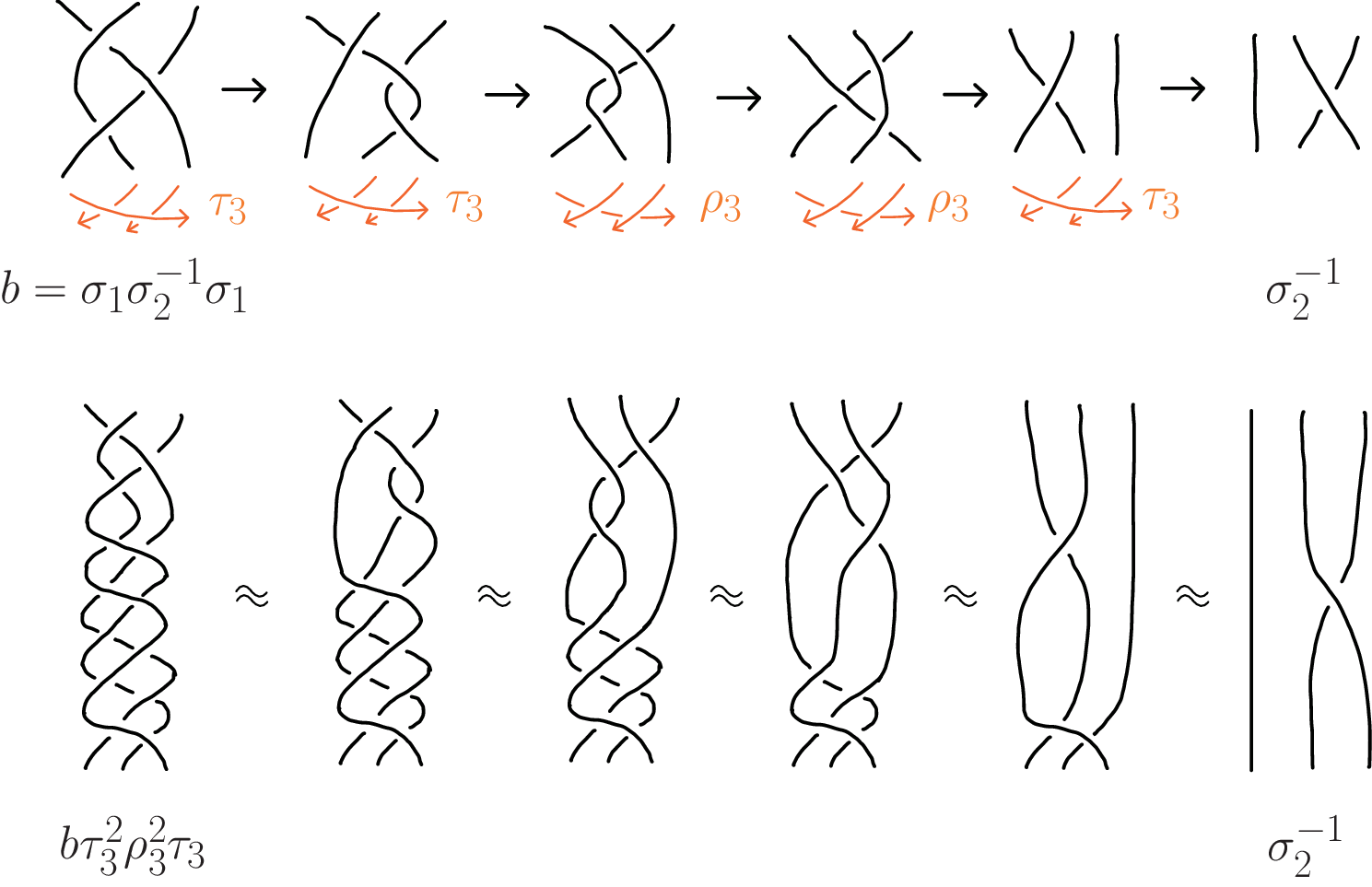}}
      \end{center}
   \caption{A sequence of braid deformation}
  \label{braid-diagram}
\end{figure}

\begin{Example}\label{example-braid-lemma}
{\rm
Let $k=3$. Then $\rho_{3}=\sigma_{1}\sigma_{2}$ and $\tau_{3}=\sigma_{1}^{-1}\sigma_{2}^{-1}$. 
Let $b=\sigma_{1}\sigma_{2}^{-1}\sigma_{1}$ be an element of $B_{3}$. 
Then we have the following. 
\begin{gather*}
b\tau_{3}^{2}\rho_{3}^{2}\tau_{3}
=
\sigma_{1}\sigma_{2}^{-1}\sigma_{1}(\sigma_{1}^{-1}\sigma_{2}^{-1})^{2}(\sigma_{1}\sigma_{2})^{2}\sigma_{1}^{-1}\sigma_{2}^{-1}\\
=
\sigma_{1}\sigma_{2}^{-1}(\sigma_{1}\sigma_{1}^{-1})(\sigma_{2}^{-1}\sigma_{1}^{-1}\sigma_{2}^{-1})\sigma_{1}(\sigma_{2}\sigma_{1}\sigma_{2})\sigma_{1}^{-1}\sigma_{2}^{-1}\\
=\sigma_{1}\sigma_{2}^{-1}(\sigma_{1}^{-1}\sigma_{2}^{-1}\sigma_{1}^{-1})\sigma_{1}(\sigma_{1}\sigma_{2}\sigma_{1})\sigma_{1}^{-1}\sigma_{2}^{-1}
=\sigma_{1}(\sigma_{2}^{-1}\sigma_{1}^{-1}\sigma_{2}^{-1})\sigma_{1}\\
=\sigma_{1}(\sigma_{1}^{-1}\sigma_{2}^{-1}\sigma_{1}^{-1})\sigma_{1}=\sigma_{2}^{-1}.\\
\end{gather*}
See also Figure \ref{braid-diagram}. The upper figure of Figure \ref{braid-diagram} illustrates a sequence of braids $b,b\tau_{3},b\tau_{3}^{2},b\tau_{3}^{2}\rho_{3},b\tau_{3}^{2}\rho_{3}^{2}$ and $b\tau_{3}^{2}\rho_{3}^{2}\tau_{3}$ up to equivalence of braid. 
}
\end{Example}

\begin{figure}[htbp]
      \begin{center}
\scalebox{0.43}{\includegraphics*{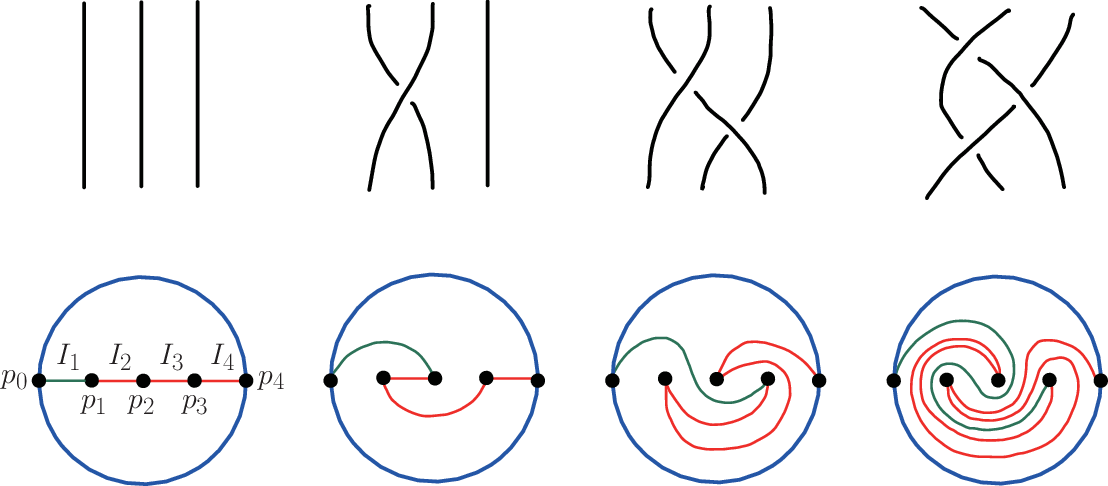}}
      \end{center}
   \caption{A sequence of braids and their curve diagrams}
  \label{curve-diagram}
\end{figure}

We use curve diagrams of braids for the proof of this lemma. Curve diagrams of braids appear, for example, in \cite{F-G-R-R-W}. 
For a simple arc $A$ and distinct points $p$ and $q$ of $A$, the subarc of $A$ bounded by $p$ and $q$ is denoted by $[p,q]_{A}$. 
Let $p_{0}=(-1,0),p_{1},p_{2},\cdots,p_{k},p_{k+1}=(1,0)$ be points in the unit disk ${\mathbb D}^{2}$ in the $xy$-plane ${\mathbb R}^{2}$ lining up on the $x$-axis in this order in an equidistant manner. 
Let $I_{i}$ be a line segment with $\partial I_{i}=\{p_{i-1},p_{i}\}$ for $i\in\{1,2,\cdots,k+1\}$. 
A curve diagram $C(b)$ of an element $b$ of $B_{k}$ is a properly embedded simple arc in ${\mathbb D}^{2}$ containing $\{p_{0},p_{1},p_{2},\cdots,p_{k},p_{k+1}\}$. 
See for example Figure \ref{curve-diagram} where a sequence of $3$-braids $t(3),\sigma_{1},\sigma_{1}\sigma_{2}^{-1},\sigma_{1}\sigma_{2}^{-1}\sigma_{1}$ and their curve diagrams are illustrated. Here $t(n)$ is the trivial element of $B_{n}$. 
Let $C_{i}(b)=[p_{i-1},p_{i}]_{C(b)}$ for $i\in\{1,2,\cdots,k+1\}$. 
Then $C(b)=C_{1}(b)\cup C_{2}(b)\cup\cdots\cup C_{k+1}(b)$. 
There exists an ambient isotopy of ${\mathbb D}^{2}$ pointwisely fixed on $\partial{\mathbb D}^{2}$ sending $I_{i}$ to $C_{i}(b)$ and therefore $I_{1}\cup I_{2}\cup\cdots\cup I_{k+1}$ to $C(b)$. 
The time-trace of $\{p_{1},p_{2},\cdots,p_{k}\}$ under this ambient isotopy is a geometric realization of the braid $b$. 
The permutation $\sigma(b):\{1,2,\cdots,k\}\to\{1,2,\cdots,k\}$ defined by $C_{i}(b)\cap C_{i+1}(b)=\{p_{\sigma(b)(i)}\}$ is the permutation of $b$. We consider curve diagrams up to ambient isotopy of ${\mathbb D}^{2}$ pointwisely fixed on $\partial{\mathbb D}^{2}\cup\{p_{1},p_{2},\cdots,p_{k}\}$. 
A curve diagram $C(t(k))$ of a trivial $k$-braid $t(k)$ is $I_{1}\cup I_{2}\cup\cdots\cup I_{k+1}$ and $C_{i}(t(k))=I_{i}$. 
A simple arc $J\subset\mathrm{int}{\mathbb D}^{2}$ is said to be {\it returning} if $J\cap(I_{2}\cup I_{3}\cup\cdots\cup I_{k})=\partial J=\{p_{1},p_{k}\}$. We give an orientation to $J$ so that $p_{1}$ is the initial point of $J$ and $p_{k}$ is the terminal point of $J$. 
Then $\gamma(J)=J\cup I_{2}\cup I_{3}\cup\cdots\cup I_{k}$ is a simple closed curve oriented by the orientation of $J$. 
We say that $J$ is {\it clockwise} (resp. {\it counterclockwise}) if $\gamma(J)$ is clockwise (resp. counterclockwise) oriented. 
Let $h_{t}:\gamma(J)\to\gamma(J)$ ($t\in[0,1]$) be an isotopic deformation such that $h_{t}(p_{1})\in J$ for each $t\in[0,1]$, $h_{1}(p_{1})=p_{k}$ and $h_{1}(p_{i})=p_{i-1}$ for each $i\in\{2,3,\cdots,k\}$. 
Let $\varphi_{t}:{\mathbb D}^{2}\to{\mathbb D}^{2}$ ($t\in[0,1]$) be an isotopic deformation pointwisely fixed on $\partial{\mathbb D}^{2}$ such that the restriction of $\varphi_{t}$ to $\gamma(J)$ is $h_{t}$. We set $\varphi(J)=\varphi_{1}$. 
Namely $\varphi(J):{\mathbb D}^{2}\to{\mathbb D}^{2}$ is an orientation preserving homeomorphism. 
Then the time-trace of $\{p_{1},p_{2},\cdots,p_{k}\}$ under $\varphi_{t}$ is a geometric realization of the braid $\rho_{k}=\sigma_{1}\sigma_{2}\cdots\sigma_{k-1}$ or the braid $\tau_{k}=\sigma_{1}^{-1}\sigma_{2}^{-1}\cdots\sigma_{k-1}^{-1}$ depending on $J$ is clockwise or counterclockwise. 
Therefore $\varphi(J)(C(b))$ is a curve diagram $C(b\rho_{k})$ of a $k$-braid $b\rho_{k}$ or a curve diagram $C(b\tau_{k})$ of a $k$-braid $b\tau_{k}$ depending on $J$ is clockwise or counterclockwise. 

\vskip 5mm

\noindent{\bf Proof of Lemma \ref{lemma-braid}.} Let $b$ be an element of $B_{k}$ and $C(b)$ a curve diagram of $b$. 
We may suppose that $C(b)$ and $I_{2}\cup I_{3}\cup\cdots\cup I_{k}$ are in general position. 
That is, $C(b)\cap(\mathrm{int}I_{2}\cup\mathrm{int}I_{3}\cup\cdots\cup\mathrm{int}I_{k})$ is a set of finitely many transversal double points. 

First suppose that $C_{1}(b)\cap(I_{2}\cup I_{3}\cup\cdots\cup I_{k})=\{p_{\sigma(b)(1)}\}$. 
Suppose $\sigma(b)(1)>1$. There exists a returning simple arc $J$ with $\mathrm{int}J\cap C_{1}(b)=\emptyset$. 
We note that $(\varphi(J))^{\sigma(b)(1)-1}(C(b))=C(ba_{1}^{\sigma(b)(1)-1})$ is a curve diagram of a $k$-braid $ba_{1}^{\sigma(b)(1)-1}$ where $a_{1}=\rho_{k}$ if $J$ is clockwise and $a_{1}=\tau_{k}$ if $J$ is counterclockwise. 
Then we see that $C_{1}(ba_{1}^{\sigma(b)(1)-1})\cap(I_{2}\cup I_{3}\cup\cdots\cup I_{k})=\{p_{1}\}$. 
Suppose that $C_{1}(ba_{1}^{\sigma(b)(1)-1})$ is ambient isotopic to $I_{1}$ by an ambient isotopy of ${\mathbb D}^{2}$ pointwisely fixed on $\partial{\mathbb D}^{2}\cup I_{2}\cup I_{3}\cup\cdots\cup I_{k}$. Then we see that $ba_{1}^{\sigma(b)(1)-1}$ is an element of $H_{k-1}$ and we are done. 
Suppose that it is not the case. 
Then we see that a closed curve $C_{1}(ba_{1}^{\sigma(b)(1)-1})\cup I_{1}$ is winding several times, say $w$ times, around the point $p_{k}$. 
We note that there exist returning simple arcs $J^{+}$ and $J^{-}$ with $\mathrm{int}J^{+}\cap C_{1}(ba_{1}^{\sigma(b)(1)-1})=\mathrm{int}J^{-}\cap C_{1}(ba_{1}^{\sigma(b)(1)-1})=\emptyset$ such that $J^{+}$ is clockwise and $J^{-}$ is counterclockwise. 
Therefore there exists $a_{2}\in\{\rho_{k},\tau_{k}\}$ such that $C_{1}(ba_{1}^{\sigma(b)(1)-1}a_{2}^{wk})$ is ambient isotopic to $I_{1}$ by an ambient isotopy of ${\mathbb D}^{2}$ pointwisely fixed on $\partial{\mathbb D}^{2}\cup I_{2}\cup I_{3}\cup\cdots\cup I_{k}$. 
Then we see that $ba_{1}^{\sigma(b)(1)-1}a_{2}^{wk}$ is an element of $H_{k-1}$ and we are done. 

\begin{figure}[htbp]
      \begin{center}
\scalebox{0.43}{\includegraphics*{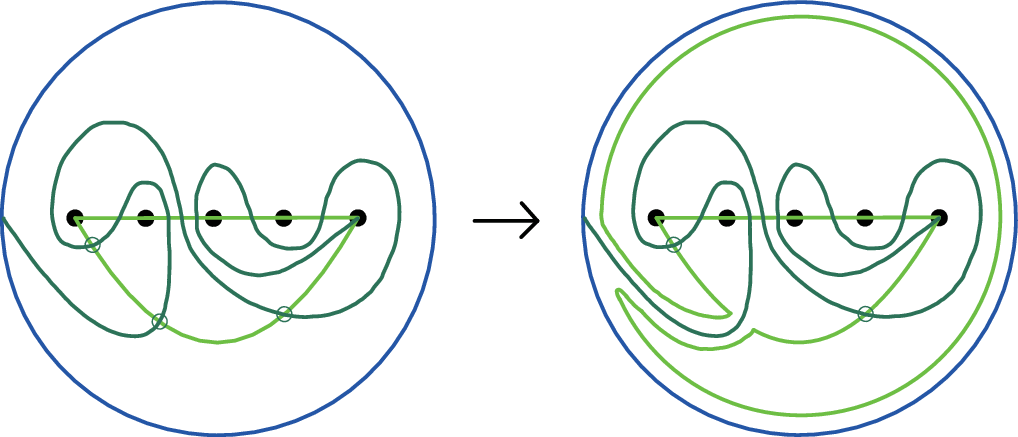}}
      \end{center}
   \caption{Reducing the intersection definitely by one}
  \label{definitely-by-one}
\end{figure}

We now consider the case that $C_{1}(b)\cap(I_{2}\cup I_{3}\cup\cdots\cup I_{k})$ contains more points than $p_{\sigma(b)(1)}$. 
Let $q_{1}$ be the point in $C_{1}(b)\cap(I_{2}\cup I_{3}\cup\cdots\cup I_{k})$ such that $\mathrm{int}([p_{0},q_{1}]_{C_{1}(b)})\cap(I_{2}\cup I_{3}\cup\cdots\cup I_{k})=\emptyset$. 
Suppose that $q_{1}\in I_{j_{1}}$. 
There exists a returning simple arc $J_{1}$ with $J_{1}\cap([p_{0},q_{1}]_{C_{1}(b)}\cup I_{2}\cup I_{3}\cup\cdots\cup I_{k})=\partial J_{1}=\{p_{1},p_{k}\}$. 
We may suppose that $J_{1}$ is in general position with respect to $C(b)$. 
We see that $(\varphi(J_{1}))^{j_{1}-1}(q_{1})\in J_{1}$ and $(\varphi(J_{1}))^{j_{1}-1}(C(b))=C(ba_{1}^{j_{1}-1})$ where $a_{1}=\rho_{k}$ if $J_{1}$ is clockwise and $a_{1}=\tau_{k}$ if $J_{1}$ is counterclockwise. 
We note that $(\varphi(J_{1}))^{j_{1}-1}(C_{1}(b))=C_{1}(ba_{1}^{j_{1}-1})$. 
Let $q_{2}$ be the point in $C_{1}(ba_{1}^{j_{1}-1})\cap(I_{2}\cup I_{3}\cup\cdots\cup I_{k})$ such that $\mathrm{int}([p_{0},q_{2}]_{C_{1}(ba_{1}^{j_{1}-1})})\cap(I_{2}\cup I_{3}\cup\cdots\cup I_{k})=\emptyset$. 
We will show that there exists a returning simple arc $J_{2}$ with $J_{2}\cap([p_{0},q_{2}]_{C_{1}(ba_{1}^{j_{1}-1})})=\emptyset$ such that 
\[
|J_{2}\cap(\varphi(J_{1}))^{j_{1}-1}(C_{1}(b))|<|J_{1}\cap(\varphi(J_{1}))^{j_{1}-1}(C_{1}(b))|.
\]
To see this, we replace an arc that is a small neighbourhood of $(\varphi(J_{1}))^{j_{1}-1}(q_{1})$ in $J_{1}$ by an arc contained in a small neighbourhood of $(\varphi(J_{1}))^{j_{1}-1}([p_{0},q_{1}]_{C_{1}(b)})\cup\partial{\mathbb D}^{2}$ in ${\mathbb D}^{2}$. We note that this replacement eliminates the crossing point $(\varphi(J_{1}))^{j_{1}-1}(q_{1})$. Repeat this replacement if necessary, we have $J_{2}$ described above. 
See for example Figure \ref{definitely-by-one}.

\begin{figure}[htbp]
      \begin{center}
\scalebox{0.43}{\includegraphics*{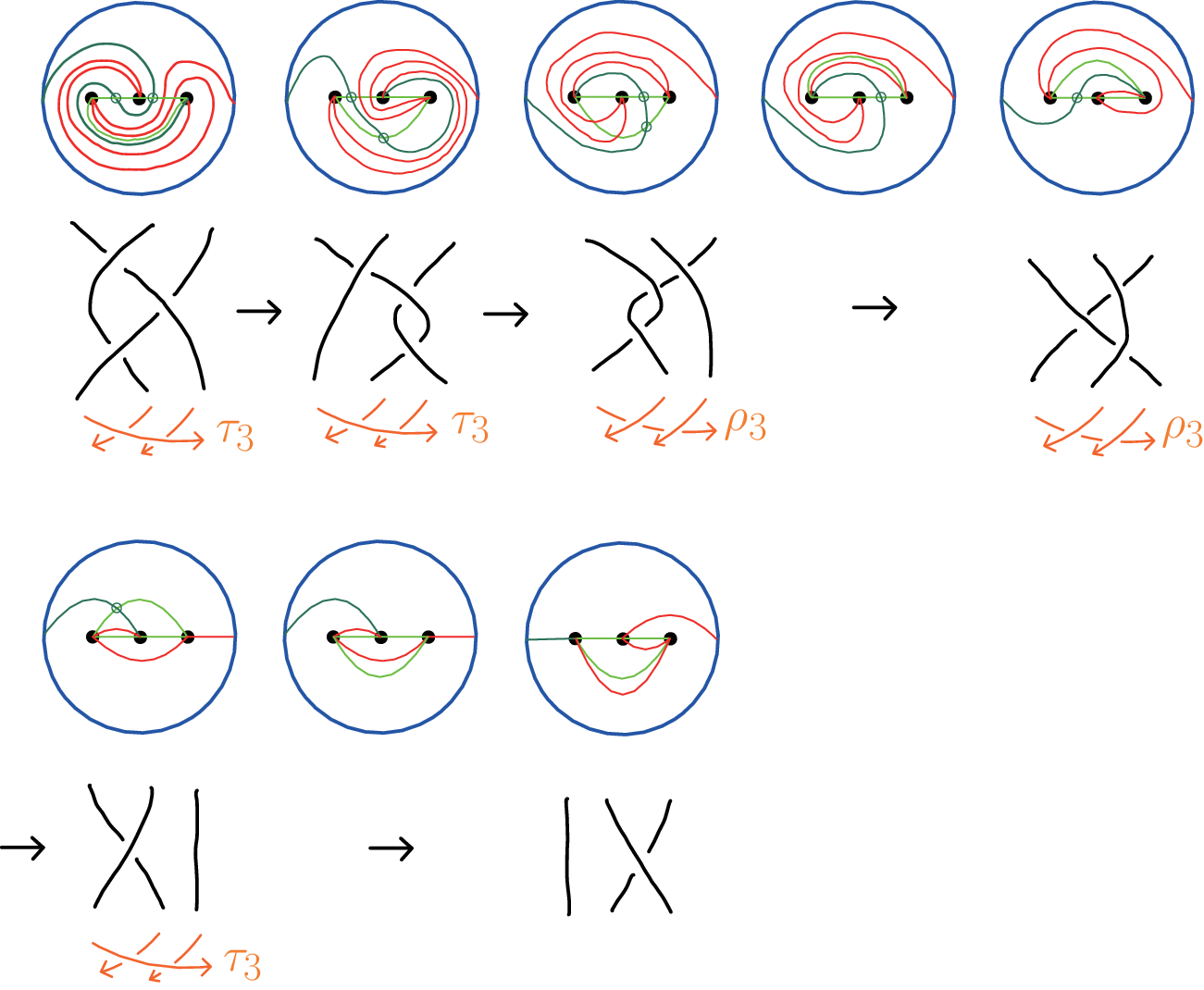}}
      \end{center}
   \caption{A braid deformation}
  \label{braid-deformation}
\end{figure}

We note that 
\begin{gather*}
|C_{1}(b)\cap\gamma(J_{1})|=|(\varphi(J_{1}))^{j_{1}-1}(C_{1}(b)\cap\gamma(J_{1}))|\\
=|(\varphi(J_{1}))^{j_{1}-1}(C_{1}(b))\cap(\varphi(J_{1}))^{j_{1}-1}(\gamma(J_{1}))|=|(\varphi(J_{1}))^{j_{1}-1}(C_{1}(b))\cap\gamma(J_{1})|\\
=|(\varphi(J_{1}))^{j_{1}-1}(C_{1}(b))\cap J_{1}|+|(\varphi(J_{1}))^{j_{1}-1}(C_{1}(b))\cap\mathrm{int}(I_{2}\cup I_{3}\cup\cdots\cup I_{k})|\\
>|(\varphi(J_{1}))^{j_{1}-1}(C_{1}(b))\cap J_{2}|+|(\varphi(J_{1}))^{j_{1}-1}(C_{1}(b))\cap\mathrm{int}(I_{2}\cup I_{3}\cup\cdots\cup I_{k})|\\
=|(\varphi(J_{1}))^{j_{1}-1}(C_{1}(b))\cap\gamma(J_{2}))|.
\end{gather*}
Now suppose that $q_{2}\neq\sigma(ba_{1}^{j_{1}-1})(1)$. 
Suppose that $q_{2}\in I_{j_{2}}$. 
Then by repeating the process above, we have a curve diagram $(\varphi(J_{2}))^{j_{2}-1}\circ(\varphi(J_{1}))^{j_{1}-1}(C(b))$ of a $k$-braid $b(a_{1})^{j_{1}-1}(a_{2})^{j_{2}-1}$ with $a_{1},a_{2}\in\{\rho_{k},\tau_{k}\}$ and a simple closed curve $\gamma(J_{3})=J_{3}\cup I_{2}\cup I_{3}\cup\cdots\cup I_{k}$ such that 
\[
|(\varphi(J_{1}))^{j_{1}-1}(C_{1}(b))\cap\gamma(J_{2})|>|(\varphi(J_{2}))^{j_{2}-1}\circ(\varphi(J_{1}))^{j_{1}-1}(C_{1}(b))\cap\gamma(J_{3})|.
\]
Therefore, repeating the process as much as we need, we have a curve diagram $C(ba_{1}a_{2}\cdots a_{j})$ of a $k$-braid $ba_{1}a_{2}\cdots a_{j}$ with $a_{1},a_{2},\cdots,a_{j}\in\{\rho_{k},\tau_{k}\}$ such that 
\[
C_{1}(ba_{1}a_{2}\cdots a_{j})\cap(I_{2}\cup I_{3}\cup\cdots\cup I_{k})=\{p_{\sigma(ba_{1}a_{2}\cdots a_{j})(1)}\}.
\] 
Thus we have the situation already considered above, and therefore we have the desired result. 
See for example Figure \ref{braid-deformation}. 
This completes the proof. 
$\Box$

\vskip 5mm

Let $R$ be a rectangle on the $xy$-plane ${\mathbb R}^{2}$. 
We denote the perimeter of $R$ by $\partial R$. 
We say that $R$ is {\it straight} if each side of $R$ is parallel to the $x$-axis or the $y$-axis. 
Then we denote the left side (resp. right side) of $R$ by $l(R)$ (resp. $r(R)$) and the top side (resp. bottom side) of $R$ by $t(R)$ (resp. $b(R)$). Then we have $\partial R=l(R)\cup t(R)\cup r(R)\cup b(R)$. 

A {\it corridor} is a union of 5 line segments in ${\mathbb R}^{2}$ 
that can be written as $\partial R\setminus\mathrm{int}I$ for some straight rectangle $R$ in ${\mathbb R}^{2}$ and an interval $I$ with $I\subset\mathrm{int}(b(R))$. Then $\partial I$ is said to be the {\it boundary} of that corridor. 
A line segment in ${\mathbb R}^{2}$ parallel to the $x$-axis is said to be horizontal, and that parallel to the $y$-axis is said to be vertical. 
A link shadow $P$ in ${\mathbb R}^{2}$ is said to be {\it rectangular} if $P$ is a union of finitely many horizontal line segments and vertical line segments. 
A line segment $e$ contained in a rectangular link shadow $P$ is said to be an {\it edge} of $P$ if no line segment in ${\mathbb R}^{2}$ containing $e$ as a proper subset is contained in $P$. 
Then an end point of a vertical (resp. horizontal) edge of $P$ is an end point of a horizontal (resp. vertical) edge of $P$, and the total number of vertical edges of $P$ is equal to that of horizontal edges of $P$. 

Let $R$ be a straight rectangle in ${\mathbb R}^{2}$ and $P$ a link shadow on ${\mathbb R}^{2}$. 
We say that $R$ is {\it proper} with respect to $P$ if $\partial R$ and $P$ intersect transversely at finitely many points other than the vertices of $R$ and the crossing points of $P$. 

Let ${\mathcal G}$ be a fixed straight square on ${\mathbb R}^{2}$. Let ${\mathcal G}_{1}$ and ${\mathcal G}_{2}$ be straight rectangles such that ${\mathcal G}={\mathcal G}_{1}\cup{\mathcal G}_{2}$ and ${\mathcal G}_{1}\cap{\mathcal G}_{2}=r({\mathcal G}_{1})=l({\mathcal G}_{2})$. 
Let ${\mathcal G}_{2,1}$, ${\mathcal G}_{2,2}$ and ${\mathcal G}_{2,3}$ be straight rectangles such that ${\mathcal G}_{2}={\mathcal G}_{2,1}\cup{\mathcal G}_{2,2}\cup{\mathcal G}_{2,3}$, ${\mathcal G}_{2,1}\cap{\mathcal G}_{2,2}=b({\mathcal G}_{2,1})=t({\mathcal G}_{2,2})$ and ${\mathcal G}_{2,2}\cap{\mathcal G}_{2,3}=b({\mathcal G}_{2,2})=t({\mathcal G}_{2,3})$. 

Let $n$ and $k$ be positive integers with $n\geq k$. 
Let $P$ be an oriented rectangular link shadow on ${\mathbb R}^{2}$. 
We consider the following conditions on $P$.

\noindent
(1) All of ${\mathcal G}$, ${\mathcal G}_{1}$, ${\mathcal G}_{2}$, ${\mathcal G}_{2,1}$, ${\mathcal G}_{2,2}$ and ${\mathcal G}_{2,3}$ are proper with respect to $P$. 

\noindent
(2) $P\setminus\mathrm{int}{\mathcal G}$ is a union of mutually disjoint $n$ corridors whose boundaries are contained in $l({\mathcal G})\cup r({\mathcal G})$. 

\noindent
(3) All of horizontal edges of $P$ that have intersection with ${\mathcal G}$ are leftward oriented. 

\noindent
(4) All of vertical edges of $P$ contained in ${\mathcal G}_{2}$ are downward oriented. 

\noindent
(5) There are exactly $k$ vertical edges of $P$ contained in ${\mathcal G}_{2}$. 

\noindent
(6) No horizontal edges of $P$ are entirely contained in ${\mathcal G}_{2}$. 

\noindent
(7) $P\cap l({\mathcal G}_{2,1})=\emptyset$. 

\noindent
(8) $|P\cap r({\mathcal G}_{2,1})|=|P\cap b({\mathcal G}_{2,1})|=|P\cap t({\mathcal G}_{2,3})|=k$. 

\noindent
(9) ${\mathcal G}_{2,1}$ contains exactly $\frac{k(k-1)}{2}$ crossing points of $P$. 

\noindent
(10) For each horizontal edge $e$ of $P$, ${\mathcal G}_{1}\setminus e$ is connected.  

\noindent
(11) All of vertical edges of $P$ contained in ${\mathcal G}_{1}$ are upward oriented. 

\noindent
(12) $\partial(P\setminus\mathrm{int}{\mathcal G})$ is contained in $l({\mathcal G}_{1})\cup r({\mathcal G}_{2,1})\cup r({\mathcal G}_{2,2})$.

\noindent
(13) $|P\cap l({\mathcal G}_{2,3})|=k$. 

\noindent
(14) ${\mathcal G}_{2,3}$ contains exactly $\frac{k(k-1)}{2}$ crossing points of $P$. 

\begin{figure}[htbp]
      \begin{center}
\scalebox{0.3}{\includegraphics*{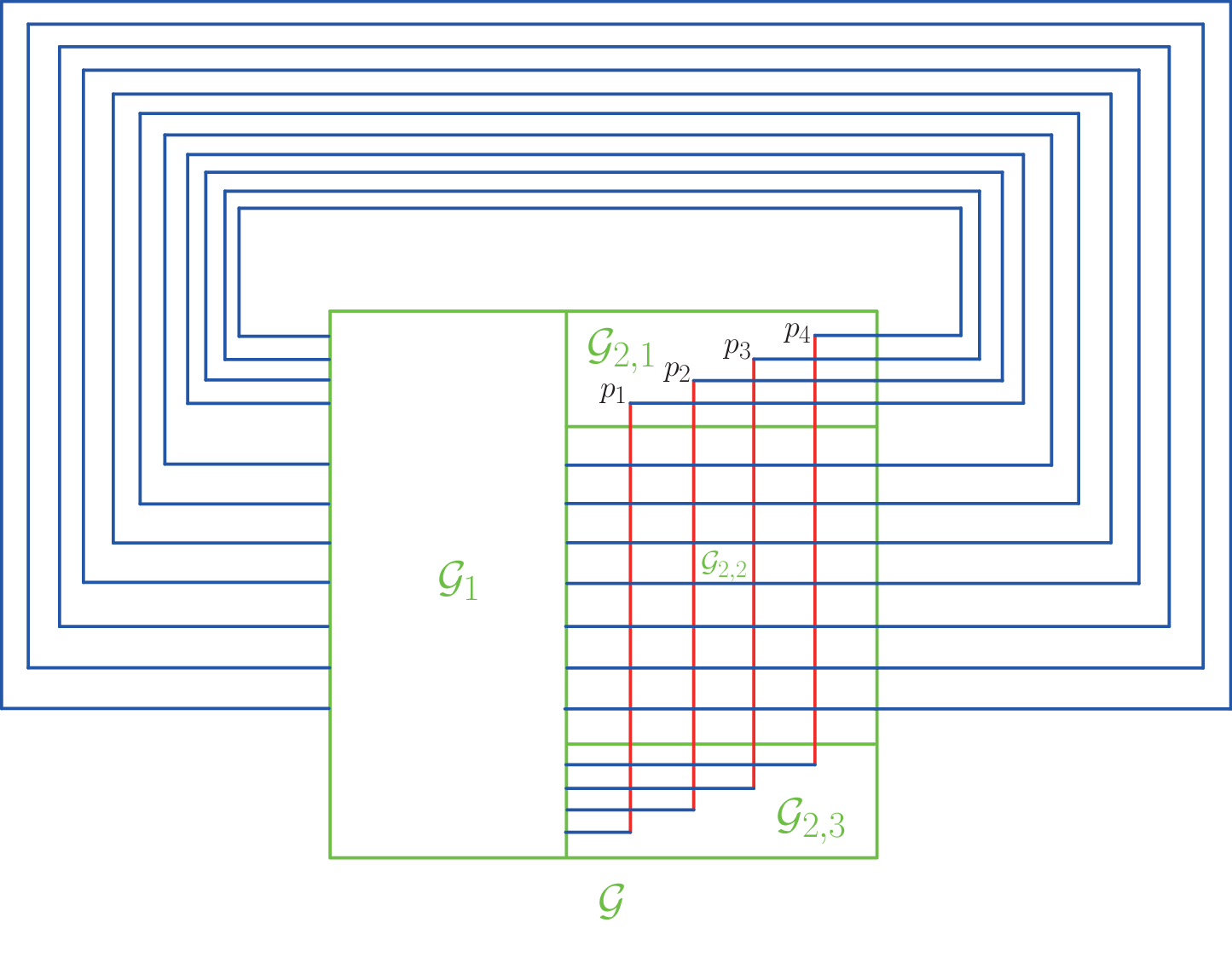}}
      \end{center}
   \caption{An $(11,4)$-corridor shadow}
  \label{corridor}
\end{figure}

\begin{figure}[htbp]
      \begin{center}
\scalebox{0.3}{\includegraphics*{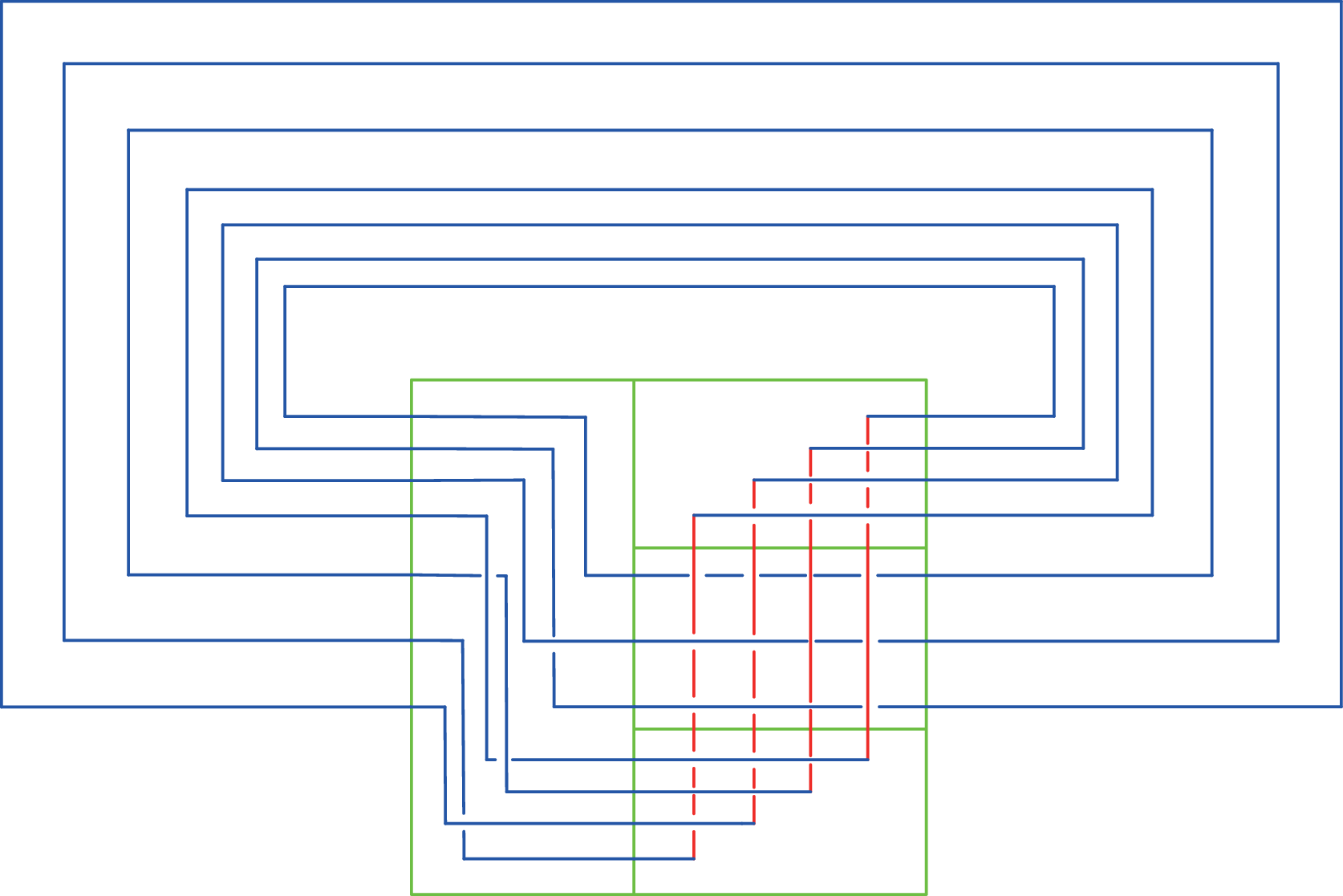}}
      \end{center}
   \caption{A $(7,4)$-corridor diagram of ${3_{1}}^*\#{3_{1}}^*\#{3_{1}}^*$}
  \label{3-trefoils-corridor-shadow}
\end{figure}

\noindent
If $P$ satisfies the conditions (1)-(10) above, then $P$ is said to be an {\it $(n,k)$-pre-corridor shadow}. 
If $P$ satisfies the conditions (1)-(14), then $P$ is said to be an {\it $(n,k)$-corridor shadow}. 
We note that (2) implies $P\cap(t({\mathcal G})\cup b({\mathcal G}))=\emptyset$. 
All of the conditions above also imply $|P\cap r({\mathcal G}_{2,2})|=|P\cap l({\mathcal G}_{2,2})|=n-k$. 
Namely $P\cap{\mathcal G}_{2,2}$ is a union of $k$ vertical line segments and $n-k$ horizontal line segments and ${\mathcal G}_{2,2}$ contains exactly $k(n-k)$ crossing points of $P$. 
By the conditions (4),(5) and (8) we see that the initial points of the vertical edges of $P$ contained in ${\mathcal G}_{2}$ are contained in ${\mathcal G}_{2,1}$ and the terminal points of the vertical edges of $P$ contained in ${\mathcal G}_{2}$ are contained in ${\mathcal G}_{2,3}$. Then by the conditions (9) and (14) we see that the initial points of the vertical edges of an $(n,k)$-corridor shadow $P$ contained in ${\mathcal G}_{2}$ can be set $p_{1}=(x_{1},y_{1}),p_{2}=(x_{2},y_{2}),\cdots,p_{k}=(x_{k},y_{k})$ with $x_{1}<x_{2}<\cdots<x_{k}$ and $y_{1}<y_{2}<\cdots<y_{k}$ and the terminal points of them can be set $q_{1}=(x_{1},y_{1}'),q_{2}=(x_{2},y_{2}'),\cdots,q_{k}=(x_{k},y_{k}')$ with $y_{1}'<y_{2}'<\cdots<y_{k}'$. 
Thus, for a corridor shadow $P$, $P\cap{\mathcal G}_{2}$ is essentially determined by $(n,k)$. However there are a variety of $P\cap{\mathcal G}_{1}$ and therefore there are many $(n,k)$-corridor shadows. 
Let $\alpha:\{1,2,\cdots,k\}\to\{1,2,\cdots,k\}$ be a bijection such that the point in $\{p_{1},p_{2},\cdots,p_{k}\}$ immediately after $p_{i}$ along the orientation of $P$ is $p_{\alpha(i)}$ for each $i\in\{1,2,\cdots,k\}$. This $\alpha$ is said to be an associated bijection of a corridor shadow $P$. 
An $(11,4)$-corridor shadow is illustrated in Figure \ref{corridor}. 
An $(n,k)$-pre-corridor diagram is a diagram of an oriented link whose underlying shadow is an $(n,k)$-pre-corridor shadow. 
In particular, an $(n,k)$-corridor diagram is a diagram whose underlying shadow is an $(n,k)$-corridor shadow. 
A $(7,4)$-corridor diagram is illustrated in Figure \ref{3-trefoils-corridor-shadow}. The associated bijection $\alpha:\{1,2,3,4\}\to\{1,2,3,4\}$ of its underlying $(7,4)$-corridor shadow is given by $\alpha(1)=2,\alpha(2)=3,\alpha(3)=4$ and $\alpha(4)=1$. It is not hard to see that this diagrams is a diagram of a $4$-bridge knot ${3_{1}}^*\#{3_{1}}^*\#{3_{1}}^*$. 

\begin{Lemma}\label{lemma-corridor}
Let $M=K_{1}\cup K_{2}\cup\cdots\cup K_{\mu}$ be a $\mu$-component oriented link and $k_{1},k_{2},\cdots,k_{\mu}$ positive integers. 
Put $k=k_{1}+k_{2}+\cdots+k_{\mu}$. 
Suppose that $M$ is in bridge position with exactly $k_{i}$ local maxima of $K_{i}$ for $i=1,2,\cdots,\mu$. Let $\alpha:\{1,2,\cdots,k\}\to\{1,2,\cdots,k\}$ be a bijection that has exactly $\mu$ orbits $o_{1},o_{2},\cdots,o_{\mu}$ with the length $l(o_{i})=k_{i}$ for $i=1,2,\cdots,\mu$. 
Then there is a positive integer $m$ and an $(m,k)$-corridor shadow $P$ such that $P$ is a shadow of $M$ and $\alpha$ is the associated bijection of $P$. 
\end{Lemma}

\vskip 5mm

\noindent{\bf Proof.} Let $M=K_{1}\cup K_{2}\cup\cdots\cup K_{\mu}$ be a $\mu$-component oriented link in bridge position with exactly $k_{i}$ local maxima of $K_{i}$ with respect to $y$-coordinate for $i=1,2,\cdots,\mu$. 
Let $\alpha:\{1,2,\cdots,k\}\to\{1,2,\cdots,k\}$ be a bijection that has exactly $\mu$ orbits $o_{1},o_{2},\cdots,o_{\mu}$ with the lengths $l(o_{i})=k_{i}$ for $i=1,2,\cdots,\mu$. 
By pulling up (resp. down) the local maxima (resp. minima) of $M$ if necessary, we may assume that all of the local maxima (resp. minima) have the same $y$-coordinate. 
Let $h_{1},h_{2},\cdots,h_{k}$ be the local maxima of $M$ and $l_{1},l_{2},\cdots,l_{k}$ the local minima of $M$. 
By renaming the local maxima if necessary, we may assume the following condition. 
For each $i\in\{1,2,\cdots,\mu\}$, the set of the local maxima of $K_{i}$ is $\{h_{j}\mid j\in o_{i}\}$ and they are arranged in $K_{i}$ along its orientation as $h_{j},h_{\alpha(j)},h_{\alpha^{2}(j)},\cdots,h_{\alpha^{k_{i}-1}(j)}$. 
By renaming the local minima if necessary, we may also assume the following condition. 
For each $i\in\{1,2,\cdots,k\}$, the first local minimum after $h_{i}$ along the orientation of $M$ is $l_{i}$. 
Then by pulling up the local maxima further and by adjusting the scale of $M$ if necessary, we may assume that $M$ satisfies the following conditions. 
The local maxima $h_{1},h_{2},\cdots,h_{k}$ of $M$ have their coordinates as $h_{i}=(\frac{i}{k+1},1,0)$ for $i\in\{1,2,\cdots,k\}$, 
and the set of local minima $\{l_{1},l_{2},\cdots,l_{k}\}$ of $M$ is equal to the set $\{(\frac{1}{k+1},-1,0),(\frac{2}{k+1},-1,0),\cdots,(\frac{k}{k+1},-1,0)\}$. 
For each $i\in\{1,2,\cdots,k\}$, let $a_{i}$ be a simple arc in $M$ with initial point $h_{i}$ and terminal point $l_{i}$, and $b_{i}$ a simple arc in $M$ with initial point $l_{i}$ and terminal point $h_{\alpha(i)}$. 
We set $A=a_{1}\cup a_{2}\cup\cdots\cup a_{k}$ and $B=b_{1}\cup b_{2}\cup\cdots\cup b_{k}$. 
Then we have $M=A\cup B$ and $A\cap B=\partial A=\partial B$. 
We note that $A$ (resp. $B$) is a disjoint union of $k$ simple arcs monotone descending (resp. ascending) with respect to $y$-coordinate. 
Therefore, by deforming $M$ by a $y$-level preserving ambient isotopy of ${\mathbb R}^{3}$ that is pointwisely fixed on the plane $y=1$, we may assume that the set $A$ is a disjoint union of $k$ straight line segments each of which is perpendicular to the plane $y=1$. 

\begin{figure}[htbp]
      \begin{center}
\scalebox{0.43}{\includegraphics*{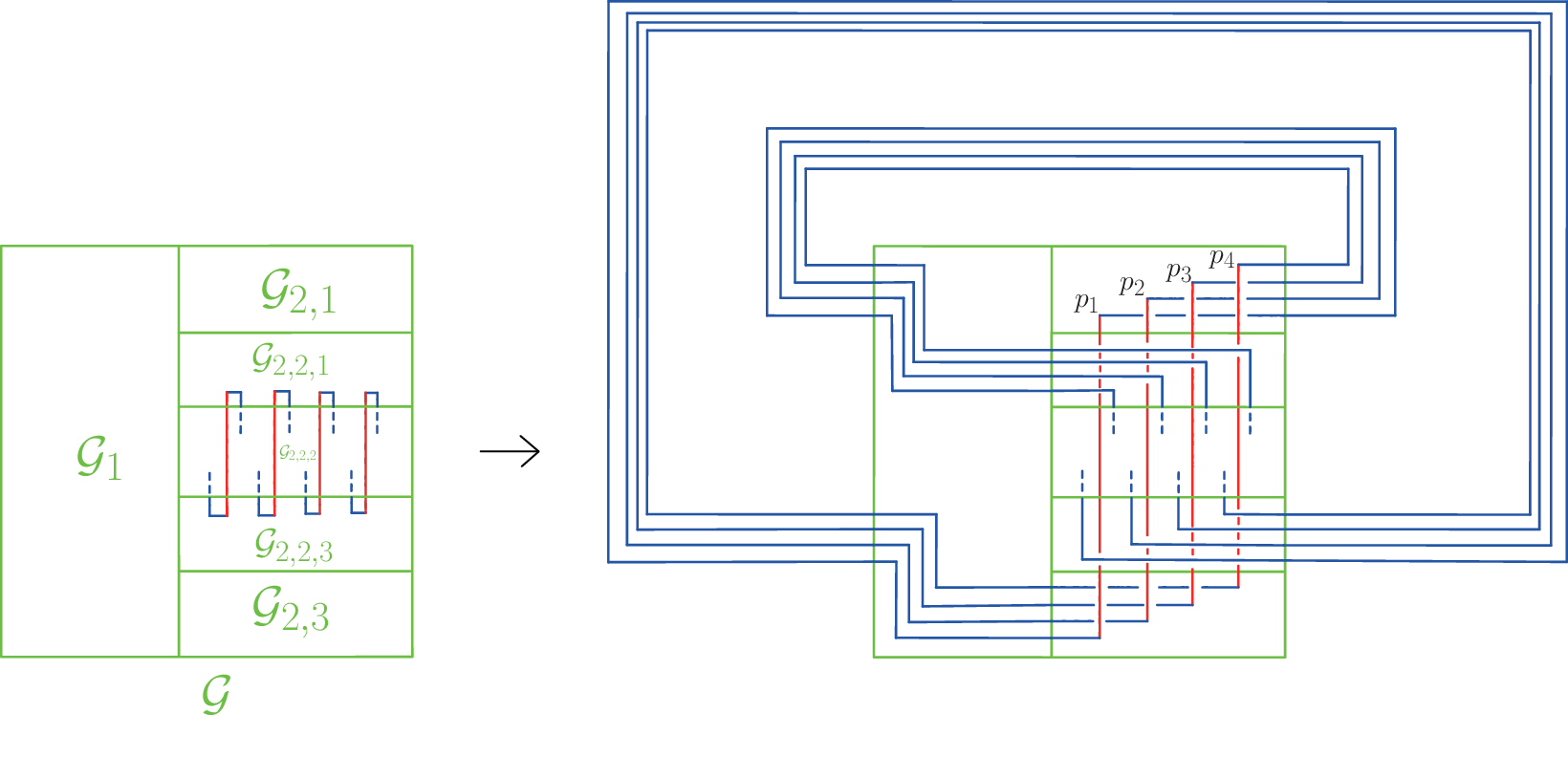}}
      \end{center}
   \caption{A deformation of the neighbourhoods of the local maxima and minima of a bridge presentation of $M$}
  \label{bridge-to-braid}
\end{figure}

We will deform $M$ from this bridge presentation form to a form that has an $(m,k)$-corridor shadow. 
We note that a corridor shadow is a closed braid shadow up to ambient isotopy of ${\mathbb R}^{2}$. 
In this sense, the following deformation is a deformation from a bridge presentation to a braid presentation. 
Some steps of them are similar to that appeared in \cite{Cromwell}. 
Let ${\mathcal G}_{2,2,1}$, ${\mathcal G}_{2,2,2}$ and ${\mathcal G}_{2,2,3}$ be straight rectangles such that ${\mathcal G}_{2,2}={\mathcal G}_{2,2,1}\cup{\mathcal G}_{2,2,2}\cup{\mathcal G}_{2,2,3}$, ${\mathcal G}_{2,2,1}\cap{\mathcal G}_{2,2,2}=b({\mathcal G}_{2,2,1})=t({\mathcal G}_{2,2,2})$ and ${\mathcal G}_{2,2,2}\cap{\mathcal G}_{2,2,3}=b({\mathcal G}_{2,2,2})=t({\mathcal G}_{2,2,3})$. 
We change the scale of $M$ by an orientation preserving Affine transformation of ${\mathbb R}^{3}$ so that the shadow $\pi(M)$ is contained in the interior of ${\mathcal G}_{2,2}$. 
We may further assume that the most part of $\pi(M)$ except the images of small neighbourhoods of the local maxima and the local minima is contained in ${\mathcal G}_{2,2,2}$. 
The case $k=4$ is illustrated in the left of Figure \ref{bridge-to-braid}. 
Then we deform $M$ in a small neighbourhood of $B$ in ${\mathbb R}^{3}$ so that its shadow $\pi(M)$ is rectangular. 
Since $B$ was ascendingly oriented, we may suppose that each vertical edge of $\pi(M)$ other than $\pi(A)$ is ascendingly oriented. 
We say that an edge $e$ of a rectangular shadow $P$ of a link $M$ has an {\it overcrossing} (resp. {\it undercrossing}) of $M$ if $e$ has a crossing $p$ with another edge of $P$ such that $e$ is an over arc (resp. under arc) of $M$ at $p$. 
We may further assume the following conditions. 

\noindent
(1) No two horizontal edges of $\pi(M)$ in ${\mathcal G}_{2,2,2}$ are contained in the same straight line. 

\noindent
(2) None of rightward oriented horizontal edges of $\pi(M)$ has both overcrossings of $M$ and undercrossings of $M$.

\begin{figure}[htbp]
      \begin{center}
\scalebox{0.43}{\includegraphics*{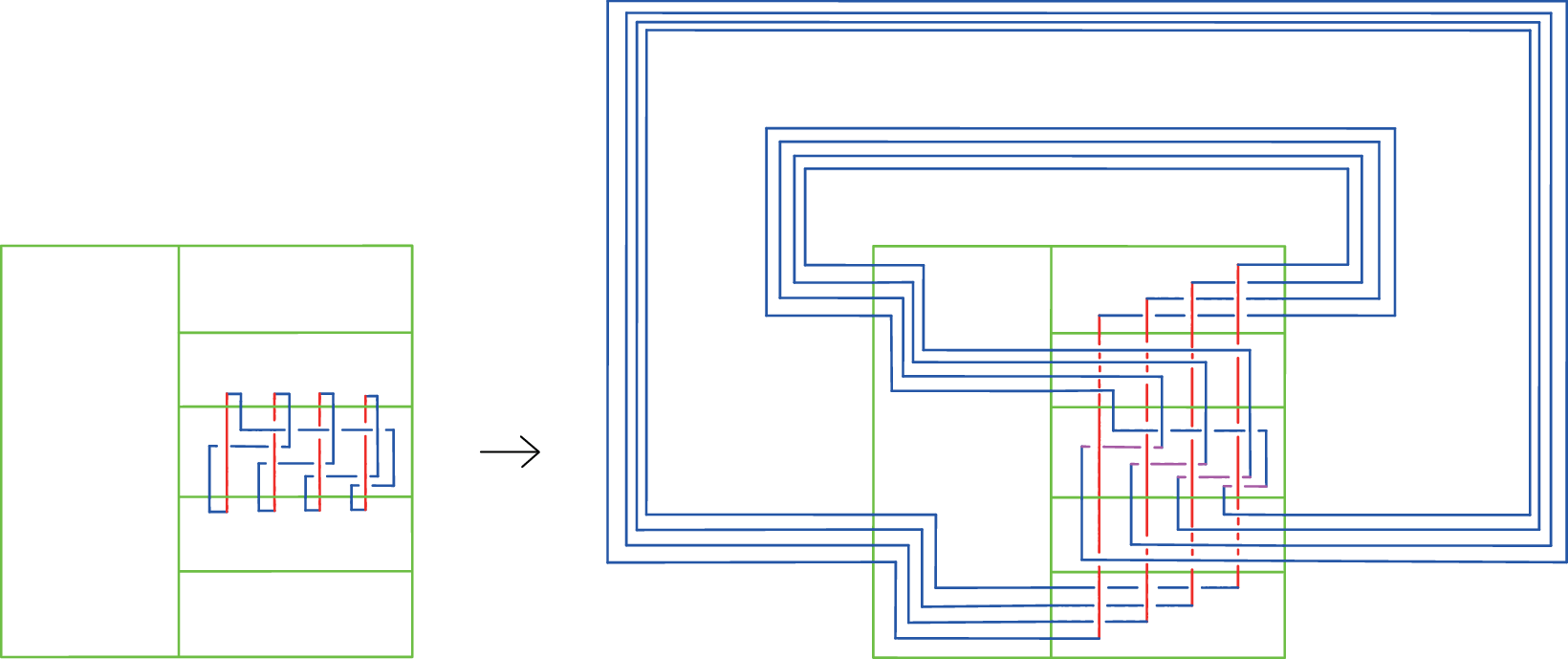}}
      \end{center}
   \caption{A $4$-bridge knot ${3_{1}}^*\#{3_{1}}^*\#{3_{1}}^*$}
  \label{3-trefoils}
\end{figure}

Usually, in a rectangular diagram or grid diagram of a link, a vertical edge is always over a horizontal edge at every crossing points. 
However, we do not need this condition here. Namely, a vertical edge may be under a horizontal edge at some crossing point. 
Then we deform the small neighbourhoods of the local maxima and the local minima so that $\pi(M)$ is as illustrated in the right of Figure \ref{bridge-to-braid}. 
We note that $M\cap\pi^{-1}({\mathcal G}_{2,2,2})$ is unchanged through this deformation. 
We also note that $\pi(M)\setminus\mathrm{int}{\mathcal G}$ is a union of finitely many mutually disjoint corridors. 
In the following deformation of $M$, we always keep this condition. 
A specific example of a $4$-bridge knot ${3_{1}}^*\#{3_{1}}^*\#{3_{1}}^*$ is illustrated in Figure \ref{3-trefoils}.


\begin{figure}[htbp]
      \begin{center}
\scalebox{0.35}{\includegraphics*{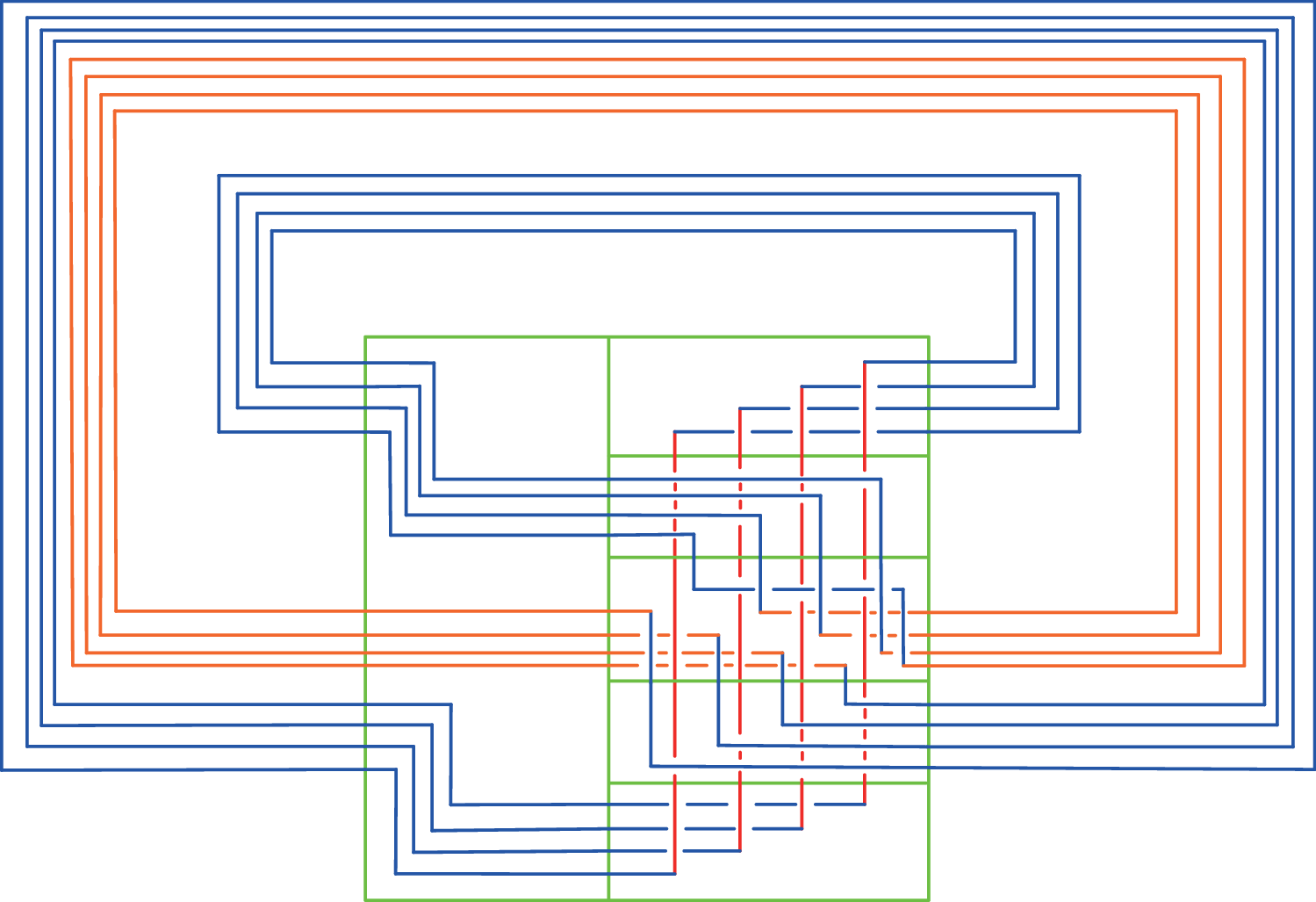}}
      \end{center}
   \caption{A closed braid diagram of ${3_{1}}^*\#{3_{1}}^*\#{3_{1}}^*$}
  \label{from-bridge-to-corridor3}
\end{figure}

Next we replace each rightward oriented horizontal edge of $\pi(M)$ in ${\mathcal G}_{2,2,2}$ by a corridor with the same boundary. 
The condition (2) above assures that this deformation is always possible up to ambient isotopy of $M$. 
Since these edges have mutually different $y$-coordinates, we can take these corridors to be mutually disjoint. 
Then we have a rectangular shadow of $M$ that is a closed braid shadow up to ambient isotopy of ${\mathbb R}^{2}$. 
See for example Figure \ref{from-bridge-to-corridor3}. 

\begin{figure}[htbp]
      \begin{center}
\scalebox{0.35}{\includegraphics*{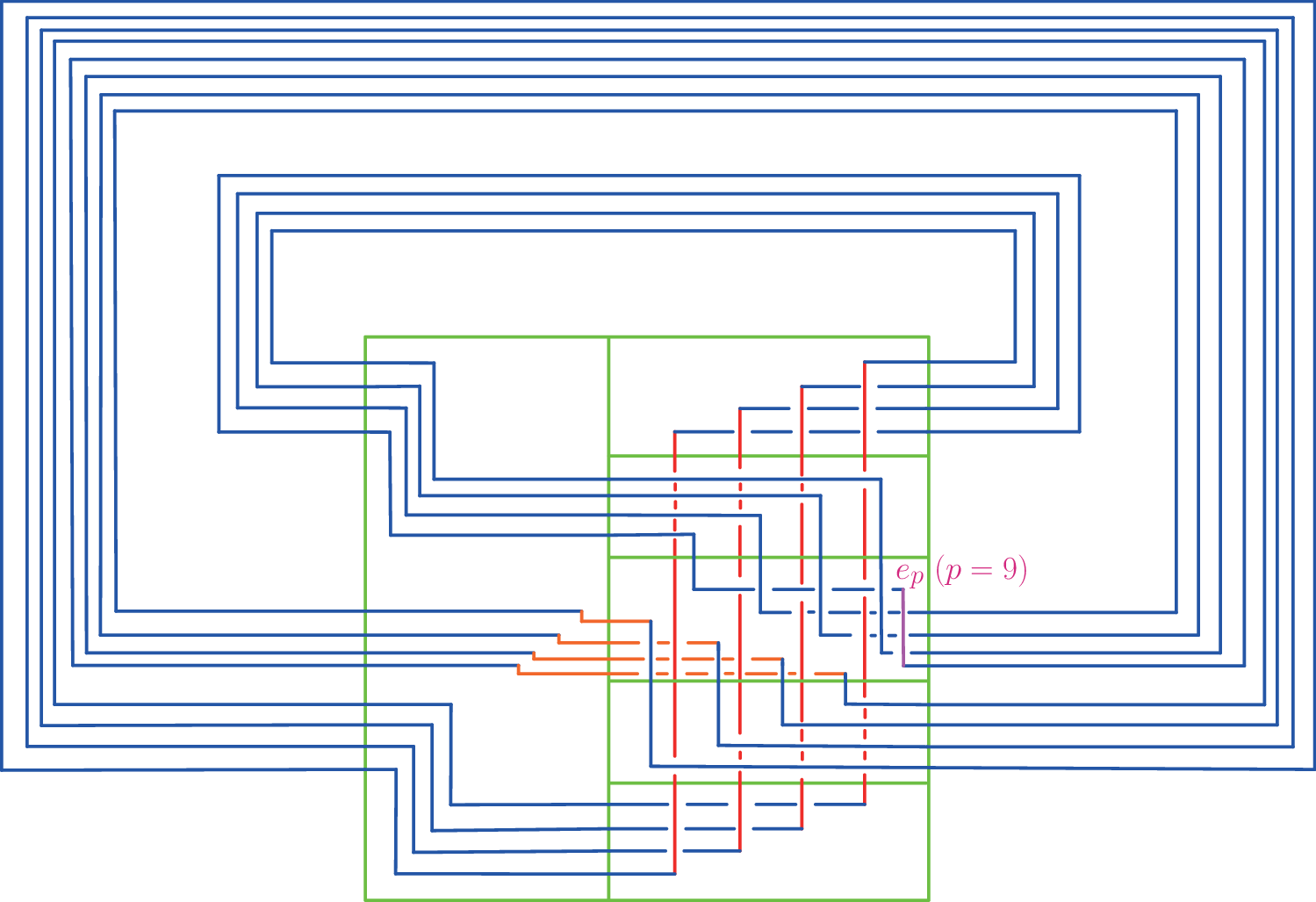}}
      \end{center}
   \caption{A slight deformation}
  \label{from-bridge-to-corridor4}
\end{figure}

We further deform $M\cap\pi^{-1}(\mathrm{int}{\mathcal G})$ slightly so that $\pi(M)$ satisfies the condition (10) of corridor shadow and the following condition. 
If $e_{1}$ and $e_{2}$ are mutually distinct horizontal edges of $\pi(M)$ such that both of them have intersection with ${\mathcal G}_{2,2}$, then they are not contained in the same straight line. 
See for example Figure \ref{from-bridge-to-corridor4}. 
We note that these two conditions are preserved under the following deformation.

\begin{figure}[htbp]
      \begin{center}
\scalebox{0.35}{\includegraphics*{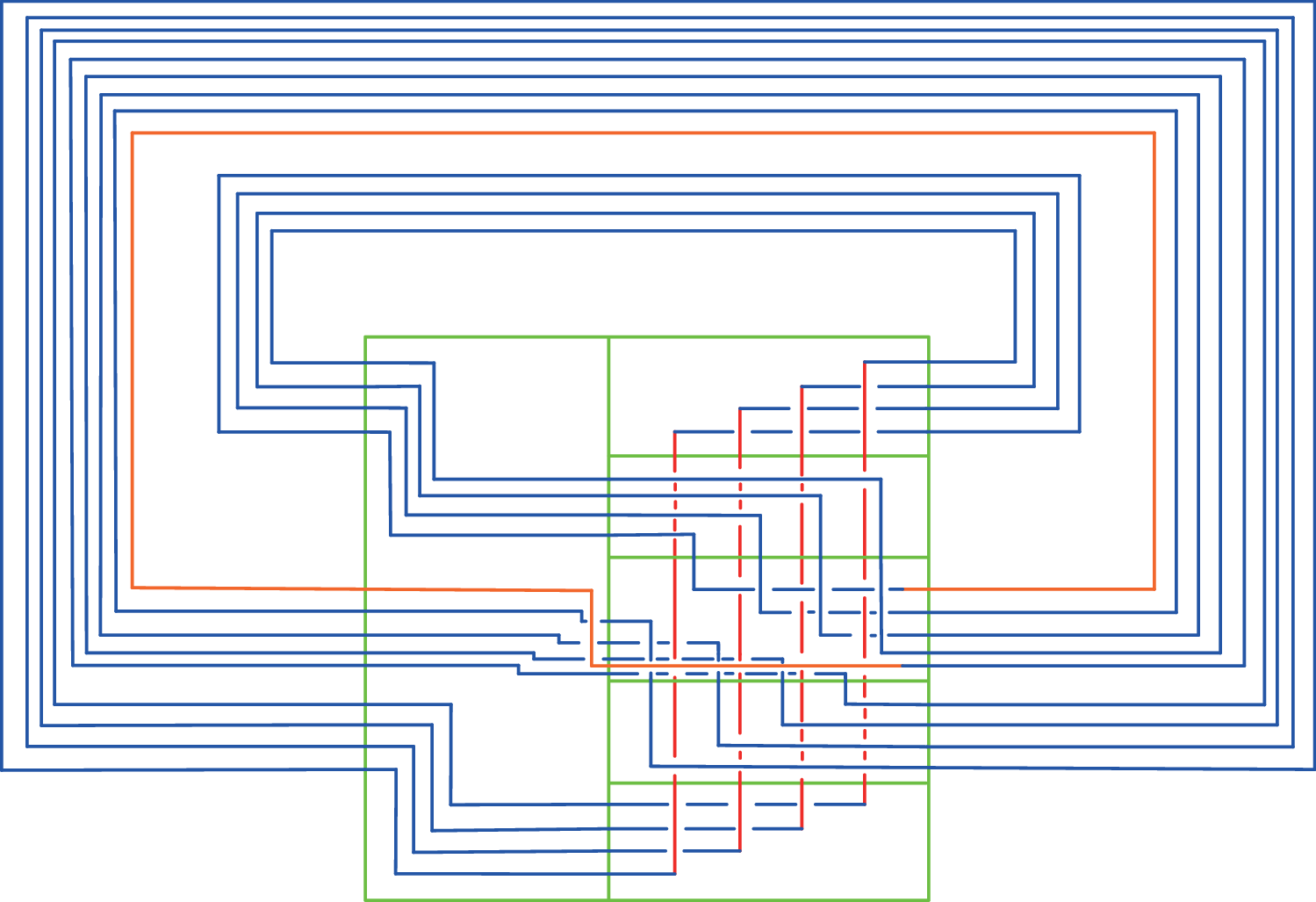}}
      \end{center}
   \caption{A replacement of an ascendingly oriented vertical edge in ${\mathcal G}_{2}$ by a corridor and some line segments}
  \label{from-bridge-to-corridor5}
\end{figure}

\begin{figure}[htbp]
      \begin{center}
\scalebox{0.35}{\includegraphics*{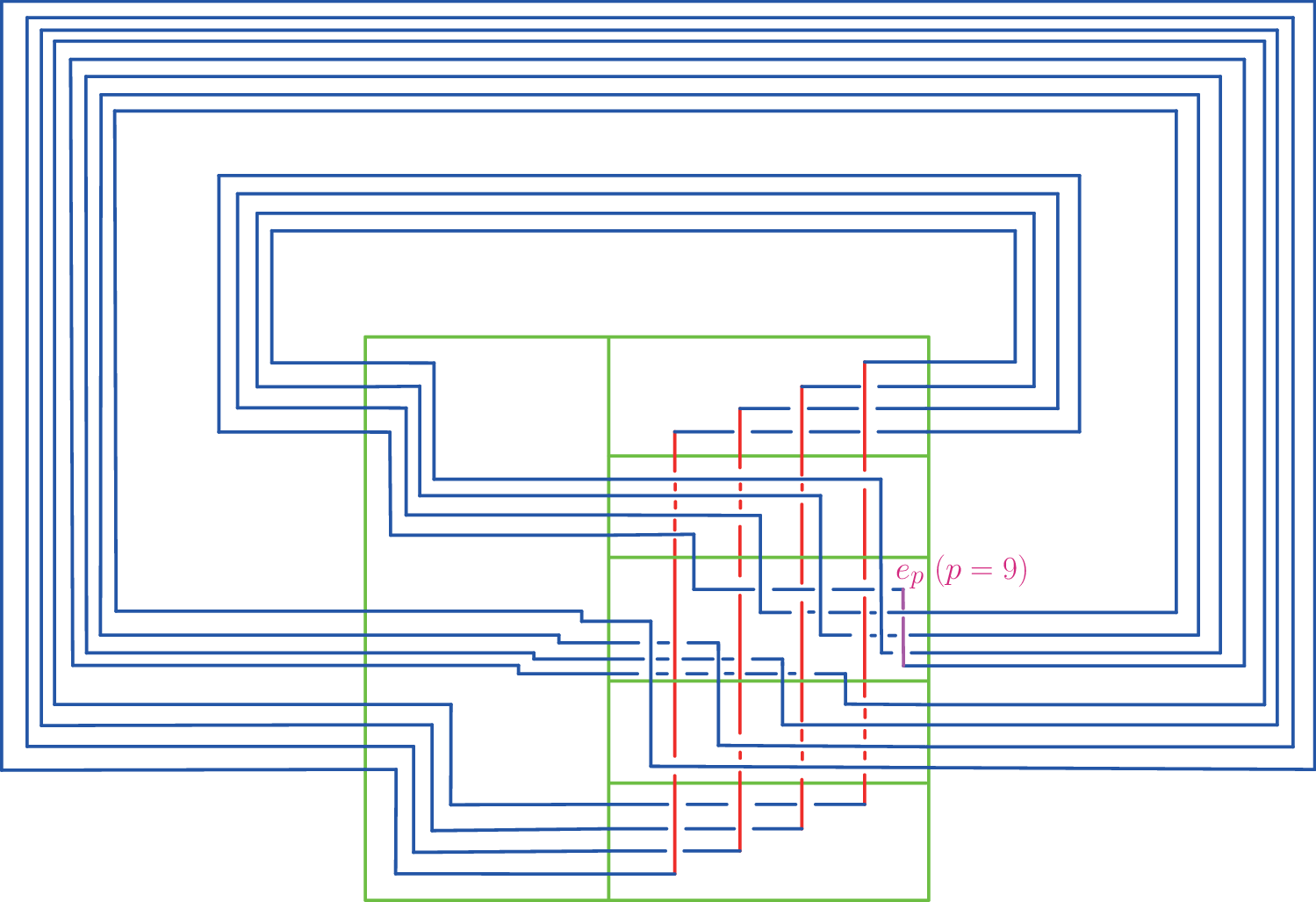}}
      \end{center}
   \caption{A case that $e_{p}$ has both overcrossings and undercrossings}
  \label{from-bridge-to-corridor6}
\end{figure}

\begin{figure}[htbp]
      \begin{center}
\scalebox{0.35}{\includegraphics*{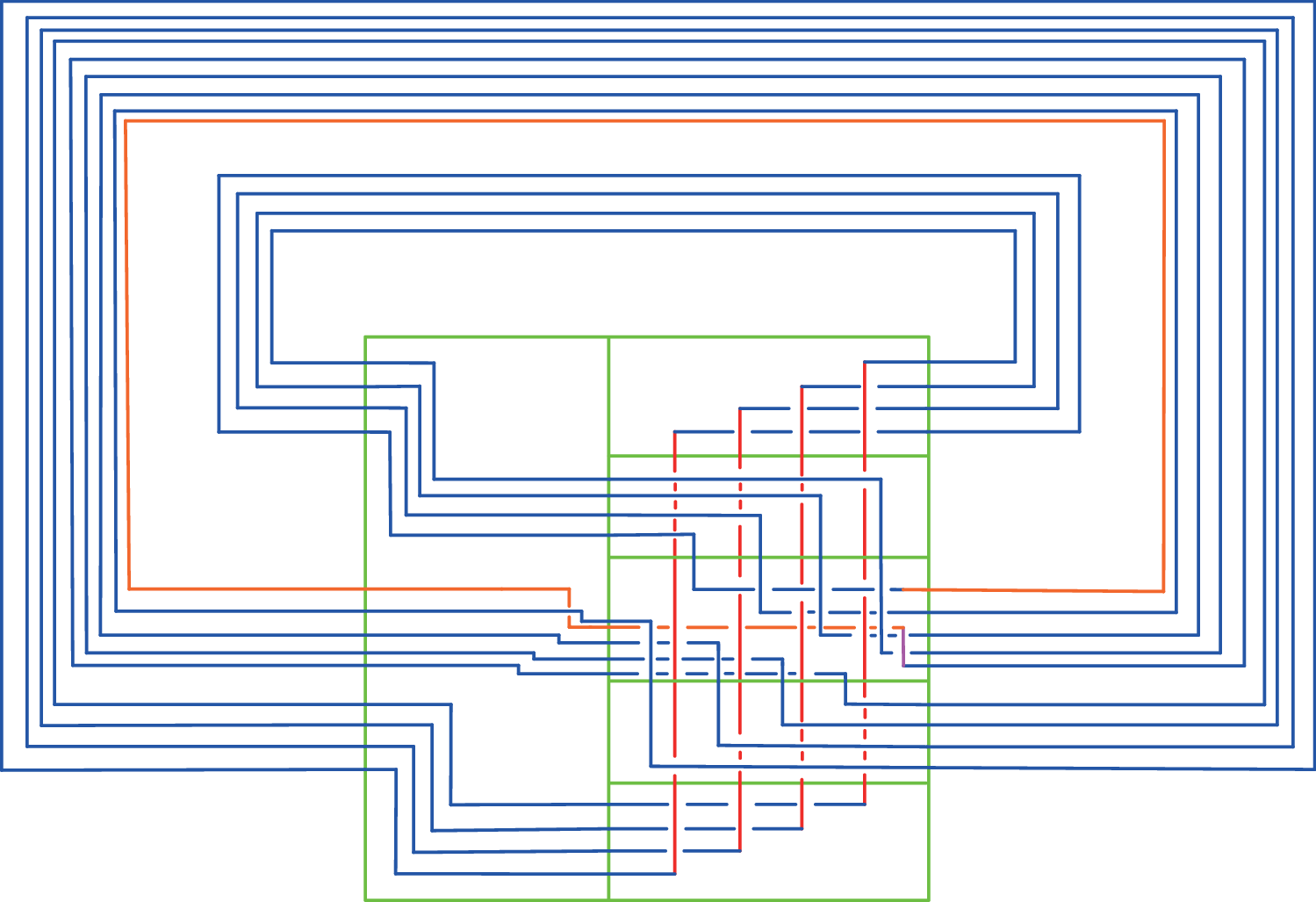}}
      \end{center}
   \caption{A replacement of a part of $e_{p}$}
  \label{from-bridge-to-corridor7}
\end{figure}

\begin{figure}[htbp]
      \begin{center}
\scalebox{0.35}{\includegraphics*{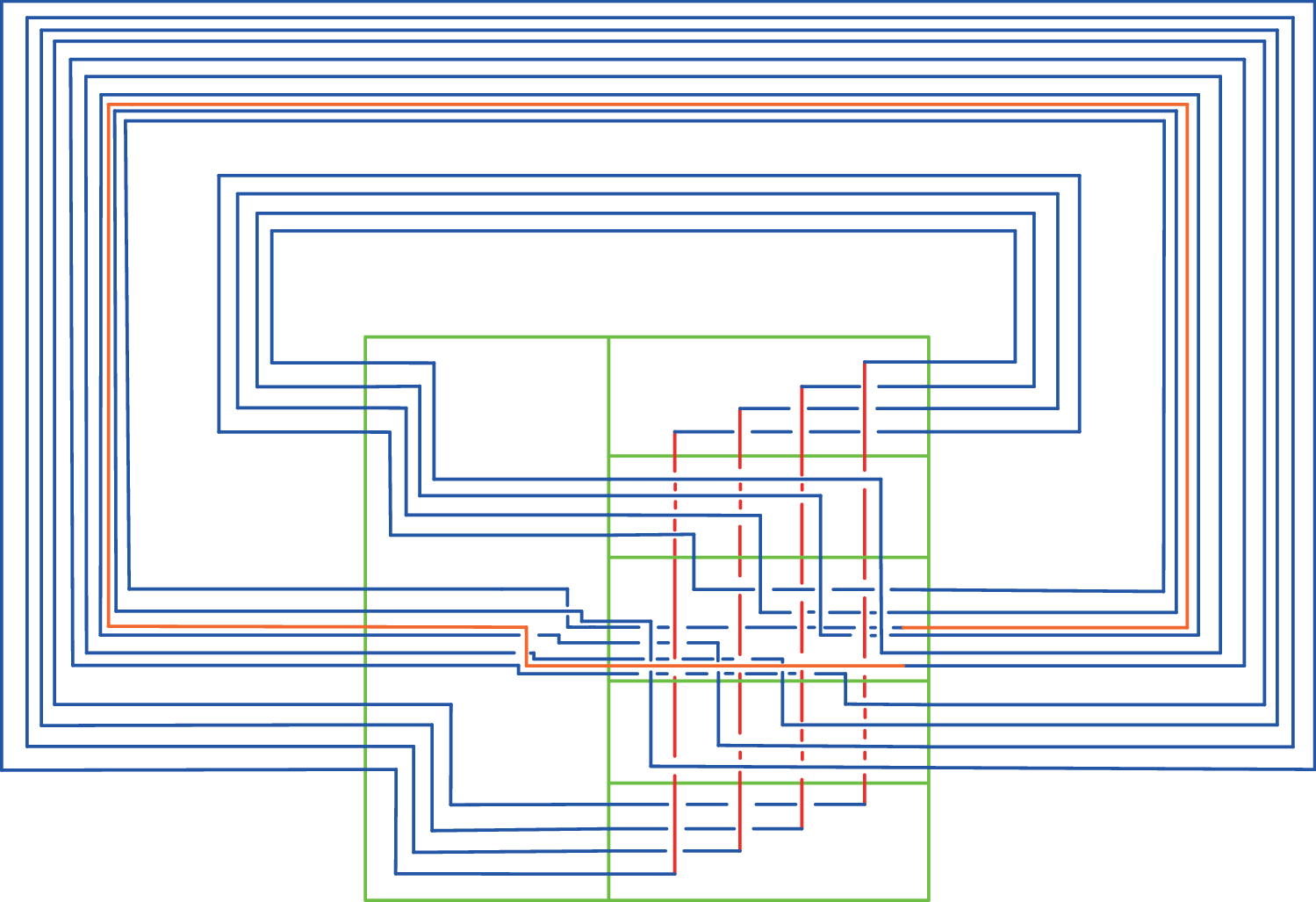}}
      \end{center}
   \caption{A replacement of the rest of $e_{p}$}
  \label{from-bridge-to-corridor8}
\end{figure}

Next we will deform $M$ so that no ascendingly oriented vertical edges of $\pi(M)$ are contained in ${\mathcal G}_{2}$. 
Let $e_{1},e_{2},\cdots,e_{p}$ be the ascendingly oriented vertical edges of $\pi(M)$ contained in ${\mathcal G}_{2}$ such that the $x$-coordinate of $e_{i}$ is smaller than that of $e_{j}$ for $1\leq i<j\leq p$. 
First we will replace $e_{p}$ by a union of corridors in ${\mathbb R}^{2}\setminus\mathrm{int}{\mathcal G}$ and horizontal line segments in ${\mathcal G}$ and vertical edges in ${\mathcal G}_{1}$. 
If $e_{p}$ does not have both overcrossings and undercrossings then a corridor is sufficient. 
For example, in the case illustrated in Figure \ref{from-bridge-to-corridor4}, it is replaced as illustrated in Figure \ref{from-bridge-to-corridor5}. 
In case $e_{p}$ has both overcrossings and undercrossings, we divide $e_{p}$ into two or more vertical line segments each of which does not have both overcrossings and undercrossings, and replace them by corridors of the same number together with some line segments in ${\mathcal G}$. 
For example, in the case illustrated in Figure \ref{from-bridge-to-corridor6}, it is first deformed as illustrated in Figure \ref{from-bridge-to-corridor7}, and then deformed as illustrated in Figure \ref{from-bridge-to-corridor8}. 
Next we replace $e_{p-1}$ in a similar way. We continue these replacements and finally we have an $(m,k)$-corridor shadow $\pi(M)$ for some positive integer $m$. 
$\Box$


\vskip 5mm

\begin{Example}\label{example-3-trefoils-corridor-shadow}
{\rm
Above proof of Lemma \ref{lemma-corridor} only shows the existence of a positive integer $m$ of $(m,k)$-corridor shadow. 
The value of $m$ given in the proof is relatively large. 
The link $M$ may have smaller value of $m$. 
We have shown that a $4$-bridge knot ${3_{1}}^*\#{3_{1}}^*\#{3_{1}}^*$ has a $(7,4)$-corridor diagram illustrated in Figure \ref{3-trefoils-corridor-shadow}. Therefore ${3_{1}}^*\#{3_{1}}^*\#{3_{1}}^*$ has a $(7,4)$-corridor shadow. 
}
\end{Example}

\vskip 5mm

Let $\beta$ be a $k$-braid. 
Let $j$ be a positive integer. 
By $t(j)\sqcup\beta$ (resp. $\beta\sqcup t(j)$) we denote a $(k+j)$-braid obtained from $\beta$ by putting the trivial $j$-braid $t(j)$ on the left (resp. right) of $\beta$. 

Let $\beta$ be a $k$-braid. Suppose that $\beta=t(j)\sqcup\widehat{\beta}$ up to braid equivalence for some $(k-j)$-braid $\widehat{\beta}$. Suppose that $j$ is maximal among all such description of $\beta$. Then we denote $\mathrm{core}(\beta)=k-j$. 

\begin{figure}[htbp]
      \begin{center}
\scalebox{0.38}{\includegraphics*{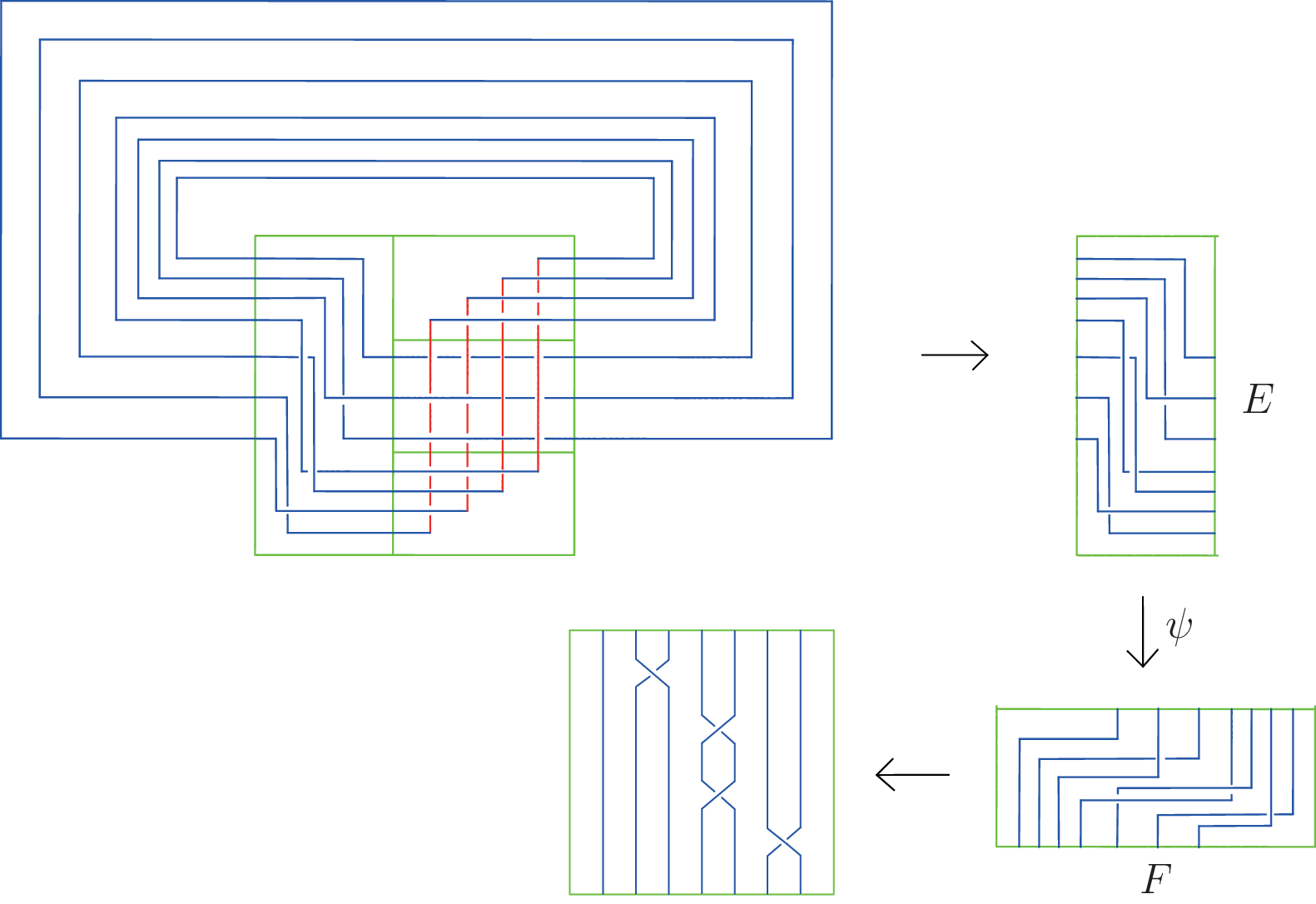}}
      \end{center}
   \caption{An ascending $7$-braid of a $(7,4)$-corridor diagram of ${3_{1}}^*\#{3_{1}}^*\#{3_{1}}^*$}
  \label{3-trefoils-corridor-shadow-to-7-braid}
\end{figure}

Let $P$ be an $(m,k)$-pre-corridor shadow. 
Let $D$ be a $(m,k)$-pre-corridor diagram of an oriented link whose underlying shadow is $P$. 
Let $E$ be the restriction of $D$ to the rectangle ${\mathcal G}_{1}$. 
Let $\psi:{\mathbb R}^{2}\to{\mathbb R}^{2}$ be a $\frac{\pi}{2}$-degree counterclockwise rotation defined by $\psi(x,y)=(-y,x)$ for each $(x,y)\in{\mathbb R}^{2}$. 
Let $F=\psi(E)$ be the diagram on $\psi({\mathcal G}_{1})$ obtained by mapping $E$ by $\psi$ together with over/under crossing information. 
By slightly leaning the horizontal edges of $F$ and by changing the scale of $\psi({\mathcal G}_{1})$, we have a diagram of an $m$-braid $\beta(D)$. 
This braid $\beta(D)$ is said to be an {\it ascending braid} of $D$. 
For example, an ascending $7$-braid of a $(7,4)$-corridor diagram of ${3_{1}}^*\#{3_{1}}^*\#{3_{1}}^*$ illustrated in Figure \ref{3-trefoils-corridor-shadow} is illustrated in Figure \ref{3-trefoils-corridor-shadow-to-7-braid}.

\vskip 5mm

\begin{figure}[htbp]
      \begin{center}
\scalebox{0.33}{\includegraphics*{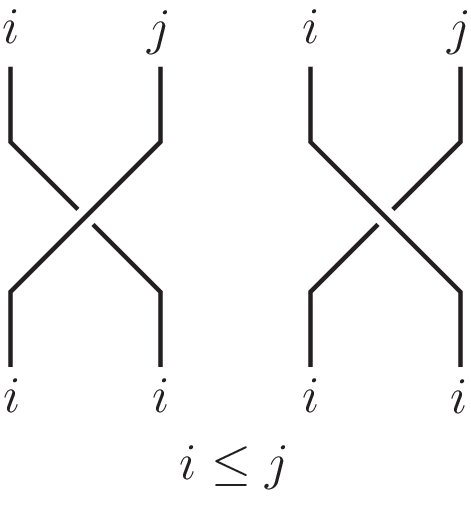}}
      \end{center}
   \caption{Assignment of numbers at a crossing point}
  \label{number-replacement-at-a-crossing}
\end{figure}

\begin{figure}[htbp]
      \begin{center}
\scalebox{0.65}{\includegraphics*{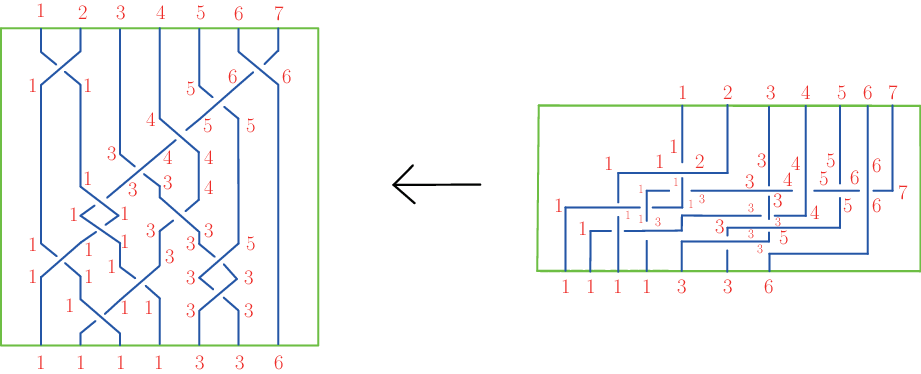}}
      \end{center}
   \caption{An example of an assignment of numbers to a diagram of a braid}
  \label{braid-numbering}
\end{figure}

\noindent{\bf Proof of Theorem \ref{theorem-semiflower}.} By Lemma \ref{lemma-corridor} there is a positive integer $m$ such that $M$ has an $(m,k)$-corridor shadow $P$ whose associated bijection is $\alpha$. 
Let $D$ be the $(m,k)$-corridor diagram of $M$ whose underlying shadow is $P$. 
We note that the ascending braid $\beta(D)$ is an $m$-braid and therefore $\mathrm{core}(\beta(D))\leq m$. 
If $\mathrm{core}(\beta(D))=0$, namely $\beta(D)$ is a trivial braid, then $P=F(m,k)$. 
In the following, we will deform $D$ so that $\mathrm{core}(\beta(D))$ decreases. 
For this diagram of $\beta(D)$, we assign numbers as follows. 
The initial points are numbered $1,2,\cdots,m$ from the left to the right. 
At a crossing point, a larger number is replaced by a smaller number as illustrated in Figure \ref{number-replacement-at-a-crossing}. We continue this numbering to the terminal points. 
Then the numbers assigned to the terminal points are increasing from the left to the right. 
An example of this numbering for a diagram of an ascending braid of another $(7,4)$-corridor diagram of some knot is illustrated in Figure \ref{braid-numbering}.


\noindent
Let $i$ be a number with $i\in\{1,2,\cdots,m\}$. 
By the conditions (10) and (11) of corridor shadow we see that the string of $F=\psi(E)$ that has the $i$-th initial point from the left has the $j$-th terminal point from the left with $j\leq i+k-1$. In particular we see $j<i+k$. By the definition of the assignment of the numbers, we see that the number $i$ never appears on the right side of the vertical line containing the $i$-th initial point from the left. We note that the $(i+k)$-th terminal point from the left is contained in this vertical line. 
These facts imply that the number assigned to the $(i+k)$-th terminal point from the left is not equal to $i$. 
Therefore we see that the number of the terminal points whose assigned numbers are less than or equal to $i$ is less than or equal to $i+k-1$. 

\begin{figure}[htbp]
      \begin{center}
\scalebox{0.65}{\includegraphics*{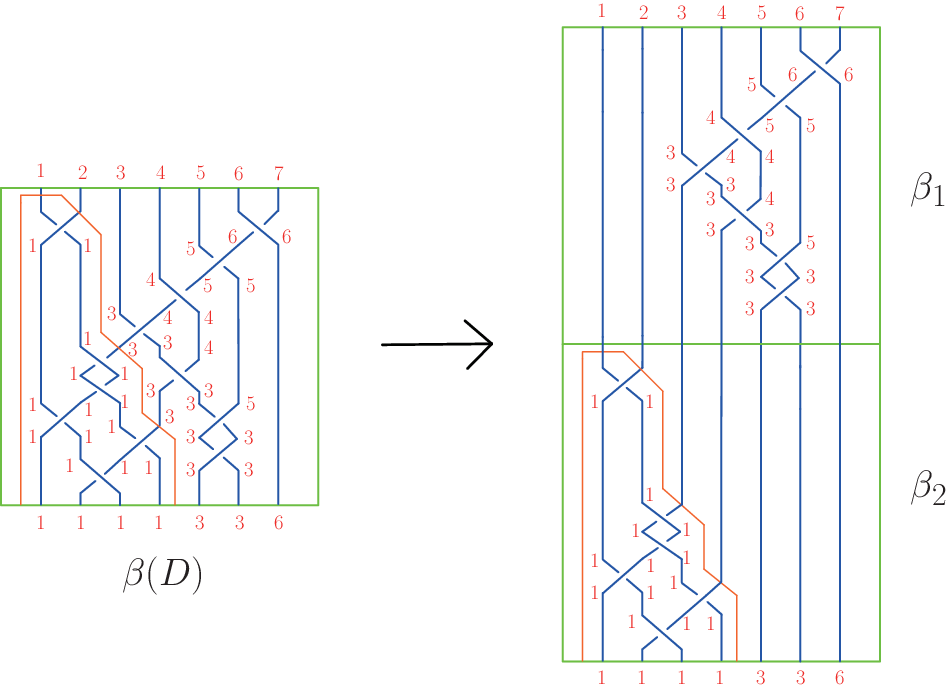}}
      \end{center}
   \caption{Extracting a braid with the number $1$ assigned}
  \label{extracting-a-braid}
\end{figure}

\begin{figure}[htbp]
      \begin{center}
\scalebox{0.8}{\includegraphics*{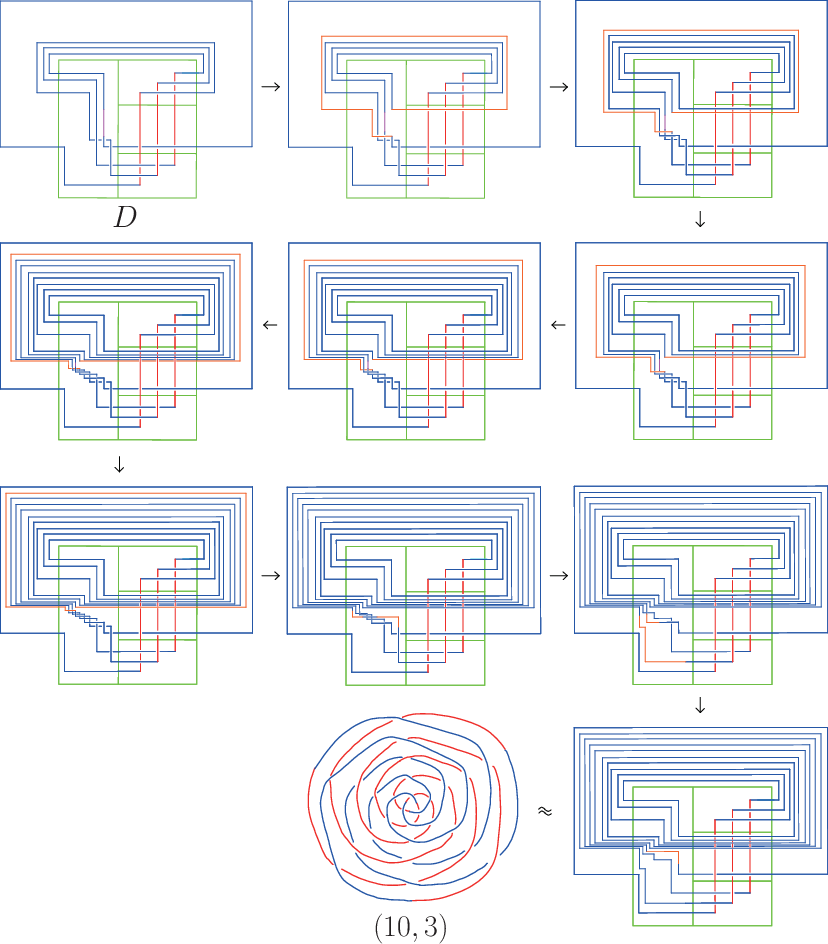}}
      \end{center}
   \caption{Deforming a $(4,3)$-corridor diagram $D$ of ${10_{161}}^*$ to a $(10,3)$-flower diagram}
  \label{Perko-pair-deformation}
\end{figure}

\begin{figure}[htbp]
      \begin{center}
\scalebox{0.8}{\includegraphics*{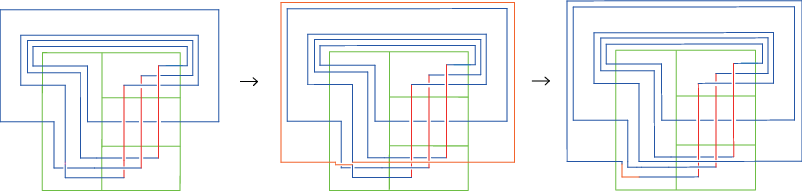}}
      \end{center}
   \caption{Deforming a $(4,3)$-corridor diagram of ${L7n2}^*$ to a $(5,3)$-semiflower diagram}
  \label{L7n2-deformation}
\end{figure}

\begin{figure}[htbp]
      \begin{center}
\scalebox{0.8}{\includegraphics*{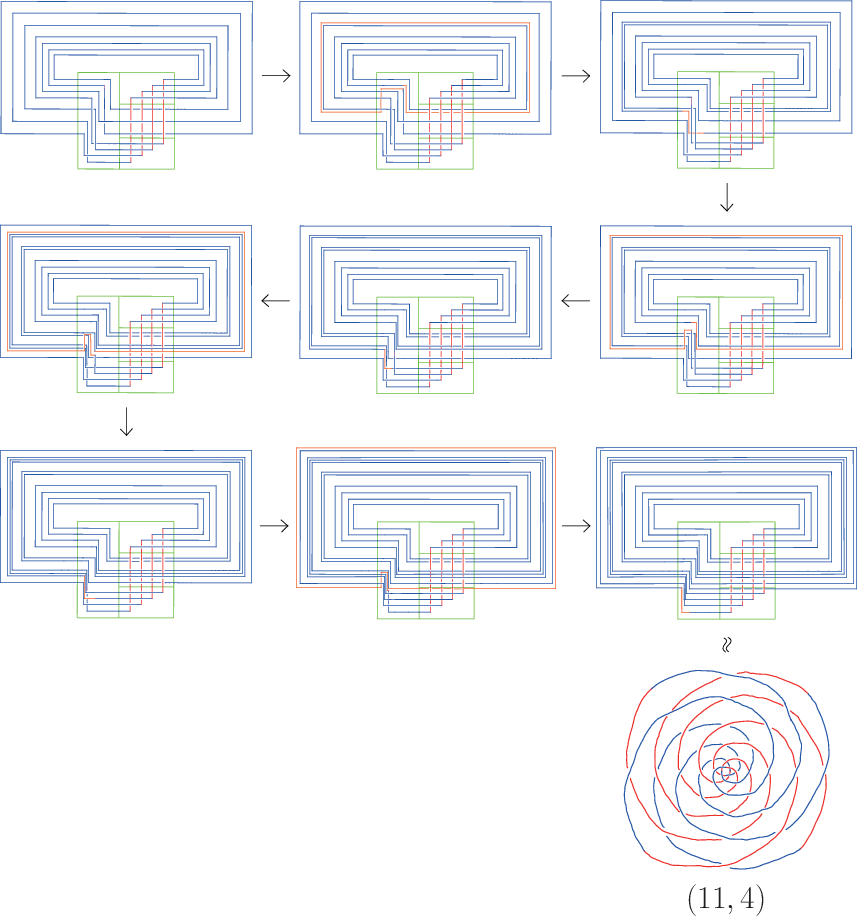}}
      \end{center}
   \caption{Deforming a $(7,4)$-corridor diagram of ${3_{1}}^*\#{3_{1}}^*\#{3_{1}}^*$ to an $(11,4)$-flower diagram}
  \label{3-trefoils-deformation}
\end{figure}

Now we decompose the braid $\beta(D)$ to be a product of two braids $\beta_{1}$ and $\beta_{2}$. Namely $\beta(D)=\beta_{1}\beta_{2}$ where $\beta_{2}$ is the minimal subbraid of $\beta(D)$ containing all crossing points of $\beta(D)$ each of whose small neighbourhood contains a string with number $1$ assigned, and $\beta_{1}$ is the rest of $\beta_{2}$ in $\beta(D)$. 
This decomposition is possible by the definition of the assignment of the numbers. 
See for example Figure \ref{extracting-a-braid}. 
Then we see $\mathrm{core}(\beta_{1})\leq m-1$. 
Therefore $\beta_{1}=t(1)\sqcup\beta_{3}$ for an $(m-1)$-braid $\beta_{3}$. 
We note that the condition of the assigned numbers stated above for the case $i=1$ is that the number of the terminal points whose assigned numbers are equal to $1$ is less than or equal to $k$. 
Therefore we see that $\beta_{2}=\beta_{4}\sqcup t(m-k)$ for a $k$-braid $\beta_{4}$. 
By Lemma \ref{lemma-braid} there is a non-negative integer $l_{1}$ and a sequence of elements $a_{1},a_{2},\cdots,a_{l_{1}}$ of $\{\rho_{k},\tau_{k}\}$ such that $\beta_{4}a_{1}a_{2}\cdots a_{l_{1}}$ is an element of $H_{k-1}$. Therefore $\beta_{4}a_{1}a_{2}\cdots a_{l_{1}}=t(1)\sqcup\beta_{5}$ for a $(k-1)$-braid $\beta_{5}$. 
Therefore we have
\begin{gather*}
\beta(D)(a_{1}a_{2}\cdots a_{l_{1}}\sqcup t(m-k))=\beta_{1}\beta_{2}(a_{1}a_{2}\cdots a_{l_{1}}\sqcup t(m-k))
\\
=\beta_{1}(\beta_{4}\sqcup t(m-k))(a_{1}a_{2}\cdots a_{l_{1}}\sqcup t(m-k))
\\
=\beta_{1}(\beta_{4}a_{1}a_{2}\cdots a_{l_{1}}\sqcup t(m-k))
\\
=(t(1)\sqcup\beta_{3})(t(1)\sqcup\beta_{5}\sqcup t(m-k))
\\
=t(1)\sqcup\beta_{3}(\beta_{5}\sqcup t(m-k))
.
\end{gather*}
Thus we have $\mathrm{core}(\beta(D)(a_{1}a_{2}\cdots a_{l_{1}}\sqcup t(m-k)))\leq m-1$. 
We replace $l_{1}$ line segments in ${\mathcal G}_{1}$ by $l_{1}$ unions of line segments $c_{1},c_{2},\cdots,c_{l_{1}}$ where $c_{i}$ runs almost parallel to $D$, pass under (resp. over) all $k$ downward oriented vertical edges in ${\mathcal G}_{2}$ and $k-1$ line segments in ${\mathcal G}_{1}$ if $a_{i}=\rho_{k}$ (resp. $a_{i}=\tau_{k}$). 
Then we have an $(m+l_{1},k)$-pre-corridor diagram $D_{1}$ of $M$ such that its ascending braid $\beta(D_{1})=t(l_{1})\sqcup\beta(D)(a_{1}a_{2}\cdots a_{l_{1}}\sqcup t(m-k))$. 
Then we have 
\begin{gather*}
\mathrm{core}(\beta(D_{1}))=\mathrm{core}(t(l_{1})\sqcup\beta(D)(a_{1}a_{2}\cdots a_{l_{1}}\sqcup t(m-k)))
\\
=\mathrm{core}(\beta(D)(a_{1}a_{2}\cdots a_{l_{1}}\sqcup t(m-k)))\leq m-1.
\end{gather*}
An example is illustrated in Figure \ref{Perko-pair-deformation}. 
The first diagram $D$ in Figure \ref{Perko-pair-deformation} is a (4,3)-corridor diagram of the Perko pair knot ${10_{161}}^*$. 
Its ascending braid is a $4$-braid $\beta(D)=\sigma_{2}\sigma_{1}^{2}\sigma_{2}\sqcup t(1)$ and we see that $\sigma_{2}\sigma_{1}^{2}\sigma_{2}\tau_{3}^{3}\rho_{3}^{2}\tau_{3}=t(3)$. 
Thus $l_{1}=3+2+1=6$ and $D_{1}$ is a $(4+6,3)$-corridor diagram with 
\begin{gather*}
\beta(D_{1})=t(6)\sqcup\beta(D)(\tau_{3}^{3}\rho_{3}^{2}\tau_{3}\sqcup t(1))
=t(6)\sqcup(\sigma_{2}\sigma_{1}^{2}\sigma_{2}\sqcup t(1))(\tau_{3}^{3}\rho_{3}^{2}\tau_{3}\sqcup t(1))\\
=t(6)\sqcup\sigma_{2}\sigma_{1}^{2}\sigma_{2}\tau_{3}^{3}\rho_{3}^{2}\tau_{3}\sqcup t(1)
=t(6)\sqcup t(3)\sqcup t(1)=t(10)
.
\end{gather*}
In general, we repeat the deformation described above to $D_{1}$ and obtain a $(m+l_{1}+l_{2},k)$-pre-corridor diagram $D_{2}$ of $M$ with $\mathrm{core}(\beta(D_{2}))\leq m-2$. 
We note in particular that the number assigned to the $i$-th terminal point from the left of an $m$-braid $t(1)\sqcup\beta_{3}(\beta_{5}\sqcup t(m-k))$ is equal to that of $\beta(D)$ for $i>k$. 
Therefore we see that the number of the terminal points whose assigned numbers are less than or equal to $2$ is less than or equal to $k$. 
Therefore we can repeat the argument described above to $D_{1}$. 
Then we finally have a $(m+l_{1}+l_{2}+\cdots+l_{s},k)$-pre-corridor diagram $D_{s}$ of $M$ with $\mathrm{core}(\beta(D_{s}))=0$ for some non-negative integer $s$. 
In the process above, we may encounter a situation that $0<\mathrm{core}(\beta(D_{i}))<k$ for some $i$. Then we apply Lemma \ref{lemma-braid} of the case that `$k$' in the statement of Lemma \ref{lemma-braid} is equal to $\mathrm{core}(\beta(D_{i}))$. In this case the underlying shadow of $D_{s}$ is not a flower, but we see that its $\mathrm{LR}$ number is $k$ and it is an $(n,k)$-semiflower for some positive integer $n$. 
See for example Figure \ref{L7n2-deformation} where a deformation of a link ${L7n2}^*$ is illustrated. 
Thus we always have an $(n,k)$-semiflower diagram of $M$ for some positive integer $n$ as desired. 
Another example is illustrated in Figure \ref{3-trefoils-deformation}. 
This completes the proof. 
$\Box$

%

\clearpage

\section{Flower garden of knots}\label{flower-garden} 

\begin{figure}[htbp]
      \begin{center}
\scalebox{0.4}{\includegraphics*{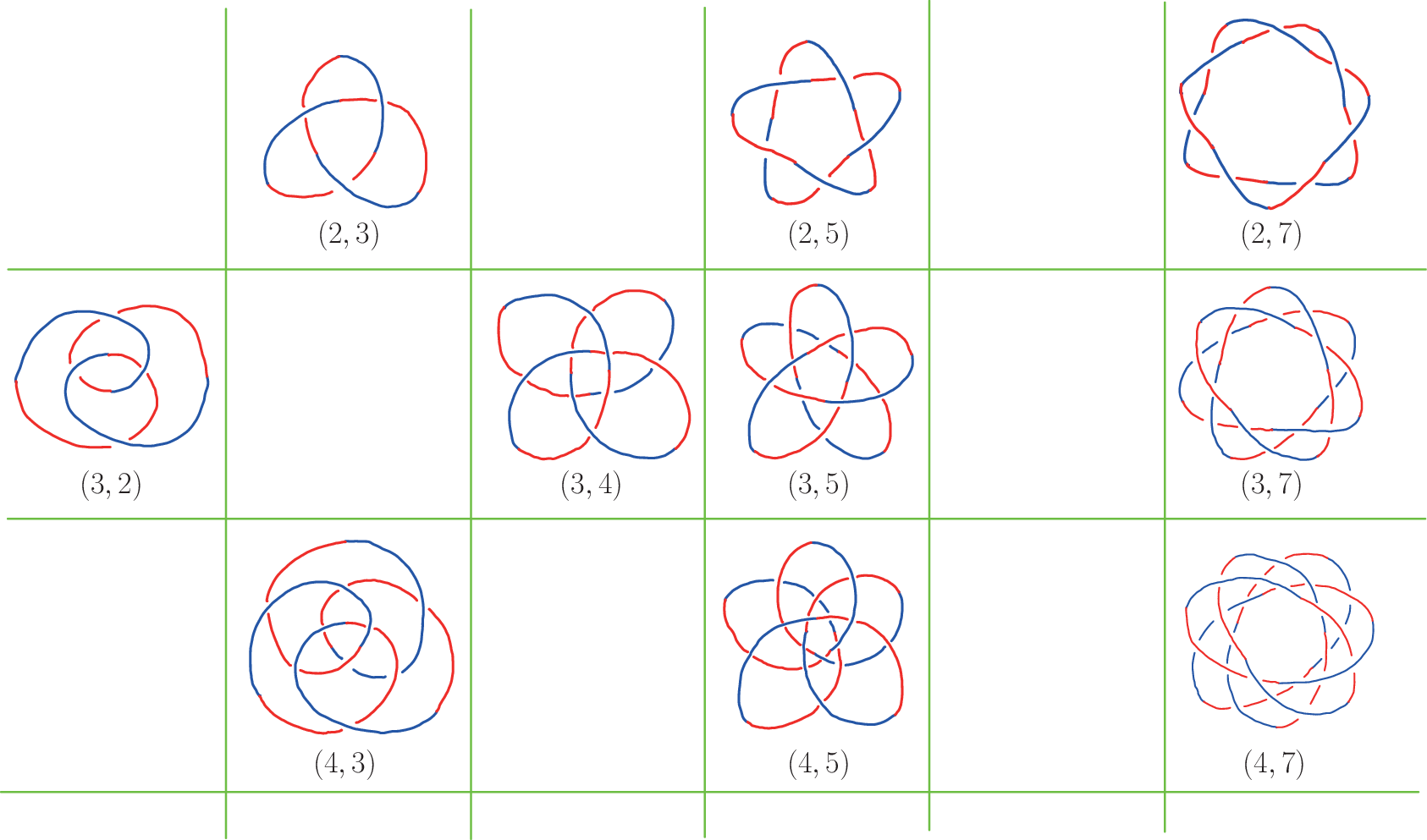}}
      \end{center}
   \caption{A flower garden of ${3_{1}}^*$}
  \label{trefoil-garden}
\end{figure}

In this section we show some examples of flower diagrams of knots and links. 
Let $L$ be an oriented link. 
We define a subset ${\mathcal F}(L)$ of $({\mathbb Z}_{>0})^{2}$ by 
\[
{\mathcal F}(L)=\{(n,k)\in({\mathbb Z}_{>0})^{2}\mid F(n,k)~\mathrm{is~a~shadow~of}~L\}.
\]
It is well known that every knot shadow is a shadow of a trivial knot $0_{1}$. 
Therefore we have the following. 
\[
{\mathcal F}(0_{1})=\{(n,k)\in({\mathbb Z}_{>0})^{2}\mid \mathrm{gcd}(n,k)=1\}.
\]
It is shown in \cite{Przytycki} and \cite{Taniyama} that every shadow of a nontrivial knot is a shadow of a trefoil knot $3_{1}$. 
Therefore we have the following. 
\[
{\mathcal F}(3_{1})=\{(n,k)\in({\mathbb Z}_{\geq 2})^{2}\mid \mathrm{gcd}(n,k)=1\}.
\]
See Figure \ref{trefoil-garden} where one of the $(n,k)$-flower diagrams of ${3_{1}}^*$ is chosen and illustrated for each $(n,k)$ in ${\mathcal F}(3_{1})$. 

\begin{figure}[htbp]
      \begin{center}
\scalebox{0.4}{\includegraphics*{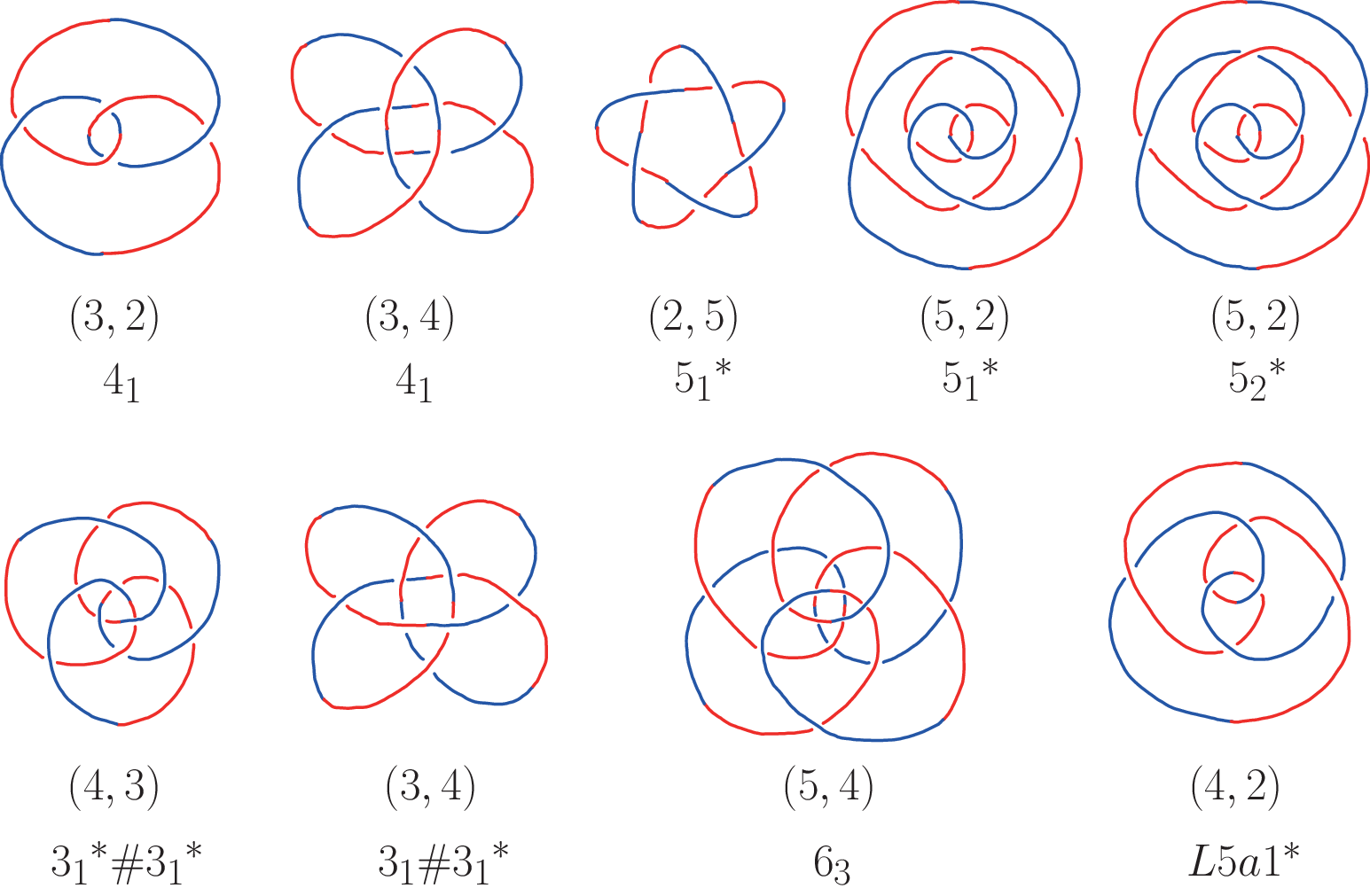}}
      \end{center}
   \caption{A flower garden of knots and links}
  \label{garden}
\end{figure}

Let $\mathrm{PROJ}(K)$ be the set of all shadows of a knot $K$. 
For $K$ in $\{0_{1},3_{1},4_{1},5_{1},5_{2}\}$, this set $\mathrm{PROJ}(K)$ is determined and implicitly described in \cite{Taniyama}. 
We note that $\mathrm{PROJ}(3_{1})$ and $\mathrm{PROJ}(4_{1})$ are explicitly described in \cite[Theorem 3.1]{S-T} and \cite[Theorem 3.2]{S-T} respectively. 
Then all of them are explicitly described in \cite[Theorem 1]{Takimura}. 
In \cite[Theorem 2]{Takimura}, $\mathrm{PROJ}(6_{2})$ is determined and explicitly described. 
Then we have the following. 
\[
{\mathcal F}(4_{1})=\{(n,k)\in{\mathbb Z}_{\geq 3}\times{\mathbb Z}_{\geq 2}\mid \mathrm{gcd}(n,k)=1\}.
\]
\[
{\mathcal F}(5_{1})={\mathcal F}(3_{1})\setminus\{(2,3),(3,2)\}.
\]
\[
{\mathcal F}(5_{2})={\mathcal F}(4_{1})\setminus\{(3,2)\}.
\]
\[
{\mathcal F}(6_{2})={\mathcal F}(4_{1})\setminus\{(3,2),(3,4)\}.
\]
It is clear that ${\mathcal F}(K)={\mathcal F}(K^*)$. 
We now examine about the converse. 
Let ${\mathcal K}$ be the set of unoriented knot types up to mirror image. Then we may think that 
\[
{\mathcal F}:{\mathcal K}\to 2^{({\mathbb Z}_{>0})^{2}}
\]
is a knot invariant. 
Let $P$ be a knot shadow. We denote the maximal subset of ${\mathcal K}$ each element of which has $P$ as its shadow by $\mathrm{KNOT}(P)$. 
By checking all knot diagrams each of whose underlying knot shadow is $F(3,4)$, we have the following. 
\[
\mathrm{KNOT}(F(3,4))=\{0_{1},3_{1},4_{1},5_{1},5_{2},6_{3},3_{1}\#{3_{1}}^*,8_{18},8_{19},8_{20}\}.
\]
Similarly, we have the following. 
\[
\mathrm{KNOT}(F(4,3))=\{0_{1},3_{1},4_{1},5_{1},5_{2},6_{1},6_{2},3_{1}\#3_{1},7_{7},8_{19},8_{21},9_{40},9_{42},9_{46},9_{47}\}.
\]
We remark here that $\mathrm{KNOT}(F(3,4))$ is denoted by $\mathrm{LINK}(\hat{K_{1}})$ in \cite[\S7]{Taniyama} and 
\[
\mathrm{LINK}(\hat{K_{1}})=\{0_{1},3_{1},4_{1},5_{1},5_{2},6_{3},3_{1}\#{3_{1}}^*,8_{18},8_{20}\}
\]
is written there. Namely $8_{19}$ is missing. Since $8_{19}$ is the $(3,4)$-torus knot, $8_{19}$ is definitely an element of $\mathrm{KNOT}(F(3,4))$. Therefore this is a mistake of \cite{Taniyama}. 
We also note here that a knot shadow denoted by $\mathrm{LINK}(\hat{K_{2}})$ in \cite[\S7]{Taniyama} and $F(4,3)$ are ambient isotopic on the $2$-sphere ${\mathbb R}^{2}\cup\{\infty\}$, and the same result 
\[
\mathrm{LINK}(\hat{K_{1}})=\{0_{1},3_{1},4_{1},5_{1},5_{2},6_{1},6_{2},3_{1}\#3_{1},7_{7},8_{19},8_{21},9_{40},9_{42},9_{46},9_{47}\}
\]
is already written there. 
By these results we see that two knots $3_{1}\#3_{1}$ and $3_{1}\#{3_{1}}^*$ with $\mathrm{bridge}(3_{1}\#3_{1})=\mathrm{bridge}(3_{1}\#{3_{1}}^*)=\mathrm{braid}(3_{1}\#3_{1})=\mathrm{braid}(3_{1}\#{3_{1}}^*)=3$ are distinguished by ${\mathcal F}$. 
In fact ${\mathcal F}(3_{1}\#3_{1})$ does not contain $(3,4)$ and contains $(4,3)$ while ${\mathcal F}(3_{1}\#{3_{1}}^*)$ contains $(3,4)$ and does not contain $(4,3)$. 
See Figure \ref{garden}. 
Suppose that two knots $J$ and $K$ satisfy $\mathrm{braid}(J)<\mathrm{braid}(K)$. Then by Theorem \ref{Lamm-Manturov} we see that ${\mathcal F}(J)$ is not contained in ${\mathcal F}(K)$. 
Similarly suppose that $\mathrm{bridge}(J)<\mathrm{bridge}(K)$. Then by Theorem \ref{main-theorem} we see that ${\mathcal F}(J)$ is not contained in ${\mathcal F}(K)$. 
By these facts stated above, we see that knots up to $6$ crossings are all distinguished by ${\mathcal F}$.

Some flower diagrams of knots and links are illustrated in Figure \ref{garden}. 
The $(3,4)$-flower diagram of a figure-eight knot $4_{1}$ is known to be a diagram that exhibits the amphicheirality of $4_{1}$. The underlying shadow $F(3,4)$ is invariant under $\pi/2$ rotation while all over/under crossing information changes by the $\pi/2$ rotation. Therefore the resultant diagram is a diagram of the mirror image knot. 
Similarly the $(5,4)$-flower diagram of a knot $6_{3}$ exhibits the amphicheirality of $6_{3}$. 
The last diagram in Figure \ref{garden} is a diagram of a Whitehead link ${L5a1}^*$.

\vskip 3mm

\section*{Tool Use} No generative AI tools were used in the preparation of this manuscript.

\vskip 3mm

\section*{Acknowledgments} The author is grateful to Professor Ryo Nikkuni for giving him an opportunity to face again the theme of this paper. The author is also grateful to Professors Kazuhiro Ichihara and Kodai Wada for giving him a hint to prove Lemma \ref{lemma-braid}.

\vskip 3mm

{\normalsize

}

\end{document}